\documentclass[11pt]{article}
\usepackage[margin=1in]{geometry}
\usepackage{amsmath,amssymb,amsthm,mathtools,xcolor}
\usepackage{booktabs,array,longtable}
\usepackage{enumitem}
\usepackage[hidelinks]{hyperref}
\DeclareUnicodeCharacter{00B7}{\ensuremath{\cdot}}
\hypersetup{pdftitle={A proof of Krattenthaler's Gog--Magog conjecture via a Cauchy identity},pdfauthor={Tri Lai}}

\newcommand{\bZ}{\mathbf Z}
\newcommand{\bA}{\mathbf A}
\newcommand{\bC}{\mathbf C}
\newcommand{\bU}{\mathbf U}
\newcommand{\bV}{\mathbf V}
\newcommand{\bB}{\mathbf B}
\newcommand{\bK}{\mathbb{K}}
\newcommand{\sX}{\operatorname{X}}
\newcommand{\sK}{\mathcal{K}}
\newcommand{\sR}{\mathcal{R}}
\newcommand{\sY}{\operatorname{Y}}
\newcommand{\sN}{\mathcal{N}}
\newcommand{\sB}{\mathcal{B}}
\newcommand{\sG}{\operatorname{G}}
\newcommand{\sH}{\mathcal{H}}
\newcommand{\Dh}{\widehat D}
\newcommand{\pr}{\operatorname{pr}}

\newcommand{\Q}{\mathbb Q}
\newcommand{\Z}{\mathbb Z}
\newcommand{\one}{\mathbf 1}

\newtheorem{theorem}{Theorem}[section]
\newtheorem{proposition}[theorem]{Proposition}
\newtheorem{lemma}[theorem]{Lemma}
\newtheorem{corollary}[theorem]{Corollary}
\newtheorem{claim}{Claim}
\theoremstyle{definition}
\newtheorem{definition}[theorem]{Definition}
\newtheorem{example}[theorem]{Example}
\newtheorem{remark}[theorem]{Remark}

\newcommand{\head}[1]{\medskip\noindent\textbf{#1}\ }

\title{A proof of Krattenthaler's Gog--Magog conjecture\\via a Cauchy identity}
\author{Tri Lai}
\date{}

\begin{document}
\maketitle

\begin{abstract}
We give a shorter proof of Krattenthaler's refined Gog--Magog conjecture. For every $m\ge0$ and $1\le k\le n$, the joint distribution of minima and maxima on $(m,n,k)$-Gog trapezoids agrees with that of maxima and minima on $(m,n,k)$-Magog trapezoids.
For $m+k\ge2$, we express both generating polynomials as the same coefficient of an explicit Laurent series. We treat the remaining case $m=0$, $k=1$ by a symmetry argument.
The main ingredient is a Cauchy identity for a family of symmetric polynomials $\Psi_\lambda$ indexed by strict partitions. It allows us to dispense with the intertwining matrix $K_n$, its Pfaffian evaluation, and the case analysis in the earlier proof.
\end{abstract}
\begingroup\small\tableofcontents\endgroup

\clearpage
\section{Introduction}\label{sec:intro}

In the 1980s, Mills, Robbins, and Rumsey \cite{MRR2} introduced alternating sign matrices (ASMs) in their study of a generalization of the determinant. They conjectured that the number of ASMs of order $n$ is given by the product
\[
\prod_{j=0}^{n-1}\frac{(3j+1)!}{(n+j)!}.
\]
Zeilberger gave the first proof of this conjecture \cite{Zie1}. Kuperberg subsequently gave a proof using the Yang--Baxter equation \cite{Kup}. Remarkably, the same product formula also enumerates totally symmetric self-complementary plane partitions (TSSCPPs) and descending plane partitions (DPPs). For the history of these enumerations, see \cite{Bressoud,ProppASM}. One way to refine the equality between the numbers of ASMs and TSSCPPs is to consider statistics on Gog and Magog trapezoids.

Gog and Magog trapezoids are arrays of positive integers subject to interlacing conditions. They generalize ASMs and TSSCPPs, respectively. Mills, Robbins, and Rumsey \cite{MRR3} conjectured that the joint distribution of two statistics on Gog trapezoids agrees with that of the corresponding statistics, in reverse order, on Magog trapezoids.

 In 1996, Krattenthaler \cite{Krat3,Krat2} introduced a third parameter $m$ that controls the upper bounds on the entries and extended the conjecture to this setting. For $m=0$, Zeilberger proved the unrefined enumeration \cite[Lemma~1]{Zie1}. Bijective proofs of the unrefined case $m=0$, $k=2$ appear in \cite{BC2,Bet}. Biane and Cheballah also studied left trapezoids \cite{BC3} and conjectured that corresponding families of Gog and GOGAm pentagons are equinumerous \cite{BC}. Fischer \cite{Fischer} derived constant term formulas for several refined enumerations of Gog and Magog trapezoids.
Gangl \cite{Gangl} studied alternating sign pentagons and Magog pentagons and conjectured a refined equinumeracy for certain Gog and Magog pentagons. Correia \cite{Corr} and Gangl \cite{GanglZero} independently obtained proofs of the unweighted enumeration.
 
 The author proved Krattenthaler's refined conjecture using transfer matrices \cite{LaiFirstProof}. Fischer and H\"ongesberg \cite{FH} proved the unweighted equality for triangles ($k=n$) for every $m$. Inoue \cite{Inoue} gave a residue proof of the doubly refined identity and reported a Lean formalization. 

 In this paper we give a shorter proof. A Cauchy identity for symmetric polynomials indexed by strict partitions connects the two transfer formulas.

\subsection{Gog and Magog trapezoids}

Fix integers $m\ge0$ and $1\le k\le n$.

\begin{definition}[Gog trapezoids]
An $(m,n,k)$-Gog trapezoid is an array of positive integers $G(i,j)$ indexed by $1\le i\le n$ and $1\le j\le\min(i,k)$ satisfying
\[
 G(i,j)<G(i,j+1),\qquad G(i+1,j)\le G(i,j)\le G(i+1,j+1),\qquad G(i,j)\le m+n-i+j,
\]
where each pairwise comparison is imposed whenever its two entries exist, even if the third entry in the displayed chain is absent. The upper bound applies to every entry.
\end{definition}

\begin{definition}[Magog trapezoids]
An $(m,n,k)$-Magog trapezoid is an array of positive integers $M(i,j)$ indexed by $1\le i\le n$ and $\max(1,i-k+1)\le j\le i$ satisfying
\[
 M(i+1,j)\le M(i,j)\le M(i+1,j+1),\qquad M(i,j)\le m+j,
\]
where each pairwise comparison is imposed whenever its two entries exist, even if the third entry in the displayed chain is absent. The upper bound applies to every entry.
\end{definition}

\medskip
We call the upper bound on the entry at $(i,j)$ its \emph{cap}. The cap is $m+n-i+j$ for a Gog trapezoid and $m+j$ for a Magog trapezoid.

\emph{How to read the arrays.} We number rows from top to bottom and positions in each row from left to right. The lower left and lower right neighbors of $(i,j)$ are $(i+1,j)$ and $(i+1,j+1)$, respectively, when they exist.
Each entry is at least as large as its lower left neighbor and at most as large as its lower right neighbor. The rows of a Gog trapezoid also increase strictly from left to right.
Both arrays have $\min(i,k)$ entries in row $i$. A Gog trapezoid occupies the first $\min(i,k)$ positions of that row, and a Magog trapezoid occupies the last $\min(i,k)$ positions.

\begin{definition}[Minima, maxima, and generating polynomials]\leavevmode

\begin{itemize}\setlength{\itemsep}{1pt}
\item $\operatorname{nmin}(G)$ counts all entries of $G$ equal to $1$.
\item $\operatorname{nmax}(G)$ counts the rightmost entries in rows $k,\dots,n$ that attain their caps, i.e., the indices $i$ in this range for which $G(i,k)=m+n-i+k$.
\item $\operatorname{nmax}(M)$ counts the rightmost entries that attain their caps, i.e., the indices $1\le i\le n$ for which $M(i,i)=m+i$.
\item $\operatorname{nmin}(M)$ counts the leftmost entries in rows $k,\dots,n$ that equal $1$, i.e., the indices $1\le j\le n-k+1$ for which $M(j+k-1,j)=1$.
\end{itemize}
The generating polynomials are
\[
 G_{m,n,k}(P,Q)=\sum_{G}P^{\operatorname{nmin}(G)}Q^{\operatorname{nmax}(G)},\qquad M_{m,n,k}(P,Q)=\sum_{M}P^{\operatorname{nmax}(M)}Q^{\operatorname{nmin}(M)} .
\]
The sums range over all $(m,n,k)$-Gog trapezoids $G$ and all $(m,n,k)$-Magog trapezoids $M$, respectively.
\end{definition}

\medskip
Thus $P$ marks Gog minima and Magog maxima, while $Q$ marks Gog maxima and Magog minima.

\begin{theorem}[The refined Gog--Magog identity]\label{thm:main}
For all integers $m\ge0$ and $1\le k\le n$,
\[
 G_{m,n,k}(P,Q)=M_{m,n,k}(P,Q).
\]
Equivalently, for all nonnegative integers $p$ and $q$, the number of $(m,n,k)$-Gog trapezoids with $p$ minima and $q$ maxima is equal to the number of $(m,n,k)$-Magog trapezoids with $p$ maxima and $q$ minima.
\end{theorem}

\medskip
Setting $P=Q=1$ gives the unrefined equality of the two counts.

For $m=0$, the refined statement is Conjecture~$7'$ of Mills, Robbins, and Rumsey \cite{MRR3}. The general statement appears as Conjecture~1 in Fischer \cite{Fischer}.
When $m=0$ and $k=n$, the Gog triangles are monotone triangles with bottom row $(1,2,\dots,n)$ and hence correspond to ASMs of order $n$. The Magog triangles correspond to TSSCPPs in a $2n\times2n\times2n$ box. 

\begin{example}[Gog and Magog trapezoids with $(m,n,k)=(2,7,4)$]\label{example1}
\emph{A Gog trapezoid.} Row $i$ contains $\min(i,4)$ entries, giving $22$ entries in all. The cap at $(i,j)$ is $9-i+j$. In both arrays, boldface denotes the minima and underlining denotes the maxima.
{\setlength{\arraycolsep}{4pt}
\[
\begin{array}{r@{\qquad}*{10}{c}}
\scriptstyle i=1&&&&&&&8&&&\\
\scriptstyle i=2&&&&&&6&&9&&\\
\scriptstyle i=3&&&&&5&&7&&9&\\
\scriptstyle i=4&&&&3&&7&&8&&\underline{9}\\
\scriptstyle i=5&&&2&&5&&7&&\underline{8}&\\
\scriptstyle i=6&&\mathbf{1}&&3&&5&&\underline{7}&&\\
\scriptstyle i=7&\mathbf{1}&&3&&4&&5&&&
\end{array}
\]}
\begin{itemize}\setlength{\itemsep}{1pt}
\item \emph{Minima.} Only $G(6,1)$ and $G(7,1)$ equal $1$, so $\operatorname{nmin}(G)=2$.
\item \emph{Maxima.} The caps on $G(i,4)$ for $i=4,5,6,7$ are $9,8,7,6$, respectively.
The first three entries attain their caps, whereas $G(7,4)=5<6$. Thus $\operatorname{nmax}(G)=3$.
\item \emph{Weight.} $P^{\operatorname{nmin}(G)}Q^{\operatorname{nmax}(G)}=P^{2}Q^{3}$.
\end{itemize}

\emph{A Magog trapezoid.} Row $i$ contains the entries $M(i,j)$ with $\max(1,i-3)\le j\le i$, again giving $22$ entries in all. The cap at $(i,j)$ is $2+j$.
{\setlength{\arraycolsep}{4pt}
\[
\begin{array}{r@{\qquad}*{10}{c}}
\scriptstyle i=1&&&&2&&&&&&\\
\scriptstyle i=2&&&1&&3&&&&&\\
\scriptstyle i=3&&1&&1&&4&&&&\\
\scriptstyle i=4&\mathbf{1}&&1&&3&&5&&&\\
\scriptstyle i=5&&\mathbf{1}&&1&&5&&\underline{7}&&\\
\scriptstyle i=6&&&\mathbf{1}&&4&&5&&7&\\
\scriptstyle i=7&&&&4&&4&&6&&\underline{9}
\end{array}
\]}
\begin{itemize}\setlength{\itemsep}{1pt}
\item \emph{Maxima.} The rightmost entries $M(i,i)$ are $2,3,4,5,7,7,9$, with respective caps $3,4,5,6,7,8,9$.
Only $M(5,5)=7$ and $M(7,7)=9$ attain their caps, so $\operatorname{nmax}(M)=2$.
\item \emph{Minima.} The leftmost entries in rows $4$ through $7$ are $1,1,1,4$, so $\operatorname{nmin}(M)=3$.
The other five $1$'s occur at $(2,1)$, $(3,1)$, $(3,2)$, $(4,2)$, and $(5,3)$, outside the diagonal used to define $\operatorname{nmin}(M)$.
\item \emph{Weight.} $P^{\operatorname{nmax}(M)}Q^{\operatorname{nmin}(M)}=P^{2}Q^{3}$.
\end{itemize}

\emph{Interpretation.} Theorem~\ref{thm:main} equates the coefficients of $P^pQ^q$ in the two generating polynomials for every pair $(p,q)$.
For $(m,n,k)=(2,7,4)$, each family contains $78\,982\,140$ trapezoids, of which $5\,050\,503$ have weight $P^2Q^3$.
The arrays above illustrate this common weight. The theorem does not specify a bijection between the two families.
The common polynomial has $40$ nonzero terms and degrees $7$ in $P$ and $4$ in $Q$.
\end{example}

\begin{example}[Trapezoid counts for $m=2$ and $k=4$]\label{example2} 
The middle column counts the subsets of $\{1,\dots,n\}$ of size at most $4$, which index the states in Definition~\ref{def:states}. The last column gives $G_{2,n,4}(1,1)=M_{2,n,4}(1,1)$.

\begin{center}\begin{tabular}{rrr}
\toprule
$n$ & number of states in $I_{n,4}$ & number of trapezoids on each side\\
\midrule
$4$ & $16$ & $2\,394$\\
$5$ & $31$ & $58\,474$\\
$6$ & $57$ & $1\,923\,545$\\
$7$ & $99$ & $78\,982\,140$\\
$8$ & $163$ & $3\,861\,779\,116$\\
$9$ & $256$ & $217\,769\,000\,973$\\
$10$ & $386$ & $13\,836\,459\,623\,646$\\
\bottomrule
\end{tabular}\end{center}

The row for $n=7$ recovers the count in Example~\ref{example1}. When $n=4$, the arrays are full triangles with four rows.
\end{example}


\begin{example}[Generating polynomials]\label{ex:22}
Take $m=0$ and $n=k=2$. We use the board notation of Section~\ref{ssec:label} to illustrate the weights. The board consists of the cells $(1,1)$, $(1,2)$, and $(2,2)$, and each label is either $1$ or $2$.
\begin{itemize}[leftmargin=2em,itemsep=1pt]
\item \emph{Gog.} The cap forces $X(1,1)=1$, and strict increase along the diagonal forces $X(2,2)=2$. The latter entry attains its cap and contributes a factor of $Q$. The middle label $X(1,2)$ can be $1$ or $2$.
The two choices give weights $P^2Q$ and $PQ$, respectively, so $G_{0,2,2}(P,Q)=P^2Q+PQ$.
\item \emph{Magog.} Both labels in column $2$ must be $2$. The top cell contributes $P$ and the bottom cell contributes $Q$. The remaining label $Y(1,1)$ can be $1$ or $2$.
Only the first choice contributes another factor of $P$. Thus $M_{0,2,2}(P,Q)=P^2Q+PQ$.
\end{itemize}
For $m=1$ and $n=k=2$, each family has seven labelings, and the common generating polynomial is $P^2Q+P^2+2PQ+P+2Q$.
\end{example}

\begin{example}[The case $(m,n,k)=(0,4,2)$]\label{example3}
\begin{multline*}
 G_{0,4,2}(P,Q)=M_{0,4,2}(P,Q)=\\
P\,\bigl(2Q^{2} + 5Q^{3}\bigr) + P^{2}\,\bigl(2Q + 5Q^{2} + 5Q^{3}\bigr) + P^{3}\,\bigl(3Q + 5Q^{2} + 3Q^{3}\bigr) + P^{4}\,\bigl(2Q + 2Q^{2} + Q^{3}\bigr) .
\end{multline*}
At $P=Q=1$, the four groups of terms contribute $7+12+11+5=35$. Example~\ref{example5} lists the labelings.
\end{example}

\subsection{Outline of the proof}\label{ssec:plan}

Write $s=n-k+1$ and $\tau=(n,n-1,\dots,s)$. For $m+k\ge2$, the goal is to identify both generating polynomials with the common coefficient \eqref{eq:coefW}, whose target monomial is $z_1^nz_2^{n-1}\cdots z_k^s$. The proof has five steps.
\begin{enumerate}\setlength{\itemsep}{2pt}
\item \emph{Transfer formulas (Section \ref{sec:boards}).} We encode each trapezoid as a labeling of a shifted board and then as a chain of strict partitions. The two types of chains give the transfer formulas in Sections~\ref{ssec:gog} and~\ref{ssec:magog}. Section~\ref{sec:conv} sets out the conventions for ordered Laurent expansions.
\item \emph{The polynomials $\Psi_\lambda$ and the Cauchy identity (Sections \ref{sec:given} and \ref{sec:cauchy}).} For each strict partition $\lambda$ with at most $k$ parts, we define a symmetric polynomial $\Psi^k_\lambda$ by summing over ordered selections of $\ell(\lambda)$ distinct variables.
Put $u(z)=z(1-z)$ and $\widehat D_b(z_1,\dots,z_b)=D_b(u(z_1),\dots,u(z_b))$, where $D_b$ is the determinant quotient in Definition~\ref{def:D}. For two lists $z_1,\dots,z_k$ and $a_1,\dots,a_r$, we prove
\[
 \sum_{\lambda}\Psi^k_\lambda(z_1,\dots,z_k)\,\Psi^r_\lambda(a_1,\dots,a_r)=\frac{\widehat D_{k+r}(z_1,\dots,z_k,a_1,\dots,a_r)}{\prod_{i=1}^{k}\prod_{j=1}^{r}(1-z_ia_j)} .
\]
Here $\lambda$ ranges over all strict partitions with at most $\min(k,r)$ parts, including the empty partition (Theorem~\ref{thm:cauchy}).

The extraction functional $\operatorname{Ext}_\mu$ satisfies $\operatorname{Ext}_\mu\Psi^r_\lambda=\one_{\mu=\lambda}$ for $\ell(\mu),\ell(\lambda)\le r$ (Proposition~\ref{prop:dual}). Applying it to the second list gives $\Psi^k_\mu$ for $\ell(\mu)\le r$, with value zero if $\ell(\mu)>k$.
\item \emph{The Magog side (Sections \ref{sec:coef} to \ref{sec:magog}).} We study the coefficients of the family $\mathcal{W}_N$ at all states $\mu$, including the staircase $\tau$.

For $0\le N\le n$ and $\mu_1\le N$ these coefficients agree with the entries of $\alpha_N$ (Proposition~\ref{prop:alpha}). The recurrence follows from a general rule for alternating families in Section~\ref{sec:coef}. A degree bound in Section~\ref{sec:kernel} handles the boundary $\mu_1=N$.
Multiplication of the coefficient row vector $\mathbf{c}(W)$ of an admissible family by $Z$ corresponds to multiplying the series by $\prod_i(1-z_i)^{-1}$. Pairing with $c(Q)$ requires this same factor and the additional factor $(1-z_k)/(1-Qz_k)$ before extracting the staircase coefficient (Propositions~\ref{prop:Z} and~\ref{prop:marked}).
This identifies \eqref{eq:coefW} with $M_{m,n,k}$ (Corollary~\ref{cor:magog}).

\item \emph{The Gog side (Section \ref{sec:gog}).} The functional $V_{n,t}$ extracts the staircase coefficient from the product of a series $f$ and a kernel depending on $k$, $t$, and $Q$, but independent of $n$ when $t$ is fixed (Definition~\ref{def:V}).
For $0\le t\le s$ and $\lambda\in I_{n,k}$ with $\lambda_k\ge s-t$, we show that $V_{n,t}(\Psi^k_\lambda)=\beta_{n-t+1}(\lambda)$. In particular, $V_{n,s}(\Psi^k_\lambda)=\beta_k(\lambda)$ for $\lambda\in I_{n,k}$ (Theorem~\ref{thm:beta}).
Unmarked steps use the interlacing identity in Proposition~\ref{prop:inter}. To account for the factor $Q$ in a marked step, we combine the Cauchy identity with the row operations in Section~\ref{ssec:row}.
\item \emph{Identifying the coefficients (Section~\ref{sec:proof}).} The Cauchy identity with $r=1$ and $a_1=P$ gives $\sum_{j\ge0}P^{\,j}\Psi^k_{(j)}=\widehat D_{k+1}(z_1,\dots,z_k,P)/\prod_i(1-Pz_i)$.
For $m+k\ge2$, applying $V_{n,n+m-1}$ to this series identifies $\rho(P)\,T^{m+k-2}\beta_k$ with \eqref{eq:coefW} (Proposition~\ref{prop:gogcoef}). When $m=0$ and $k=1$, we instead use a bijection that interchanges the two statistics and prove that the resulting generating polynomial is symmetric in $P$ and $Q$.
\end{enumerate}

\section{Boards, states, and the two transfer formulas}\label{sec:boards}

We derive the transfer formulas for $G_{m,n,k}$ and $M_{m,n,k}$ in Propositions~\ref{prop:gog} and~\ref{prop:magog}. Both follow from a description of trapezoids as chains of strict partitions. Throughout this section, set $s=n-k+1$.

\subsection{States, matrices, and vectors}\label{ssec:state}

\begin{definition}\label{def:states}
A \emph{state} is a strict partition with at most $k$ positive parts, written as a $k$-tuple by appending zeros as needed. Let $\ell$ be the number of positive parts of $\lambda$. For $0<\ell<k$, this means
\[
 \lambda_1>\lambda_2>\dots>\lambda_\ell>0=\lambda_{\ell+1}=\dots=\lambda_k .
\]
For $\ell=k$ we retain only the positive parts, and for $\ell=0$ all entries are zero. We write $\ell(\lambda)=\ell$ for the length of $\lambda$ and $|\lambda|=\sum_{i=1}^k\lambda_i$ for its size. The state with all entries $0$ is the \emph{empty state}, written $0$.
We write $\lambda\le\mu$ if $\lambda_i\le\mu_i$ for all $i$. For $n\ge0$, let $I_{n,k}$ denote the finite set of states with $\lambda_1\le n$. This definition also makes sense for $n=k-1$, as needed in Section~\ref{sec:gog}.
For $n\ge k-1$, the staircase is $\tau=(n,n-1,\dots,s)$, and $\tau^{[j]}$ is obtained by replacing the last part of $\tau$ by $j$, where $0\le j\le s$.
For a condition $C$, the symbol $\one_C$ is $1$ if $C$ holds and $0$ otherwise.
\end{definition}

For $n\ge k-1$ and $\lambda\in I_{n,k}$, we have $\lambda_i\le n-i+1$ whenever $1\le i\le k$. Indeed, positive parts decrease strictly, and for a zero part the bound follows from $n-i+1\ge0$. Thus, $\tau$ is the largest state of $I_{n,k}$.

\begin{definition}\label{def:ZT}
For any two states $\lambda$ and $\mu$, define
\[
 Z(\lambda,\mu)=\one_{\lambda\le\mu},\qquad T(\lambda,\mu)=\one_{\lambda\le\mu}\prod_{i=1}^{k-1}\one_{\mu_{i+1}\le\lambda_i}.
\]
Thus, $T(\lambda,\mu)=1$ means $\mu_1\ge\lambda_1\ge\mu_2\ge\lambda_2\ge\dots\ge\mu_k\ge\lambda_k$. On $I_{n,k}$, define the following vectors, with $\beta_j$ computed in decreasing order of $j$ and $\alpha_N$ in increasing order of $N$.
\begin{align}
 \rho(P)(\lambda)&=\one_{\ell(\lambda)\le1}\,P^{\lambda_1}, \qquad c(Q)(\lambda)=Q^{\,s-\lambda_k},\notag\\
 \beta_{n+1}(\lambda)&=\one_{\lambda=\tau},\qquad
 \beta_j(\lambda)=\one_{\lambda_k\ge j-k}\;Q^{\one_{\lambda_k=j-k}}\sum_{\mu\in I_{n,k}}T(\lambda,\mu)\,\beta_{j+1}(\mu)\quad(k\le j\le n),\label{eq:beta}\\
 \alpha_0(\mu)&=\one_{\mu=0},\qquad
 \alpha_N(\mu)=\one_{\mu_1\le N}\;P^{\one_{\mu_1=N}}\sum_{\lambda\le\mu}\alpha_{N-1}(\lambda)\quad(1\le N\le n).\label{eq:alpha}
\end{align}
In the transfer formulas, we restrict $Z$ and $T$ to $I_{n,k}\times I_{n,k}$. We use $\rho(P)$ and $\alpha_N$ as row vectors and $c(Q)$ and $\beta_j$ as column vectors.
\end{definition}

\subsection{Labelings as chains of states}\label{ssec:label}

We represent both kinds of trapezoids by labelings of a common board. Recall that
\[
 s=n-k+1,\qquad \tau=(n,n-1,\dots,s).
\]
The entries of $\tau$ are the row lengths of this board.

\begin{definition}[The board]
The shifted board is the set of cells \[\bB=\{(r,c)\,:\,1\le r\le k,\ r\le c\le n\}.\] The indices $r$ and $c$ specify the row and column, respectively. Row $r$ occupies columns $r,r+1,\dots,n$. Row $k$, the bottom row, has $s$ cells.
\end{definition}

\begin{definition}[Labelings]
\emph{A labeling is a map from $\bB$ to $\{1,2,\dots,m+n\}$ that is weakly increasing along rows from left to right and along columns from top to bottom.}
\begin{itemize}\setlength{\itemsep}{1pt}
\item \emph{A Gog labeling $X$ also satisfies $X(r,c)<X(r+1,c+1)$ whenever both cells are in $\bB$, and $X(r,c)\le m+c$ for all cells.
Its weight is $P^{a}Q^{b}$, where $a$ is the number of cells labeled $1$ and $b$ is the number of columns $k\le c\le n$ with $X(k,c)=m+c$.}
\item \emph{A Magog labeling $Y$ also satisfies $Y(r,c)\ge c$ for all cells.
Its weight is $P^{a}Q^{b}$, where $a$ is the number of columns $1\le c\le n$ with $Y(1,c)=c$ and $b$ is the number of columns $k\le c\le n$ with $Y(k,c)=m+n$.}
\end{itemize}
\end{definition}

\medskip
Given a Gog trapezoid $G$ and a Magog trapezoid $M$, define
\begin{equation}\label{eq:dict}
 X(r,c)=G(n+r-c,\ r),\qquad Y(r,c)=m+n+1-M(n+r-c,\ n+1-c).
\end{equation}
\begin{proposition}\label{prop:dict}
\emph{The two maps in \eqref{eq:dict} are weight-preserving bijections between trapezoids and labelings of the corresponding type.
The weights of $X$ and $Y$ are $P^{\operatorname{nmin}(G)}Q^{\operatorname{nmax}(G)}$ and $P^{\operatorname{nmax}(M)}Q^{\operatorname{nmin}(M)}$, respectively.}
\end{proposition}

\begin{proof}
\emph{Gog.} The map $(r,c)\mapsto(i,j)=(n+r-c,\,r)$ is a bijection from $\bB$ to the index set of $G$. Its inverse is $(i,j)\mapsto(j,\,n+j-i)$. The inequalities $j\le i\le n$ give $j\le n+j-i\le n$, and $j\le k$ puts the first coordinate in the required range. Under this map, the conditions on $X$ translate as follows.
\begin{itemize}[leftmargin=2em,itemsep=1pt]
\item Horizontal and vertical weak increase give $G(i,j)\le G(i-1,j)$ and $G(i,j)\le G(i+1,j+1)$, respectively.
\item Strict increase on the southeast diagonal gives $G(i,j)<G(i,j+1)$. The cap becomes $G(i,j)\le m+n+j-i$.
\item The label range follows from $1\le G(i,j)\le m+n+j-i\le m+n$. The change of indices preserves the number of entries equal to $1$.
\item The equality $X(k,c)=m+c$ corresponds to $G(i,k)=m+n-i+k$ with $i=n+k-c\in\{k,\dots,n\}$.
\end{itemize}

\emph{Magog.} The map $(r,c)\mapsto(i,j)=(n+r-c,\,n+1-c)$ is a bijection from $\bB$ to the index set of $M$. Its inverse is $(i,j)\mapsto(i-j+1,n+1-j)$. Indeed, $i-k+1\le j\le i$ gives $1\le i-j+1\le k$, and $i\le n$ and $j\ge1$ give $i-j+1\le n+1-j\le n$. Complementing each entry as in \eqref{eq:dict} reverses the inequalities, giving the following correspondences.
\begin{itemize}[leftmargin=2em,itemsep=1pt]
\item Horizontal and vertical weak increase give $M(i-1,j-1)\le M(i,j)$ and $M(i+1,j)\le M(i,j)$, respectively.
\item The bounds $c\le Y(r,c)\le m+n$ are equivalent to $1\le M(i,j)\le m+j$.
\item The equality $Y(1,c)=c$ corresponds to $M(i,i)=m+i$ with $i=n+1-c$. The equality $Y(k,c)=m+n$ corresponds to $M(j+k-1,j)=1$ with $j=n+1-c$.
\end{itemize}
\end{proof}

\begin{example}[The board labelings for the two trapezoids in Example~\ref{example1}]\label{example4} Take $m=2$, $k=4$, and $n=7$. Row $r$ runs from column $r$ to column $7$. Thus $s=4$, $\tau=(7,6,5,4)$, and $m+n=9$.

\emph{The Gog labeling $X$ for Example~\ref{example1}.} By \eqref{eq:dict}, $X(r,c)=G(7+r-c,\,r)$. Thus row $r$ contains $G(7,r),G(6,r),\dots,G(r,r)$, in this order.
{\setlength{\arraycolsep}{5pt}
\[
\begin{array}{r@{\qquad}*{7}{c}}
\scriptstyle c\,=&\scriptstyle 1&\scriptstyle 2&\scriptstyle 3&\scriptstyle 4&\scriptstyle 5&\scriptstyle 6&\scriptstyle 7\\[1pt]
\scriptstyle r=1&\mathbf{1}&\mathbf{1}&2&3&5&6&8\\[1pt]
\scriptstyle r=2&&3&3&5&7&7&9\\[1pt]
\scriptstyle r=3&&&4&5&7&8&9\\[1pt]
\scriptstyle r=4&&&&5&\underline{7}&\underline{8}&\underline{9}
\end{array}
\]}
\begin{itemize}\setlength{\itemsep}{1pt}
\item $X$ increases weakly to the right and downward and strictly along diagonals from $(r,c)$ to $(r+1,c+1)$. The cap of the cell $(r,c)$ is $m+c=2+c$.
\item \emph{The exponent $a$.} The two bold entries in row $1$ are the only entries equal to $1$, so $a=2$.
\item \emph{The exponent $b$.} The labels in row $4$ are $5,7,8,9$, and the corresponding caps are $6,7,8,9$. The three underlined entries attain their caps, so $b=3$.
\end{itemize}

\emph{The Magog labeling $Y$ for Example~\ref{example1}.} By \eqref{eq:dict}, $Y(r,c)=10-M(7+r-c,\,8-c)$.
{\setlength{\arraycolsep}{5pt}
\[
\begin{array}{r@{\qquad}*{7}{c}}
\scriptstyle c\,=&\scriptstyle 1&\scriptstyle 2&\scriptstyle 3&\scriptstyle 4&\scriptstyle 5&\scriptstyle 6&\scriptstyle 7\\[1pt]
\scriptstyle r=1&\underline{1}&3&\underline{3}&5&6&7&8\\[1pt]
\scriptstyle r=2&&4&5&5&7&9&9\\[1pt]
\scriptstyle r=3&&&6&6&9&9&9\\[1pt]
\scriptstyle r=4&&&&6&\mathbf{9}&\mathbf{9}&\mathbf{9}
\end{array}
\]}
\begin{itemize}\setlength{\itemsep}{1pt}
\item $Y$ increases weakly to the right and downward. In column $c$, its entries lie between $c$ and $m+n=9$.
\item \emph{The exponent $a$ (maxima of $M$).} Only the two underlined entries satisfy $Y(1,c)=c$, so $a=2$.
\item \emph{The exponent $b$ (minima of $M$).} The three bold entries in row $4$ have label $m+n=9$, so $b=3$.
\end{itemize}
\end{example}

\begin{example}[All labelings for $m=0$, $k=2$, $n=4$]\label{example5}Here $s=3$, $\tau=(4,3)$, and $m+n=4$.

\emph{The board.} Row $1$ has the cells $(1,1),(1,2),(1,3),(1,4)$, and row $2$ has the cells $(2,2),(2,3),(2,4)$. The allowed labels are $1,2,3,4$. We separate the two rows by a vertical bar.
For instance, $1123\,|\,234$ denotes the labeling with $1,1,2,3$ in row $1$ and $2,3,4$ in row $2$.

\emph{Gog labelings.} In addition to weak increase along rows and columns, we require $X(1,c)<X(2,c+1)$ for $1\le c\le3$ and $X(r,c)\le c$ in every cell. The weight has a factor $P$ for each cell labeled $1$ and a factor $Q$ for each $c\in\{2,3,4\}$ with $X(2,c)=c$.
The cap forces $X(1,1)=1$, and $1=X(1,1)<X(2,2)\le2$ forces $X(2,2)=2$. Hence every weight is divisible by $PQ$.
For example, $1123\,|\,234$ has two entries equal to $1$ and attains all three caps in row $2$, giving weight $P^2Q^3$.

\emph{Magog labelings.} In addition to weak increase along rows and columns, we require $Y(r,c)\ge c$ in every cell. The weight has a factor $P$ for each $c$ with $Y(1,c)=c$ and a factor $Q$ for each $c\in\{2,3,4\}$ with $Y(2,c)=4$.
Since no label exceeds $4$, the lower bounds in column $4$ force $Y(1,4)=Y(2,4)=4$. Hence every weight is divisible by $PQ$.
For example, in $1344\,|\,344$, the equality $Y(1,c)=c$ holds for $c=1,4$, and $Y(2,c)=4$ holds for $c=3,4$. The weight is therefore $P^2Q^2$.

\emph{The complete list.} There are $35$ labelings of each kind, with $11$ different weights.
\begin{center}\small\begin{tabular}{@{}lc>{\raggedright\arraybackslash}p{6.1cm}>{\raggedright\arraybackslash}p{6.1cm}@{}}
\toprule
weight & number & Gog labelings with this weight & Magog labelings with this weight\\
\midrule
$PQ^{2}$ & $2$ & $1222\,|\,233$,\ $1223\,|\,233$ & $2344\,|\,344$,\ $3344\,|\,344$\\
$PQ^{3}$ & $5$ & $1222\,|\,234$,\ $1223\,|\,234$,\ $1224\,|\,234$,\ $1233\,|\,234$,\ $1234\,|\,234$ & $2344\,|\,444$,\ $2444\,|\,444$,\ $3344\,|\,444$,\ $3444\,|\,444$,\ $4444\,|\,444$\\
$P^{2}Q$ & $2$ & $1122\,|\,223$,\ $1123\,|\,223$ & $2334\,|\,334$,\ $3334\,|\,334$\\
$P^{2}Q^{2}$ & $5$ & $1122\,|\,224$,\ $1122\,|\,233$,\ $1123\,|\,224$,\ $1123\,|\,233$,\ $1124\,|\,224$ & $1344\,|\,344$,\ $2244\,|\,244$,\ $2244\,|\,344$,\ $2334\,|\,344$,\ $3334\,|\,344$\\
$P^{2}Q^{3}$ & $5$ & $1122\,|\,234$,\ $1123\,|\,234$,\ $1124\,|\,234$,\ $1133\,|\,234$,\ $1134\,|\,234$ & $1344\,|\,444$,\ $1444\,|\,444$,\ $2244\,|\,444$,\ $2334\,|\,444$,\ $3334\,|\,444$\\
$P^{3}Q$ & $3$ & $1112\,|\,222$,\ $1112\,|\,223$,\ $1113\,|\,223$ & $1334\,|\,334$,\ $2234\,|\,234$,\ $2234\,|\,334$\\
$P^{3}Q^{2}$ & $5$ & $1112\,|\,224$,\ $1112\,|\,233$,\ $1113\,|\,224$,\ $1113\,|\,233$,\ $1114\,|\,224$ & $1244\,|\,244$,\ $1244\,|\,344$,\ $1334\,|\,344$,\ $2234\,|\,244$,\ $2234\,|\,344$\\
$P^{3}Q^{3}$ & $3$ & $1112\,|\,234$,\ $1113\,|\,234$,\ $1114\,|\,234$ & $1244\,|\,444$,\ $1334\,|\,444$,\ $2234\,|\,444$\\
$P^{4}Q$ & $2$ & $1111\,|\,222$,\ $1111\,|\,223$ & $1234\,|\,234$,\ $1234\,|\,334$\\
$P^{4}Q^{2}$ & $2$ & $1111\,|\,224$,\ $1111\,|\,233$ & $1234\,|\,244$,\ $1234\,|\,344$\\
$P^{4}Q^{3}$ & $1$ & $1111\,|\,234$ & $1234\,|\,444$\\
\bottomrule
\end{tabular}\end{center}
For each weight, the two lists have the same length, verifying Theorem~\ref{thm:main} for $(m,n,k)=(0,4,2)$. The lists are ordered lexicographically within each row. The order has no role in the comparison of weights.

\emph{The same objects as trapezoids.} By \eqref{eq:dict}, the Gog labeling $1111\,|\,234$ is the Gog trapezoid whose successive rows are $(1)$, $(1,4)$, $(1,3)$, and $(1,2)$. It has four minima and three maxima.
The Magog labeling $1234\,|\,444$ is the Magog trapezoid whose successive rows are $(1)$, $(1,2)$, $(1,3)$, and $(1,4)$. It has four maxima and three minima. Each is the unique trapezoid of its type with weight $P^4Q^3$.

 Summing the weights in either family gives
\begin{multline*}
 G_{0,4,2}(P,Q)=M_{0,4,2}(P,Q)=\\
P\,\bigl(2Q^{2} + 5Q^{3}\bigr) + P^{2}\,\bigl(2Q + 5Q^{2} + 5Q^{3}\bigr) + P^{3}\,\bigl(3Q + 5Q^{2} + 3Q^{3}\bigr) + P^{4}\,\bigl(2Q + 2Q^{2} + Q^{3}\bigr) .
\end{multline*}
This agrees with Example~\ref{example3}.
\end{example}

For a labeling $X$ and an integer $t\ge0$, let $\bB_{\le t}(X)$ be the set of cells with label at most $t$.
We abbreviate this set to $\bB_{\le t}$ when the labeling is clear.

\begin{lemma}\label{lem:chains}
\leavevmode
\begin{enumerate}[label=\textup{(\alph*)},leftmargin=2.2em,itemsep=1pt]
\item For every integer $t\ge0$, there is a unique state $\lambda^{(t)}\in I_{n,k}$ such that $\bB_{\le t}(X)$ consists, in each row $r$, of the first $\lambda^{(t)}_r$ cells of that row, that is, of the cells $(r,c)$ with $r\le c\le r+\lambda^{(t)}_r-1$.
\item $0=\lambda^{(0)}\le\lambda^{(1)}\le\dots\le\lambda^{(m+n)}=\tau$.
\item Every chain in \textup{(b)} determines a unique labeling. Assign to $(r,c)$ the least $t$ such that $\lambda^{(t)}_r\ge c-r+1$.
\end{enumerate}
\end{lemma}

\begin{proof}
(a) Since labels increase weakly to the right, every cell to the left of a cell in $\bB_{\le t}(X)$ also belongs to $\bB_{\le t}(X)$. Thus $\bB_{\le t}=\bB_{\le t}(X)$ meets row $r$ in its first $\lambda_r$ cells, for some $0\le\lambda_r\le n-r+1$.
Weak increase down columns implies that $(r+1,c)\in\bB_{\le t}$ forces $(r,c)\in\bB_{\le t}$. If $\lambda_{r+1}>0$, the last cell of row $r+1$ in $\bB_{\le t}$ lies in column $c=r+\lambda_{r+1}$, and $(r,c)\in\bB_{\le t}$ means $c\le r+\lambda_r-1$. Thus, $\lambda_r\ge\lambda_{r+1}+1$.
Hence the row lengths determine a unique state $\lambda=\lambda^{(t)}\in I_{n,k}$.

Conversely, for any $\lambda\in I_{n,k}$, the set in (a) contains the left and upper neighbors of each of its cells whenever those neighbors exist. For the upper neighbor, a cell $(r,c)$ with $r>1$ has $\lambda_r>0$, so $c\le r+\lambda_r-1\le (r-1)+\lambda_{r-1}-1$.

(b) The sets $\bB_{\le t}$ are nested, so their row lengths are weakly increasing in $t$. The set $\bB_{\le 0}$ is empty, and $\bB_{\le m+n}=\bB$ has row lengths $n-r+1=\tau_r$. This implies the desired chain of states.

(c) Given a chain, define the labels as stated. Each cell gets a label in $\{1,\dots,m+n\}$. By the closure property in (a), every existing left or upper neighbor enters the chain no later than the cell itself. Hence the labels increase weakly along rows and columns. The resulting sets $\bB_{\le t}$ recover the chain, and the first time each cell appears determines its label uniquely.
\end{proof}

\subsection{The Gog formula}\label{ssec:gog}

\begin{lemma}\label{lem:gogchain}
Let $X$ be a labeling with chain $(\lambda^{(t)})$.
\begin{enumerate}[label=\textup{(\alph*)},leftmargin=2.2em,itemsep=1pt]
\item $X(r,c)<X(r+1,c+1)$ holds whenever both cells exist if and only if $T(\lambda^{(t-1)},\lambda^{(t)})=1$ for all $1\le t\le m+n$.

\item Suppose that $X$ increases strictly along southeast diagonals. Then $X(r,c)\le m+c$ holds for all cells if and only if it holds in row $k$, that is, if and only if
$\lambda^{(m+c)}_k\ge c-k+1$ for $k\le c\le n$.

\item Suppose that $X$ is a Gog labeling. For $k\le c\le n$,  $X(k,c)=m+c$ if and only if $\lambda^{(m+c-1)}_k=c-k$.

\item If $X$ increases strictly along southeast diagonals, then the number of cells with label $1$ is $\lambda^{(1)}_1$, and $\lambda^{(1)}$ has at most one positive part.
\end{enumerate}
\end{lemma}

\begin{proof}
(a) Strict diagonal increase is equivalent to the implication $(r+1,c+1)\in\bB_{\le t}\Longrightarrow(r,c)\in\bB_{\le t-1}$ for $1\le t\le m+n$, $1\le r<k$, and $r\le c<n$. For the reverse direction, take $t=X(r+1,c+1)$.
By Lemma~\ref{lem:chains}(a), $(r+1,c+1)\in\bB_{\le t}$ means $c\le r+\lambda^{(t)}_{r+1}-1$, and $(r,c)\in\bB_{\le t-1}$ means $c\le r+\lambda^{(t-1)}_r-1$.
If $\lambda^{(t)}_{r+1}=0$, the implication is vacuous. Otherwise the largest $c$ in its premise is $r+\lambda^{(t)}_{r+1}-1\le n-1$. Thus the implication holds for all $c$ exactly when $\lambda^{(t)}_{r+1}\le\lambda^{(t-1)}_r$. Together with $\lambda^{(t-1)}\le\lambda^{(t)}$, this is $T(\lambda^{(t-1)},\lambda^{(t)})=1$.

(b) Assume the cap holds in row $k$, and let $(r,c)$ be a cell with $r<k$. We move diagonally through the cells $(r,c),(r+1,c+1),\dots,(r+j,c+j)$, and we stop when we reach row $k$ or column $n$. By (a), the labels increase strictly, so $X(r,c)\le X(r+j,c+j)-j$.
If the walk stops in row $k$, the cap in row $k$ gives $X(r+j,c+j)\le m+c+j$. If it stops in column $n$, then $j=n-c$ and $X(r+j,n)\le m+n=m+c+j$. In both cases $X(r,c)\le m+c$.
The cap $X(k,c)\le m+c$ says that $(k,c)\in\bB_{\le m+c}$, that is, $c\le k+\lambda^{(m+c)}_k-1$.

(c) $X(k,c)=m+c$ means $(k,c)\in\bB_{\le m+c}$ and $(k,c)\notin\bB_{\le m+c-1}$. The first inclusion follows from the cap. The exclusion means $\lambda^{(m+c-1)}_k\le c-k$.
For $c>k$, the cap of column $c-1$ gives $\lambda^{(m+c-1)}_k\ge c-k$. For $c=k$, the same inequality follows from nonnegativity. Thus, the second condition is $\lambda^{(m+c-1)}_k=c-k$.

(d) By (a), $T(0,\lambda^{(1)})=1$, which forces $\lambda^{(1)}_{i+1}=0$ for $1\le i<k$. The cells with label $1$ form $\bB_{\le 1}$, which has $\lambda^{(1)}_1$ cells.
\end{proof}

\begin{proposition}[The Gog transfer formula]\label{prop:gog} 
\leavevmode
\begin{enumerate}[label=\textup{(\alph*)},leftmargin=2.2em,itemsep=1pt]
\item Let $k\le j\le n+1$ and $\lambda\in I_{n,k}$. Then $\beta_j(\lambda)$ is the sum of $Q^{b}$ over all chains $(\lambda^{(t)})_{t=m+j-1}^{m+n}$ in $I_{n,k}$ starting at $\lambda$ and ending at $\tau$ such that
each step has $T=1$ and $\lambda^{(m+c)}_k\ge c-k+1$ for $\max(k,j-1)\le c\le n$. Here $b$ counts the indices $c\in\{j,\dots,n\}$ with $\lambda^{(m+c-1)}_k=c-k$.
\item If $m+k\ge2$, then $G_{m,n,k}=\rho(P)\,T^{m+k-2}\,\beta_k$.
\end{enumerate}
\end{proposition}

\begin{proof}
(a) We use downward induction on $j$. For $j=n+1$, the chain has no steps, and the only condition is $\lambda=\tau$ (the bound for $c=n$ is $\tau_k\ge s$). This is $\beta_{n+1}$.
Let $k\le j\le n$. A chain starting at $\lambda$ at time $m+j-1$ must satisfy three conditions.
\begin{itemize}[leftmargin=2em,itemsep=1pt]
\item the bound at time $m+j-1$, which says $\lambda_k\ge j-k$ (for $j=k$ this bound is $\lambda_k\ge0$, which always holds);
\item a step $\lambda\to\mu$ with $T(\lambda,\mu)=1$, where $\mu=\lambda^{(m+j)}$;
\item the conditions on the chain that starts at $\mu$ at time $m+j$. By induction, $\beta_{j+1}(\mu)$ accounts for these conditions, including the bound $\mu_k\ge j-k+1$.
\end{itemize}
The first step contributes a factor of $Q$ precisely when $\lambda_k=j-k$. This is the recursion \eqref{eq:beta}.

\medskip

(b) By Lemmas~\ref{lem:chains} and~\ref{lem:gogchain}, a Gog labeling corresponds to a chain $0=\lambda^{(0)},\lambda^{(1)},\dots,\lambda^{(m+n)}=\tau$ with $T=1$ at each step and the bounds of Lemma~\ref{lem:gogchain}(b). Its weight is $P^{\lambda^{(1)}_1}Q^{b}$ where $b$ counts the columns satisfying the equality in Lemma~\ref{lem:gogchain}(c).
Since $m+k\ge2$, the time $m+k-1$ is at least $1$. Cut the chain at the times $1$ and $m+k-1$.
\begin{itemize}[leftmargin=2em,itemsep=1pt]
\item The state $\lambda^{(1)}$ has at most one positive part, and it contributes $P^{\lambda^{(1)}_1}$. This is the entry $\rho(P)(\lambda^{(1)})$. Conversely, every state with at most one part is a successor of $0$ under $T$.
\item From time $1$ to time $m+k-1$, there are $m+k-2$ steps, each subject only to interlacing. The first required bound in row $k$ applies at time $m+k$, so these steps contribute $T^{m+k-2}$, interpreted as the identity matrix if the two cut times coincide.
\item The rest of the chain, from time $m+k-1$ on, contributes $\beta_k(\lambda^{(m+k-1)})$ by (a) with $j=k$.
\end{itemize}
\end{proof}

\begin{remark}
When $m=0$ and $k=1$, the first step both introduces the entries labeled $1$ and imposes the first cap. The second cut would occur at time $0$, before the first cut. We handle this case separately in Section~\ref{sec:proof}.
\end{remark}

\subsection{The Magog formula}\label{ssec:magog}

\begin{proposition}[The Magog transfer formula]\label{prop:magog} 
\leavevmode
\begin{enumerate}[label=\textup{(\alph*)},leftmargin=2.2em,itemsep=1pt]
\item Let $Y$ be a labeling with chain $(\mu^{(t)})$. Then $Y(r,c)\ge c$ for all cells if and only if $\mu^{(N)}_1\le N$ for every $0\le N\le n$.
In this case, for $1\le c\le n$, we have $Y(1,c)=c$ if and only if $\mu^{(c)}_1=c$.
\item The number of columns $c$ with $Y(k,c)=m+n$ is $s-\mu^{(m+n-1)}_k$.
\item For $0\le N\le n$ and $\mu\in I_{n,k}$, $\alpha_N(\mu)$ is the sum of $P^{a}$ over all chains $0=\mu^{(0)}\le\dots\le\mu^{(N)}=\mu$ with $\mu^{(j)}_1\le j$ for $0\le j\le N$. Here $a$ counts the indices $j\in\{1,\dots,N\}$ with $\mu^{(j)}_1=j$.
\item $M_{m,n,k}=\alpha_n\,Z^{m-1}\,c(Q)$ for $m\ge1$, and $M_{0,n,k}=P\,\alpha_{n-1}\,c(Q)$.
\end{enumerate}
\end{proposition}

\begin{proof}
(a) The condition $Y(r,c)\ge c$ for all cells means that, for every $N$, no cell of a column $c>N$ belongs to $\bB_{\le N}(Y)$. If $\mu^{(N)}_r>0$, the last cell of row $r$ in $\bB_{\le N}(Y)$ lies in column $r+\mu^{(N)}_r-1$. Thus, the condition is $\mu^{(N)}_r\le N-r+1$, for all rows with $\mu^{(N)}_r\ge1$.
For $r=1$, this is $\mu^{(N)}_1\le N$. For $r>1$, it follows from $r=1$, because $\mu^{(N)}_r\le\mu^{(N)}_1-(r-1)$ for a positive part of a strict partition. For $N\ge n$, the bound holds automatically.
Under the lower bound $Y(1,c)\ge c$, equality means $(1,c)\in\bB_{\le c}(Y)$, that is, $\mu^{(c)}_1\ge c$. Together with the bound $\mu^{(c)}_1\le c$, this condition is equivalent to $\mu^{(c)}_1=c$.

(b) Exactly $\mu^{(m+n-1)}_k$ of the $s$ cells in row $k$ have labels below $m+n$. The remaining $s-\mu^{(m+n-1)}_k$ cells have label $m+n$.

(c) For $N=0$, the chain consists of the empty state and has weight $1$, as required by $\alpha_0$. Now suppose $N\ge1$ and apply induction. The last state $\mu$ must satisfy $\mu_1\le N$. It contributes a factor $P$ if $\mu_1=N$. The preceding state $\lambda$ must satisfy $\lambda\le\mu$ and $\lambda_1\le N-1$. Conversely, each admissible chain ending at such a $\lambda$ extends uniquely by appending $\mu$. By induction, $\alpha_{N-1}(\lambda)=0$ for $\lambda_1>N-1$, so we may sum over all $\lambda\le\mu$. This gives \eqref{eq:alpha}.

(d) By (a), (b), and Lemma~\ref{lem:chains}, a Magog labeling is a chain from $0$ to $\tau$ with $\mu^{(N)}_1\le N$ for $N\le n$, and its weight is $P^{a}Q^{\,s-\nu_k}$, where $\nu=\mu^{(m+n-1)}$ and $a$ counts the integers $1\le N\le n$ with $\mu^{(N)}_1=N$.

Let $m\ge1$. The part of the chain up to time $n$ contributes $\alpha_n(\mu^{(n)})$. The next $m-1$ steps require only the componentwise order and contribute $Z^{m-1}$.
The last step, from $\nu$ to $\tau$, is possible for every $\nu\in I_{n,k}$ and contributes $Q^{\,s-\nu_k}=c(Q)(\nu)$.

Let $m=0$. The part of the chain up to time $n-1$ contributes $\alpha_{n-1}(\nu)$ with $\nu=\mu^{(n-1)}$. The final step ends at $\tau$. Since $\tau_1=n$, it attains the bound and contributes $P$ as well as $c(Q)(\nu)$.
\end{proof}

\begin{example}\label{ex:22b}
Let $n=k=2$, so $s=1$ and $I_{2,2}=\{(0,0),(1,0),(2,0),(2,1)\}$, in this order. The recurrences give the following entries, with column vectors displayed horizontally for convenience.
\begin{gather*}
 \beta_3=(0,0,0,1),\qquad \beta_2=(0,Q,Q,1),\\
 \alpha_0=(1,0,0,0),\qquad \alpha_1=(1,P,0,0),\qquad \alpha_2=(1,\,P+1,\,P^2+P,\,P^2+P).
\end{gather*}
For $m=0$ the two formulas give $G_{0,2,2}(P,Q)=\rho(P)\beta_2=P\cdot Q+P^2\cdot Q$, and $M_{0,2,2}(P,Q)=P\,\alpha_1c(Q)=P\,(1\cdot Q+P\cdot Q)$. Both are $P^2Q+PQ$, as in Example~\ref{ex:22}.
\end{example}

\begin{example}[The two chains] We return to Example~\ref{example4}. Each component of $\lambda^{(t)}$ counts the entries of $X$ at most $t$ in the corresponding row. The state $\mu^{(t)}$ records the same counts for $Y$.
\begin{center}\begin{tabular}{ccc}
\toprule
$t$ & $\lambda^{(t)}$ (Gog labeling $X$) & $\mu^{(t)}$ (Magog labeling $Y$)\\
\midrule
$0$ & $(0,0,0,0)$ & $(0,0,0,0)$\\
$1$ & $(2,0,0,0)$ & $(1,0,0,0)$\\
$2$ & $(3,0,0,0)$ & $(1,0,0,0)$\\
$3$ & $(4,2,0,0)$ & $(3,0,0,0)$\\
$4$ & $(4,2,1,0)$ & $(3,1,0,0)$\\
$5$ & $(5,3,2,1)$ & $(4,3,0,0)$\\
$6$ & $(6,3,2,1)$ & $(5,3,2,1)$\\
$7$ & $(6,5,3,2)$ & $(6,4,2,1)$\\
$8$ & $(7,5,4,3)$ & $(7,4,2,1)$\\
$9$ & $(7,6,5,4)$ & $(7,6,5,4)$\\
\bottomrule
\end{tabular}\end{center}
For example, the cells of $X$ with a label at most $4$ are the first $4$ cells of row $1$, the first $2$ cells of row $2$, and the first cell of row $3$. Thus $\lambda^{(4)}=(4,2,1,0)$.
Both chains start at the empty state and end at $\tau=(7,6,5,4)$.

\emph{Reading the Gog conditions from $(\lambda^{(t)})$.}
\begin{itemize}\setlength{\itemsep}{1pt}
\item \emph{Strict diagonals.} Every step has $T(\lambda^{(t-1)},\lambda^{(t)})=1$. For example, for $t=5$ the step is from $(4,2,1,0)$ to $(5,3,2,1)$, and indeed $5\ge4\ge3\ge2\ge2\ge1\ge1\ge0$.
\item \emph{Caps.} The condition is $\lambda^{(2+c)}_4\ge c-3$ for $c=4,5,6,7$. The values $\lambda^{(6)}_4,\dots,\lambda^{(9)}_4$ attain the respective lower bounds $1,2,3,4$.
\item \emph{The exponent $a$.} $a=\lambda^{(1)}_1=2$.
\item \emph{The exponent $b$.} The equality $\lambda^{(1+c)}_4=c-4$ fails at $c=4$ because $\lambda^{(5)}_4=1\ne0$. It holds at $c=5,6,7$, so $b=3$.
\end{itemize}

\emph{Reading the Magog conditions from $(\mu^{(t)})$.}
\begin{itemize}\setlength{\itemsep}{1pt}
\item \emph{The lower bounds $Y(r,c)\ge c$.} The condition is $\mu^{(N)}_1\le N$ for $0\le N\le7$. The values $\mu^{(0)}_1,\dots,\mu^{(7)}_1$ are $0,1,1,3,3,4,5,6$.
\item \emph{The exponent $a$.} Among $1\le c\le7$, only $c=1$ and $c=3$ satisfy $\mu^{(c)}_1=c$, so $a=2$.
\item \emph{The exponent $b$.} $b=s-\mu^{(8)}_4=4-1=3$.
\item \emph{Interlacing is unnecessary.} A Magog chain must respect the componentwise order and the bounds in Proposition~\ref{prop:magog}(a). Here the steps $t=6$ and $t=9$ have $T=0$. For example, the step $t=6$ is from $(4,3,0,0)$ to $(5,3,2,1)$, and $\mu^{(6)}_4=1$ is larger than $\mu^{(5)}_3=0$.
\end{itemize}
In the transfer formulas, the Gog chain is counted by $\rho(P)\,T^{4}\,\beta_4$ and the Magog chain by $\alpha_7\,Z\,c(Q)$. Indeed, $m+k-2=4$ and $m-1=1$.

\end{example}


\section{Functions, series, and ordered expansions}\label{sec:conv}

\subsection{The basic functions}\label{ssec:basic}

For indeterminates $p,q,t,z,x,y$, define
\begin{gather*}
 u(z)=z(1-z),\qquad \bar p=-\frac{p}{1-p},\qquad \sigma(p,q)=p+q-pq,\qquad h(p,q)=1-p+pq,\\
 e(p,q)=\frac{p-q}{\sigma(p,q)},\qquad H(p,t)=\frac{\sigma(p,t)\,h(t,p)}{p-t},\qquad \sX(p,q)=\frac{1}{H(p,q)}=\frac{p-q}{\sigma(p,q)\,h(q,p)},\\
 J(x,y)=x+y-3xy+x^2y^2,\qquad F(x,y)=\frac{x-y}{J(x,y)},\qquad \vartheta(p,q)=\frac{1-p-q}{(1-pq)\,h(p,q)\,h(q,p)} .
\end{gather*}
For a list $\bZ=(z_1,\dots,z_r)$, set
\begin{gather*}
 E_r=\prod_{i<j}e(z_i,z_j),\qquad \Lambda_r=\prod_{i=1}^{r}(1-z_i)^{i-1},\qquad d_r=\prod_{i=1}^{r}(1-z_i),\\
 \Delta_r=\prod_{i<j}(z_i-z_j),\qquad \Sigma_r=\prod_{i<j}\sigma(z_i,z_j).
\end{gather*}
For a list $\bC$, we also write $d(\bC)=\prod_{c\in\bC}(1-c)$ and $\pr(\bC)=\prod_{c\in\bC}c$. Empty products are $1$.

\begin{lemma}\label{lem:elem}
The following equalities are identities of rational functions. Whenever a numerical specialization is used, each rational expression must be defined after the indicated cancellations.
\leavevmode
\begin{enumerate}[label=\textup{(\alph*)},leftmargin=2.2em,itemsep=1pt]
\item $\sigma(p,q)=1-(1-p)(1-q)$. Hence $(1-p)(1-\bar p)=1$, $\sigma(p,\bar p)=0$, $\bar{\bar p}=p$, and $p+\bar p=p\bar p$.
\item $u(p)\,u(\bar p)=p\,\bar p$, and $(1-pz)(1-\bar pz)=1-p\bar p\,u(z)$.
\item $u(p)-u(q)=(p-q)(1-p-q)$.
\item  $J(u(p),u(q))=\sigma(p,q)\,(1-pq)\,h(p,q)\,h(q,p)$.
\item $F(u(p),u(q))=e(p,q)\,\vartheta(p,q)$.
\item $h(t,z)\,\sigma(z,t)=z+(1-z)^2\,u(t)$.
\item $\sigma(p,0)=p$, $h(0,p)=1$, $e(p,0)=1$, $H(p,0)=1$, $\sX(p,0)=1$, $J(x,0)=x$, $F(x,0)=1$, $\vartheta(p,0)=1$.
\end{enumerate}
\end{lemma}

\begin{proof}
(a) Expand $(1-p)(1-q)=1-p-q+pq$. With $q=\bar p$, we have $1-\bar p=1+\frac{p}{1-p}=\frac1{1-p}$. Thus, $(1-p)(1-\bar p)=1$ and $\sigma(p,\bar p)=0$, that is, $p+\bar p=p\bar p$. Finally, $-\bar p/(1-\bar p)=p$, so $\bar{\bar p}=p$.

\medskip

(b) We have $u(p)u(\bar p)=p\bar p\,(1-p)(1-\bar p)=p\bar p$. Hence $(1-pz)(1-\bar pz)=1-(p+\bar p)z+p\bar pz^2=1-p\bar p\,(z-z^2)$ by (a).

\medskip

(c) Factor the difference to obtain $u(p)-u(q)=p-q-(p^2-q^2)=(p-q)(1-p-q)$.

\medskip

(d) Write $a=p+q$ and $b=pq$. We have $u(p)+u(q)=a-a^2+2b$, $u(p)u(q)=b(1-a+b)$, and $h(p,q)h(q,p)=(1+b)^2-a(1+b)+b$. Substituting these expressions into $J$ gives \[a-a^2+2b-3b(1-a+b)+b^2(1-a+b)^2=(a-b)(1-b)((1+b)^2-a(1+b)+b),\] as required.

\medskip

(e) By (c) and (d), $F(u(p),u(q))=\dfrac{(p-q)(1-p-q)}{\sigma(p,q)(1-pq)h(p,q)h(q,p)}$.

\medskip

(f) $h(t,z)\sigma(z,t)=(1-t+tz)(z+t-zt)$. Multiplying out gives $z+t-t^2-2zt+2zt^2+z^2t-z^2t^2$, and this is $z+(1-2z+z^2)(t-t^2)$.

\medskip

(g) This follows by direct substitution.
\end{proof}

By Lemma~\ref{lem:elem}(d), each of the following three specializations makes $J(u(p),u(q))$ vanish.
\begin{equation}\label{eq:threecases}
 q=\bar p,\qquad pq=1,\qquad h(q,p)=0\ \ \bigl(\text{that is, } p=1-\tfrac1q\bigr).
\end{equation}
We use these specializations in Corollary~\ref{cor:wheel}. Interchanging $p$ and $q$ in the third one also covers $h(p,q)=0$.

\subsection{Iterated Laurent series}\label{ssec:laurent}

Let $\mathbb{L}$ be a field of characteristic zero. In our applications, we include any parameters, such as $P$, $Q$, or a second list of variables, in the coefficient field $\mathbb{L}$.

\begin{definition}\label{def:laurent}
Put $\bK_0=\mathbb{L}$ and, for $j\ge1$, let $\bK_j=\bK_{j-1}((z_j))$ be the field of formal Laurent series in $z_j$ with coefficients in $\bK_{j-1}$ and with only finitely many negative powers of $z_j$.
We write $\bK(z_1,\dots,z_k)$ for $\bK_k$ when we need to specify the variables and their order. For an empty list this denotes $\mathbb{L}$.
\end{definition}

\noindent The following facts are standard and elementary.
\begin{itemize}[leftmargin=2em,itemsep=1pt]
\item \emph{$\bK_k$ is a field.} Laurent series in one variable over a field form a field. Indeed, write a nonzero series as $z^jc(1+g)$ with $c\ne0$ and $g$ of positive order or zero. Its inverse is $z^{-j}c^{-1}\sum_{a\ge0}(-g)^a$. Iterating this construction gives the result.
\item \emph{$\bK_k$ contains the rational functions.} The inclusion $\mathbb{L}[z_1,\dots,z_k]\hookrightarrow\bK_k$ extends uniquely to an embedding of its field of fractions. Each rational function therefore has a well-defined image in $\bK_k$.
This image is called \emph{the expansion with $z_1$ first and $z_k$ last}. 
\item \emph{Coefficients.} An element of $\bK_k$ is a formal sum $\sum_{\gamma\in\Z^k}\eta_\gamma\,\bZ^\gamma$ with $\eta_\gamma\in\mathbb{L}$ and $\bZ^\gamma=z_1^{\gamma_1}\cdots z_k^{\gamma_k}$. We write $[\bZ^\gamma]f=\eta_\gamma$.
\item \emph{Coefficients in the last variable.} By Definition~\ref{def:laurent}, an element $f$ of $\bK_k$ is a series $f=\sum_{j}z_k^{\,j}f_j$ with coefficients $f_j\in\bK_{k-1}$, and $f_j=0$ for all sufficiently negative $j$. We call $f_j$ \emph{the coefficient of $z_k^{\,j}$ in $f$}. In particular, $f_0$ is the \emph{constant term of $f$ in $z_k$}. For every $\gamma$ we have $[\bZ^\gamma]f=[z_1^{\gamma_1}\cdots z_{k-1}^{\gamma_{k-1}}]\,f_{\gamma_k}$.
\item \textit{Finite sums and products of rational functions} are expanded term by term, because the embedding is a homomorphism of fields.
\end{itemize}

\begin{example}\label{ex:s}
For $i<j$, we have $\sigma(z_i,z_j)=z_i\bigl(1+(1-z_i)\,z_j/z_i\bigr)$. Thus, in $\bK_k$,
\[
 \frac{1}{\sigma(z_i,z_j)}=\frac1{z_i}\sum_{d\ge0}\Bigl(-\frac{(1-z_i)\,z_j}{z_i}\Bigr)^{d}.
\]
 In this expansion, negative powers of $z_i$ occur, whereas all exponents of $z_j$ are nonnegative.
\end{example}

\subsection{Ratio variables}\label{ssec:ratio}

\begin{lemma}[Ratio variables]\label{lem:ratio}
For $k\ge1$, introduce new variables $w_1,\dots,w_k$ by $z_i=w_1w_2\cdots w_i$. Thus $w_1=z_1$ and $w_i=z_i/z_{i-1}$ for $i\ge2$.
Write $\mathbf{w}=(w_1,\dots,w_k)$ for this ordered list.
\begin{enumerate}[label=\textup{(\alph*)},leftmargin=2.2em,itemsep=1pt]
\item $\bZ^\gamma=\mathbf{w}^\varepsilon$ with $\varepsilon_j=\gamma_j+\gamma_{j+1}+\dots+\gamma_k$. Conversely, $\gamma_j=\varepsilon_j-\varepsilon_{j+1}$, with $\varepsilon_{k+1}=0$.
\item Every power series $\sum_{\varepsilon}\eta_\varepsilon\mathbf{w}^\varepsilon$ (all $\varepsilon_j\ge0$, $\eta_\varepsilon\in\mathbb{L}$) is an element of $\bK_k$. In this way, $\mathbb{L}[[w_1,\dots,w_k]]$ is a subring of $\bK_k$.
\item Let $R$ be a rational function of $z_1,\dots,z_k$. Suppose that, written in the variables $w$, it is a quotient $A/B$ of polynomials in $w$ with $B(0)\ne0$.
Then the expansion of $R$ in $\bK_k$ is the Taylor series of $A/B$ in the variables $w$.
\end{enumerate}
\end{lemma}

\begin{proof}
(a) In $\bZ^\gamma$, the variable $w_j$ occurs through $z_j,\dots,z_k$, once in each. Its exponent is therefore $\sum_{i=j}^k\gamma_i$. Subtracting consecutive sums recovers $\gamma_j$.

(b) We argue by induction on $k$. For $k=1$, we have $\mathbb{L}[[w_1]]=\mathbb{L}[[z_1]]\subseteq\bK_1$. Suppose $k\ge2$. Let $f=\sum \eta_\varepsilon\mathbf{w}^\varepsilon$ and collect the terms with $\varepsilon_k=j$. Since $w_k^{\,j}=z_k^{\,j}\,z_{k-1}^{-j}$,
\[
 f=\sum_{j\ge0}z_k^{\,j}\;z_{k-1}^{-j}\,\widetilde f_j,\qquad \widetilde f_j=\sum_{\varepsilon:\ \varepsilon_k=j}\eta_\varepsilon\,w_1^{\varepsilon_1}\cdots w_{k-1}^{\varepsilon_{k-1}} .
\]
By induction $\widetilde f_j\in\bK_{k-1}$, and $z_{k-1}^{-j}\in\bK_{k-1}$. Thus, $f$ is a power series in $z_k$ with coefficients in $\bK_{k-1}$. This proves the inclusion for every $k\ge1$.

Addition is coefficientwise, and the coefficient of each $\mathbf{w}^\varepsilon$ in a product is a finite sum over decompositions of $\varepsilon$ into two nonnegative exponent vectors. By (a), these are exactly the terms in the corresponding product in $\bK_k$. Thus the inclusion is a ring embedding.

(c) Since $B(0)\ne0$, the series $B$ is invertible in $\mathbb{L}[[w_1,\dots,w_k]]$. By (b), its inverse is also the unique inverse of $B$ in $\bK_k$. Multiplying by $A$ proves the assertion.
\end{proof}

\begin{corollary}\label{cor:ratio}
For $k\ge1$, let $R$ be as in Lemma~\ref{lem:ratio}(c), or more generally any element of $\mathbb{L}[[w_1,\dots,w_k]]$.
\begin{enumerate}[label=\textup{(\alph*)},leftmargin=2.2em,itemsep=1pt]
\item $[\bZ^\gamma]R=[\mathbf{w}^\varepsilon]R$ with $\varepsilon$ as in Lemma~\ref{lem:ratio}(a). If any $\varepsilon_j<0$, the coefficient is zero. Otherwise, it suffices to truncate each variable $w_j$ at degree $\varepsilon_j$.
\item $[\bZ^\gamma]R=0$ unless $\gamma_j+\dots+\gamma_k\ge0$ for every $j$. In particular, $R$ has no negative powers of the last variable $z_k$, and every monomial of $R$ has total degree $\gamma_1+\dots+\gamma_k=\varepsilon_1\ge0$.
\item The constant coefficient of $R$ in $z_k$ is obtained by putting $w_k=0$. If $R=A/B$ is a rational function as in Lemma~\ref{lem:ratio}\textup{(c)}, this is the expansion, in $z_1,\dots,z_{k-1}$, of the rational function $R|_{z_k=0}$.
\end{enumerate}
\end{corollary}

\begin{proof}
Parts (a) and (b) follow from the invertible exponent correspondence in Lemma~\ref{lem:ratio}(a). For (c), we have $\gamma_k=\varepsilon_k$, so setting $w_k=0$ retains exactly the terms with $\gamma_k=0$. Since $B(0)\ne0$, the specialized denominator is still invertible, and we may specialize $A$ and $B$ separately.
\end{proof}

\begin{lemma}[Expansions of the basic factors]\label{lem:factors}
Part (a) holds for $k\ge0$, with the ring for the empty list understood to be $\mathbb{L}$. In (b) and (c), fix $1\le i<j\le k$ and let $\xi=z_j/z_i=w_{i+1}\cdots w_j$. The following expressions belong to $\mathbb{L}[[w_1,\dots,w_k]]$.
\begin{enumerate}[label=\textup{(\alph*)},leftmargin=2.2em,itemsep=1pt]
\item every ordinary power series in $z_1,\dots,z_k$, including all polynomials and the reciprocals of polynomials with nonzero constant term,
\item the three functions
\begin{gather*}
 e(z_i,z_j)=\frac{1-\xi}{1+\xi-z_j},\qquad \sX(z_i,z_j)=\frac{1-\xi}{(1+\xi-z_j)\,h(z_j,z_i)},\\
 H(z_i,z_j)=\frac{(1+\xi-z_j)\,h(z_j,z_i)}{1-\xi};
\end{gather*}
\item $F(u(z_i),u(z_j))=e(z_i,z_j)\,\vartheta(z_i,z_j)$.
\end{enumerate}
The series $e(z_i,z_j)$, $\sX(z_i,z_j)$, $H(z_i,z_j)$ and $F(u(z_i),u(z_j))$ have constant term $1$.
The reciprocal $1/\sigma(z_i,z_j)=z_i^{-1}/(1+\xi-z_j)$ lies outside this ring because its term $z_i^{-1}$ has negative total degree.
\end{lemma}

\begin{proof}
(a) Each $z_i$ is a monomial of positive degree in the $w$ variables, so formal substitution is well defined. (b) Dividing by $z_i$ gives $\sigma(z_i,z_j)/z_i=1+\xi-z_j$ and $(z_i-z_j)/z_i=1-\xi$. The polynomials $1+\xi-z_j$, $h(z_j,z_i)$ and $1-\xi$ have constant term $1$.
(c) Apply Lemma~\ref{lem:elem}(e) and use the fact that the denominator of $\vartheta$ has constant term $1$.
\end{proof}

\head{Convention.} We expand rational functions in $\bK(z_1,\dots,z_k)$ with $z_1$ first. Most expansions below are power series in the ratio variables. The proofs of Lemmas~\ref{lem:extract} and~\ref{lem:exch2} also use more general Laurent expansions.
The symbol $[\bZ^\gamma]$ always refers to this expansion. For a second list $\bA=(a_1,\dots,a_r)$ the same convention is used with $a_1$ first.
An \emph{ordinary} power series is a power series in the variables themselves.

The next lemma allows us to extract a coefficient in the first variable, even though the field is constructed by adjoining the last variable at each step.

\begin{lemma}[Extraction in the first variable]\label{lem:partial}
For $k\ge1$, let $f=\sum_\gamma \eta_\gamma\bZ^\gamma\in\bK(z_1,\dots,z_k)$ and let $j$ be an integer. Then $[z_1^{\,j}]f:=\sum_{\gamma:\ \gamma_1=j}\eta_\gamma\,z_2^{\gamma_2}\cdots z_k^{\gamma_k}$ is an element of $\bK(z_2,\dots,z_k)$.
The map $[z_1^{\,j}]$ is linear over $\bK(z_2,\dots,z_k)$, and $[\bZ^\gamma]f=[z_2^{\gamma_2}\cdots z_k^{\gamma_k}]\,[z_1^{\gamma_1}]f$. 
\end{lemma}
\begin{proof}
For $k=1$ the assertion is ordinary coefficient extraction over $\mathbb{L}$. For $k>1$, write $f=\sum_{a\ge a_0}f_a z_k^a$. By induction, each $[z_1^j]f_a$ belongs to $\bK(z_2,\dots,z_{k-1})$. Hence $\sum_{a\ge a_0}([z_1^j]f_a)z_k^a$ is a Laurent series with lower bound $a_0$, and it is exactly the indicated extraction. Each coefficient of a product in $z_k$ is a finite convolution, so the inductive linearity statement applies term by term. This gives linearity over $\bK(z_2,\dots,z_k)$. The coefficient identity follows directly from the definition.
\end{proof}



\section{The determinant \texorpdfstring{$D_b$}{D\_b} and the polynomials \texorpdfstring{$\Psi_\lambda$}{Psi}}\label{sec:given}

\subsection{The determinant}\label{ssec:det}

\begin{definition}\label{def:D} We define a family of normalized determinants by
$D_0=1$ and, for $b\ge1$,
\[
 D_b(u_1,\dots,u_b)=\frac{\det\bigl[\,u_i^{\,j}(1-u_i)^{\lfloor 3(b-1-j)/2\rfloor}\,\bigr]_{1\le i\le b,\ 0\le j<b}}{\prod_{i<j}(u_j-u_i)} .
\]
For variables $z_1,\dots,z_b$, put $\Dh_b(z_1,\dots,z_b)=D_b(u(z_1),\dots,u(z_b))$.
\end{definition}

\noindent For example, $D_1=D_2=1$, $D_3=1-u_1u_2u_3$, and $D_4=1-e_3+3e_4$, where $e_3$ and $e_4$ are the elementary symmetric polynomials of degrees $3$ and $4$ in $u_1,\dots,u_4$.

\begin{proposition}[Proposition 4.17 and Lemma 4.18 of \cite{LaiFirstProof}]\label{prop:D}
\leavevmode
\begin{enumerate}[label=\textup{(D\arabic*)},leftmargin=3em,itemsep=1pt]
\item For $b\ge0$, $D_b$ is a symmetric polynomial with integer coefficients and constant term $1$.
\item For $b\ge1$, the stability identity is $D_b(u_1,\dots,u_{b-1},0)=D_{b-1}(u_1,\dots,u_{b-1})$.
\item For $b\ge1$, the degree of $D_b$ in each variable is at most $\lfloor(b-1)/2\rfloor$.
\item For $b\ge2$ and a list $\bC$ of $b-2$ further variables, the polynomial
\[
 D_b(x,y,\bC)-D_{b-2}(\bC)\prod_{c\in\bC}(1-xyc)
\]
is a multiple of $J(x,y)$. Consequently, the two terms agree on the curve $J(x,y)=0$.
\end{enumerate}
\end{proposition}

\begin{proof}
The case $b=0$ of (D1) follows from $D_0=1$. For $b\ge1$ and $0\le j<b$, set
\[
 f_{b,j}(t)=t^{\,j}(1-t)^{\lfloor 3(b-1-j)/2\rfloor}.
\]
The entry in row $i$ and column $j$ of the numerator matrix is $f_{b,j}(u_i)$. For $b=3$, the column polynomials are $(1-t)^3$, $t(1-t)$, $t^2$. For $b=4$, they are $(1-t)^4$, $t(1-t)^3$, $t^2(1-t)$, $t^3$.
Let $\sN_b=\det[f_{b,j}(u_i)]$ be the numerator. We use the Vandermonde product with the opposite sign convention to $\Delta_b$, namely $\Delta^{\mathrm{opp}}(u_1,\dots,u_b)=\prod_{i<j}(u_j-u_i)$. Thus, $D_b=\sN_b/\Delta^{\mathrm{opp}}(u_1,\dots,u_b)$.

\medskip

(D1) Exchanging $u_i$ and $u_j$ exchanges two rows, so $\sN_b$ is alternating. At $u_j=u_i$ these rows coincide, and the determinant vanishes. Hence $u_j-u_i$ divides $\sN_b$ in $\Z[u_1,\dots,u_b]$ for every $i<j$. These factors are pairwise nonassociate primes in this ring, so their product $\Delta^{\mathrm{opp}}$ also divides $\sN_b$. The quotient $D_b$ has integer coefficients and is symmetric because the numerator and denominator are both alternating.

\medskip
(D3) Fix $i$ and consider the degree of $D_b$ in $u_i$.
\begin{itemize}[leftmargin=2em,itemsep=1pt]
\item The polynomial $f_{b,j}$ has degree $j+\lfloor 3(b-1-j)/2\rfloor$. As $j$ increases by $1$, the second term decreases by $1$ or $2$. The degree is therefore nonincreasing in $j$ and has maximum $\lfloor 3(b-1)/2\rfloor$.
\item The variable $u_i$ occurs only in row $i$ of the matrix. Thus, $\sN_b$ has degree at most $\lfloor 3(b-1)/2\rfloor$ in $u_i$.
\item $\Delta^{\mathrm{opp}}$ has degree exactly $b-1$ in $u_i$.
\end{itemize}
Thus, the degree of $D_b$ in $u_i$ is at most $\lfloor 3(b-1)/2\rfloor-(b-1)=\lfloor (b-1)/2\rfloor$.

\medskip

(D2) For $b=1$, the matrix has the single entry $f_{1,0}(u_1)=1$, and the denominator $\Delta^{\mathrm{opp}}$ is an empty product. Thus, $D_1=1=D_0$. Let $b\ge2$, and put $u_b=0$ in the identity $\sN_b=D_b\cdot\Delta^{\mathrm{opp}}$.

We have $f_{b,0}(0)=1$ and $f_{b,j}(0)=0$ for $j\ge1$. Thus, the last row of the matrix $[f_{b,j}(u_i)]$ becomes $(1,0,\dots,0)$. Expanding the determinant along this row gives $(-1)^{b+1}$ times the minor obtained by deleting the last row and first column.

The remaining submatrix has entries $f_{b,j}(u_i)$ with $1\le j<b$ and $i<b$. For $j\ge1$, we have \[f_{b,j}(t)=t\cdot f_{b-1,j-1}(t).\] Thus, row $i$ of this submatrix is $u_i$ times row $i$ of the matrix for $D_{b-1}$, and the minor is $u_1\cdots u_{b-1}\cdot\sN_{b-1}$.

For the denominator, we have \[\Delta^{\mathrm{opp}}(u_1,\dots,u_{b-1},0)=\Delta^{\mathrm{opp}}(u_1,\dots,u_{b-1})\prod_{i<b}(0-u_i),\] and the last product is $(-1)^{b-1}u_1\cdots u_{b-1}$.

The signs $(-1)^{b+1}$ and $(-1)^{b-1}$ are equal. Thus, the identity $\sN_b=D_b\cdot\Delta^{\mathrm{opp}}$ becomes
\[
 u_1\cdots u_{b-1}\cdot\sN_{b-1}=D_b(u_1,\dots,u_{b-1},0)\cdot u_1\cdots u_{b-1}\cdot\Delta^{\mathrm{opp}}(u_1,\dots,u_{b-1}).
\]
Canceling $u_1\cdots u_{b-1}$ and dividing by $\Delta^{\mathrm{opp}}(u_1,\dots,u_{b-1})$ yields the stability identity (D2).

\medskip
(D1), \textit{constant term.} Repeated application of (D2) gives $D_b(0,\dots,0)=D_0=1$.

\medskip

(D4) For $b=2$, the numerator is $(1-x)y-x(1-y)=y-x$, so $D_2=1=D_0$ and the difference vanishes. Assume $b\ge3$. We first establish the factorization at points on $J(x,y)=0$ satisfying the conditions below. We then deduce divisibility by $J(x,y)$ and remove the restrictions.

Suppose that
\begin{align}
 &\textit{$x$, $y$, and the entries of $\bC$ are complex numbers with $J(x,y)=0$,}\notag\\
 &\textit{ $x\ne y$, $x\ne0$, and $y\ne0$,}\notag\\
& \textit{ the entries of $\bC$ are distinct from one another and from $x$ and $y$.} \tag{*}
 \end{align}
  Direct expansion gives
\[
 (1-x)^3y^2-(1-y)^3x^2=-(x-y)\,J(x,y).
\]
Under $(*)$, the two ratios coincide. Set $g_*=(1-x)^3/x^2=(1-y)^3/y^2$ and define
\[
 \sG(t)=(1-t)^3-g_*\,t^2 .
\]
Then $\sG(x)=\sG(y)=0$. The cubic $\sG$ has leading coefficient $-1$ and constant term $1$. Since $x\ne y$, it is $-(t-x)(t-y)(t-t_3)$ with a third root $t_3$. Comparing the constant terms gives $xy\,t_3=1$. Hence
\[
 \sG(t)=-(t-x)(t-y)\Bigl(t-\frac1{xy}\Bigr).
\]

For $0\le j\le b-3$,
\[
 f_{b,j}(t)-g_*\,f_{b,j+2}(t)=\sG(t)\,f_{b-2,j}(t).
\]
Indeed, put $d=\lfloor 3(b-3-j)/2\rfloor$. Then $f_{b,j}(t)=t^j(1-t)^{d+3}$, $f_{b,j+2}(t)=t^{j+2}(1-t)^d$, and $f_{b-2,j}(t)=t^j(1-t)^d$. Thus, the left side is $t^{\,j}(1-t)^{d}\bigl((1-t)^3-g_*\,t^2\bigr)$.

Write $\bC=(c_1,\dots,c_{b-2})$. The rows of the numerator matrix of $D_b(x,y,\bC)$ are indexed by $t=x,y,c_1,\dots,c_{b-2}$, in that order. The row indexed by $t$ is $\bigl(f_{b,0}(t),\dots,f_{b,b-1}(t)\bigr)$.
For $j=0,1,\dots,b-3$, in increasing order, subtract $g_*$ times column $j+2$ from column $j$. At each step, column $j+2$ still has its original entries.
 The new entry in row $t$ and column $j\le b-3$ is $\sG(t)\,f_{b-2,j}(t)$.
Since $\sG(x)=\sG(y)=0$, the first $b-2$ entries in each of the first two rows vanish.
For each $c\in\bC$, the first $b-2$ entries in row $c$ are $\sG(c)$ times the corresponding row of the numerator matrix of $D_{b-2}(\bC)$.
The last two columns are unchanged. Their entries in row $t$ are $t^{b-2}(1-t)$ and $t^{b-1}$, respectively.
The following array is schematic. Its first block has one column for each $0\le j\le b-3$, and its lower block has one row for each $c\in\bC$. In particular, for $b=3$ there is only one such column ($j=0$) and one such row ($c=c_1$).
\[
 \begin{array}{c|ccc|cc}
  & j=0 & \cdots & j=b-3 & j=b-2 & j=b-1\\ \hline
 x & 0 & \cdots & 0 & x^{\,b-2}(1-x) & x^{\,b-1}\\
 y & 0 & \cdots & 0 & y^{\,b-2}(1-y) & y^{\,b-1}\\ \hline
 c_1 & \sG(c_1)f_{b-2,0}(c_1) & \cdots & \sG(c_1)f_{b-2,b-3}(c_1) & c_1^{\,b-2}(1-c_1) & c_1^{\,b-1}\\
  c_2 & \sG(c_2)f_{b-2,0}(c_2) & \cdots & \sG(c_2)f_{b-2,b-3}(c_2) & c_2^{\,b-2}(1-c_2) & c_2^{\,b-1}\\
 \vdots &  \vdots & \ddots & \vdots &  \vdots &  \vdots
 \end{array}.
\]

 In the Laplace expansion along the first two rows, only the minor in the last two columns can contribute. Its complementary minor uses the last $b-2$ rows and the first $b-2$ columns. With positions counted from $1$, the sign is $(-1)^{1+2+(b-1)+b}=+1$.
The first minor is
\[
 x^{\,b-2}(1-x)\,y^{\,b-1}-x^{\,b-1}\,y^{\,b-2}(1-y)=(xy)^{b-2}\,(y-x).
\]
The second minor is $\prod_{c\in\bC}\sG(c)$ times the numerator of $D_{b-2}(\bC)$, that is, $\prod_{c\in\bC}\sG(c)\cdot D_{b-2}(\bC)\,\Delta^{\mathrm{opp}}(\bC)$.

The denominator is $\Delta^{\mathrm{opp}}(x,y,\bC)=(y-x)\prod_{c\in\bC}(c-x)(c-y)\cdot\Delta^{\mathrm{opp}}(\bC)$. All factors are nonzero by $(*)$. Dividing yields
\[
 D_b(x,y,\bC)=(xy)^{b-2}\,D_{b-2}(\bC)\prod_{c\in\bC}\frac{\sG(c)}{(c-x)(c-y)} .
\]
Substituting \[\dfrac{\sG(c)}{(c-x)(c-y)}=-\Bigl(c-\dfrac1{xy}\Bigr)=\dfrac{1-xyc}{xy}\] and canceling the $b-2$ factors of $xy$ gives
\[
 D_b(x,y,\bC)=D_{b-2}(\bC)\prod_{c\in\bC}(1-xyc).
\]
This proves the factorization at all points satisfying $(*)$.
  The calculation required $xy\ne0$ to define $g_*$ and a nonzero Vandermonde determinant to divide. We now remove these restrictions.

Regard $x$, $y$, and the entries of $\bC$ as indeterminates again. Let $\mathsf{diff}$ be the difference in (D4). By (D1), $\mathsf{diff}\in\Z[x,y,\bC]$. We show that $J$ divides $\mathsf{diff}$ in this ring.

View $\mathsf{diff}$ and $J$ as polynomials in $y$ over $\Z[x,x^{-1},\bC]$. In particular,
\[
 J=x^2\,y^2+(1-3x)\,y+x ,
\]
whose leading coefficient $x^2$ is a unit in this ring. At each division step, if the current leading term is $a_{\mathrm{lead}}y^j$ with $j\ge2$, subtract $(a_{\mathrm{lead}}/x^2)y^{j-2}J$. This lowers the degree in $y$ and introduces only powers of $x$ in the denominator.
After finitely many steps we obtain
\[
 \mathsf{diff}=\mathsf{quo}\cdot J+\mathsf{rem},
\]
where $\deg_y\mathsf{rem}\le1$ and both $\mathsf{quo}$ and $\mathsf{rem}$ have coefficients in $\Z[x,x^{-1},\bC]$ as polynomials in $y$.

Fix $x^*\in\mathbb C\setminus\{0\}$. The discriminant of $J(x^*,y)$ in $y$ is $(1-3x^{*})^2-4(x^{*})^3=(1-x^{*})^2(1-4x^{*})$. If this discriminant is nonzero at the chosen value $x^*$, the quadratic has two distinct roots $y'$ and $y''$. Both are nonzero because their product is $1/x^{*}$. They are different from $x^{*}$ unless $J(x^{*},x^{*})=x^{*}(x^{*}-1)^2(x^{*}+2)$ is $0$.
For $x^*\notin\{0,1,\tfrac14,-2\}$, take the entries of $\bC$ pairwise distinct and outside $\{x^*,y',y''\}$. Both $(x^*,y',\bC)$ and $(x^*,y'',\bC)$ satisfy $(*)$. At both points, $\mathsf{diff}$ and $J$ vanish, so $\mathsf{rem}$ vanishes as well.
For this $x=x^*$ and these fixed entries of $\bC$, the polynomial $\mathsf{rem}$ has degree at most one in $y$ and two distinct roots, so both coefficients vanish.
Clear the powers of $x$ in each coefficient of $\mathsf{rem}$. For each admissible $x^*$, the resulting polynomial in $\bC$ vanishes outside a finite union of hyperplanes. Multiplying by the product of their defining linear forms gives a polynomial vanishing everywhere over $\mathbb C$. That product is nonzero, so the coefficient vanishes identically in $\bC$. Since this holds for infinitely many $x^*$, it vanishes identically in $x$ as well. Thus $\mathsf{rem}=0$ and $\mathsf{diff}=\mathsf{quo} J$.

Write $\mathsf{quo}=\mathsf{quo}'/x^{\,i}$ with $\mathsf{quo}'\in\Z[x,y,\bC]$ and $i\ge0$ minimal. Suppose $i>0$. Then $x^{\,i}\,\mathsf{diff}=\mathsf{quo}'\cdot J$, and the left side becomes $0$ for $x=0$. Since $J(0,y)=y$, we get $\mathsf{quo}'(0,y,\bC)\cdot y=0$, so $\mathsf{quo}'(0,y,\bC)=0$. This means that $x$ divides $\mathsf{quo}'$, contradicting the minimality of $i$. Thus $i=0$ and $\mathsf{quo}\in\Z[x,y,\bC]$.

In particular, the quotient has integer coefficients, since long division used only integer operations and division by powers of $x$, and all negative powers of $x$ have now been eliminated. 


Specializing the polynomial identity $\mathsf{diff}=\mathsf{quo} J$ at any point with $J(x,y)=0$ gives the factorization in (D4), including the points excluded by $(*)$.
\end{proof}
The examples preceding the proposition now follow directly. By (D1)--(D3), $D_2=1$, and $D_3$ and $D_4$ are symmetric and affine in each variable. Setting the last argument to zero determines every monomial omitting a variable, by symmetry. Hence $D_3=1+c\,u_1u_2u_3$ and $D_4=1+c e_3+d e_4$ for some integers $c,d$. Since $J(1,1)=0$, (D4) gives $D_3(1,1,t)=1-t$ and $D_4(1,1,t,v)=(1-t)(1-v)$. Comparing coefficients gives $c=-1$ and $d=3$.

\begin{corollary}
\label{cor:wheel}
Let $b\ge2$, and let $\bC$ be a list of $b-2$ variables.
\begin{enumerate}[label=\textup{(W\arabic*)},leftmargin=3em,itemsep=2pt]
\item $\Dh_b(p,\bar p,\bC)=\Dh_{b-2}(\bC)\displaystyle\prod_{c\in\bC}\bigl(1-p\bar p\,u(c)\bigr)$.
\item $\Dh_b(z,1/z,\bC)=\Dh_{b-2}(\bC)\displaystyle\prod_{c\in\bC}\frac{h(c,z)\,\sigma(z,c)}{z}$.
\item For $p_0=1-1/q$, $\Dh_b(p_0,q,\bC)=\Dh_{b-2}(\bC)\displaystyle\prod_{c\in\bC}\frac{h(c,q)\,\sigma(q,c)}{q}$.
\end{enumerate}
\end{corollary}

\begin{proof}
In each case, the first two arguments $p'$, $q'$ satisfy $J(u(p'),u(q'))=0$ by \eqref{eq:threecases}. Thus, Proposition~\ref{prop:D}(D4) applies with $x=u(p')$, $y=u(q')$, and the factor for $c$ is $1-u(p')u(q')u(c)$. We evaluate this factor in each of the three cases.

\medskip

(W1) By Lemma~\ref{lem:elem}(b), $1-u(p')u(q')u(c)=1-u(p)u(\bar p)u(c)=1-p\bar p u(c)$.

\medskip

(W2) We have $u(z)u(1/z)=z(1-z)\cdot\frac1z\bigl(1-\frac1z\bigr)=-\frac{(1-z)^2}{z}$. By Lemma~\ref{lem:elem}(f), the factor is $\bigl(z+(1-z)^2u(c)\bigr)/z=h(c,z)\sigma(z,c)/z$.

\medskip

(W3) Since $u(p_0)u(q)=\frac{q-1}{q}\cdot\frac1q\cdot q(1-q)=-\frac{(1-q)^2}{q}$, the factor is $\bigl(q+(1-q)^2u(c)\bigr)/q$. Applying Lemma~\ref{lem:elem}(f) with $z=q$ gives the desired identity.
\end{proof}

\subsection{The polynomials \texorpdfstring{$\Psi^k_\lambda$}{Psi}}\label{ssec:psi}

\begin{definition}\label{def:Psi} 
For $k\ge0$, let $\bZ=(z_1,\dots,z_k)$ and let $\lambda$ be a strict partition of length $\ell$, possibly empty. An \emph{ordered choice} is a list $(p_1,\dots,p_\ell)$ of $\ell$ distinct entries of $\bZ$. Let $\bC$ be the list of remaining entries. The \emph{summand} associated with this choice is
\begin{equation}\label{eq:summand}
 \Dh_{k-\ell}(\bC)\ \prod_{i=1}^{\ell}p_i^{\lambda_i}\prod_{1\le i<j\le \ell}H(p_i,p_j)\prod_{\substack{1\le i\le \ell\\ t\in\bC}}H(p_i,t) .
\end{equation}
Define $\Psi^k_\lambda(\bZ)$ as the sum of \eqref{eq:summand} over all ordered choices. The unique empty choice gives $\Psi^k_0=\Dh_k$, including $\Psi^0_0=1$. If $\ell>k$, there are no choices, so $\Psi^k_\lambda=0$.
We call the $p_i$ \emph{selected} variables and the entries of $\bC$ \emph{unselected} variables.
\end{definition}
For an ordered list of distinct variables, $\bZ\setminus z_i$ denotes the list obtained by deleting $z_i$ and keeping the other entries in their original order. We use the same convention for sublists.

\begin{proposition}[Theorem 4.23 in \cite{LaiFirstProof}]\label{prop:Psi} 
\leavevmode
\begin{enumerate}[label=\textup{(P\arabic*)},leftmargin=3em,itemsep=1pt]
\item $\Psi^k_\lambda$ is a symmetric polynomial in $z_1,\dots,z_k$ with integer coefficients.
\item For $k\ge1$, $\Psi^k_\lambda(z_1,\dots,z_{k-1},0)=\Psi^{k-1}_\lambda(z_1,\dots,z_{k-1})$. The right side is $0$ if $\ell(\lambda)=k$.
\end{enumerate}
\end{proposition}


\begin{proof}

(P1) If $\ell>k$, both assertions follow from the empty sum convention. Assume $\ell\le k$. A permutation $\pi$ of the variables acts on rational functions by substitution. It maps the summand of the ordered choice $(p_1,\dots,p_\ell)$ to the expression \eqref{eq:summand} with $\pi(p_i)$ in place of $p_i$ and with the list $\pi(\bC)$ in place of $\bC$.
The list $\pi(\bC)$ consists of the unselected variables for the new choice. Their order is immaterial because $\Dh_{k-\ell}$ is symmetric by (D1) and the final product in \eqref{eq:summand} ranges over all these variables.
Since $\pi$ acts bijectively on ordered choices, it permutes the summands. Their sum $\Psi^k_\lambda$ is therefore symmetric.

 Fix an ordered choice. Write $\bC=(t_1,\dots,t_{k-\ell})$ and $\Delta(\bC)=\prod_{a<b}(t_a-t_b)$.
Each pair of variables contains either two selected variables, one selected and one unselected variable, or two unselected variables. Grouping the factors of $\Delta_k$ accordingly gives, up to a sign depending on the ordered choice,
\[
 \Delta_k=\pm\prod_{i<j}(p_i-p_j)\prod_{i,\,t}(p_i-t)\cdot\Delta(\bC).
\]
Since $H(p,t)=\sigma(p,t)\,h(t,p)/(p-t)$, each denominator $p_i-p_j$ or $p_i-t$ in \eqref{eq:summand} occurs exactly once. Hence
\[
 \Delta_k\cdot(\text{summand})=\pm\,\Dh_{k-\ell}(\bC)\,\Delta(\bC)\prod_{i}p_i^{\lambda_i}\prod_{i<j}\sigma(p_i,p_j)\,h(p_j,p_i)\prod_{i,\,t}\sigma(p_i,t)\,h(t,p_i).
\]
By Proposition~\ref{prop:D}(D1), $\Dh_{k-\ell}(\bC)$ has integer coefficients, so the displayed expression is a polynomial with integer coefficients.

Summing over the ordered choices shows that $\Delta_k\Psi^k_\lambda$ is a polynomial with integer coefficients. It is alternating because $\Delta_k$ is alternating and $\Psi^k_\lambda$ is symmetric.
As in the proof of Proposition~\ref{prop:D}(D1), each difference $z_i-z_j$ divides this alternating polynomial over $\Z$, and the factors are pairwise relatively prime. Hence $\Delta_k$ divides $\Delta_k\Psi^k_\lambda$ over $\Z$. Canceling $\Delta_k$ shows that $\Psi^k_\lambda$ is a symmetric polynomial with integer coefficients.

\medskip

(P2) Each denominator in \eqref{eq:summand} is a product of differences of distinct indeterminates. Setting $z_k=0$ leaves a nonzero polynomial in the remaining variables, so we may specialize each summand separately. There are two cases.
\begin{itemize}[leftmargin=2em,itemsep=1pt]
\item \emph{The ordered choice selects $z_k$.} If $z_k=p_i$, the factor $p_i^{\lambda_i}$ vanishes because $\lambda_i\ge1$.
\item \emph{The ordered choice does not select $z_k$.} Then $z_k$ is an entry of $\bC$. The factors of the summand that contain $z_k$ are the factors $H(p_i,z_k)$ and the factor $\Dh_{k-\ell}(\bC)$. By Lemma~\ref{lem:elem}(g), $H(p_i,0)=1$. Since $u(0)=0$, symmetry and stability in (D1)--(D2) give $\Dh_{k-\ell-1}(\bC\setminus z_k)$ in place of $\Dh_{k-\ell}(\bC)$.
What remains is the summand of the same ordered choice for the list $(z_1,\dots,z_{k-1})$.
\end{itemize}
The surviving choices range over all ordered choices from $(z_1,\dots,z_{k-1})$, so the sum specializes to $\Psi^{k-1}_\lambda(z_1,\dots,z_{k-1})$.
If $\ell(\lambda)=k$, every ordered choice selects $z_k$, and the result is $0$. This agrees with $\Psi^{k-1}_\lambda=0$ in Definition~\ref{def:Psi}.
\end{proof}

\begin{lemma}\label{lem:Psi2}
\leavevmode
\begin{enumerate}[label=\textup{(\alph*)},leftmargin=2.2em,itemsep=2pt]
\item For $k\ge1$ and $\lambda\ne0$, let $\lambda'=(\lambda_2,\dots,\lambda_\ell)$, with $\lambda'=0$ if $\ell=1$. Grouping by the first selected variable gives 
\[
 \Psi^k_\lambda(\bZ)=\sum_{i=1}^{k}z_i^{\lambda_1}\prod_{b\ne i}H(z_i,z_b)\ \Psi^{k-1}_{\lambda'}(\bZ\setminus z_i).
\]
\item For $j\ge0$, $\Psi^1_{(j)}(t)=t^{\,j}$, where $(0)$ means the empty state.
\item $\Psi^k_\lambda$ has no terms of total degree less than $|\lambda|$. Its homogeneous part of degree $|\lambda|$ is the sum, over all ordered choices, of
\[
 \prod_{i=1}^{\ell}p_i^{\lambda_i}\prod_{1\le i<j\le \ell}\frac{p_i+p_j}{p_i-p_j}\prod_{\substack{1\le i\le \ell\\ t\in\bC}}\frac{p_i+t}{p_i-t} .
\]
\item Let $k\ge1$, let $\iota_k=(1,\dots,1)$ have $k$ entries, and let $\nu$ be a state with $k-1\le\ell(\nu)\le k$. Using the zero-padded $k$-tuple for $\nu$, we have $\Psi^k_{\nu+\iota_k}(\bZ)=z_1z_2\cdots z_k\ \Psi^k_\nu(\bZ)$.
\end{enumerate}
\end{lemma}

\begin{proof}
(a) If $\ell>k$, the left side is zero and every term on the right vanishes because $\ell(\lambda')=\ell-1>k-1$. Otherwise, fix the first selected variable $p_1=z_i$. The factors of \eqref{eq:summand} that contain $p_1$ are $p_1^{\lambda_1}$ and one factor $H(p_1,z_b)$ for every other variable $z_b$, selected or not. The remaining factors form the summand of the ordered choice $(p_2,\dots,p_\ell)$ for $\lambda'$ in the variables $\bZ\setminus z_i$.

(b) For $j\ge1$ the only ordered choice is $(t)$, with summand $\Dh_0\,t^{\,j}$. For $j=0$, $\Psi^1_0=\Dh_1=1$.

(c) For $\ell>k$, both sides are zero. Assume $\ell\le k$ and multiply \eqref{eq:summand} by $\Delta_k$. Up to a sign, $\Delta_k$ is the product of all the denominators $p_i-p_j$, $p_i-t$ and of $\Delta(\bC)$. Thus, the product is, up to that sign, the polynomial
\[
 \Dh_{k-\ell}(\bC)\,\Delta(\bC)\prod_i p_i^{\lambda_i}\prod_{i<j}\sigma(p_i,p_j)h(p_j,p_i)\prod_{i,\,t}\sigma(p_i,t)h(t,p_i).
\]
By (D1), $\Dh_{k-\ell}$ has constant term $1$, as does $h$. The lowest-degree homogeneous part of $\sigma(p,t)$ is $p+t$. The number of factors $\sigma$ is $\binom \ell2+\ell\cdot(k-\ell)$, and $\Delta(\bC)$ has degree $\binom{k-\ell}2$. The sum of these degrees is $\binom \ell2+\ell\cdot(k-\ell)+\binom{k-\ell}2=\binom k2$.
Thus, the displayed polynomial, before restoring its sign, has no terms of degree less than $|\lambda|+\binom k2$, and its homogeneous component of that degree is $\Delta(\bC)\prod p_i^{\lambda_i}\prod(p_i+p_j)\prod(p_i+t)$.
Finally, restore the sign for each ordered choice, sum over the choices, and divide by $\Delta_k$. Since $\Delta_k$ is homogeneous of degree $\binom k2$, the quotient has no terms of degree less than $|\lambda|$, and its part of degree $|\lambda|$ is the stated sum.

(d) If $\ell(\nu)=k$, every ordered choice selects all variables, and the summand for $\nu+\iota_k$ is the summand for $\nu$ times $p_1\cdots p_k=z_1\cdots z_k$.
If $\ell(\nu)=k-1$, the ordered choices for $\nu$ are the lists $(p_1,\dots,p_{k-1})$, with one unselected variable $t$ and $\Dh_1(t)=1$. Appending $t$ gives a bijection to the ordered choices for $\nu+\iota_k$. The inverse deletes the last entry.
The summand for $\nu+\iota_k$ is $\prod_{i<k}p_i^{\nu_i+1}\cdot t\cdot\prod_{i<j<k}H(p_i,p_j)\prod_{i<k}H(p_i,t)$, which is $z_1\cdots z_k$ times the summand for $\nu$.
\end{proof}

\begin{example}
For two variables put $\sigma_{12}=\sigma(z_1,z_2)$. Then $\Psi^2_0=1$, $\Psi^2_{(1)}=\sigma_{12}(1+z_1z_2)$, and $\Psi^2_{(2)}=\sigma_{12}(\sigma_{12}+z_1^2z_2+z_1z_2^2)$.
\end{example}

\section{The Cauchy identity}\label{sec:cauchy}

Throughout this section, $\bZ=(z_1,\dots,z_k)$ and $\bA=(a_1,\dots,a_r)$ are two lists of variables, with $k,r\ge0$.

\subsection{The kernel and the extraction functional}\label{ssec:kernel}

\begin{definition}\label{def:CE} We define
\[
 C_{k,r}(\bZ,\bA)=\frac{\Dh_{k+r}(\bZ,\bA)}{\prod_{i=1}^{k}\prod_{j=1}^{r}(1-z_ia_j)},\qquad \sX_r(\bA)=\prod_{1\le i<j\le r}\sX(a_i,a_j).
\]
For a strict partition $\lambda$ with $\ell(\lambda)\le r$, padded by zeros to $r$ entries, and an ordinary power series $f$ in $\bA$, define
\[
 \operatorname{Ext}_\lambda f=[\bA^\lambda]\ \sX_r(\bA)\,f(\bA).
\]
The coefficients of $f$ may lie in any vector space over $\Q$, such as $\Q[\bZ]$. We write $\operatorname{Ext}^{\bA}_\lambda$ to specify the variables. For $r=0$, both the empty product $\sX_0$ and the empty monomial are $1$, and $\operatorname{Ext}_0$ is the identity on the coefficient space.
\end{definition}

\noindent $C_{k,r}$ is an ordinary power series in $\bA$ with coefficients in $\Q[\bZ]$. It is symmetric in each list separately and satisfies $C_{k,r}(\bZ,\bA)=C_{r,k}(\bA,\bZ)$. In particular, $C_{k,0}=\Dh_k$.
By Lemma~\ref{lem:factors}, $\sX_r(\bA)$ is a power series in the ratio variables of $\bA$, with constant term $1$.

\begin{lemma}[Basic properties of $\operatorname{Ext}_\lambda$]\label{lem:Ebasic}
\leavevmode
\begin{enumerate}[label=\textup{(\alph*)},leftmargin=2.2em,itemsep=1pt]
\item $\operatorname{Ext}_\lambda f$ is a finite linear combination of coefficients of $f$. Only the terms of $f$ of total degree at most $|\lambda|$ occur. If all terms of $f$ have degree greater than $|\lambda|$, then $\operatorname{Ext}_\lambda f=0$.
\item The terms of $f$ of degree exactly $|\lambda|$ contribute $[\bA^\lambda]\,\sX_r^{[0]}(\bA)f(\bA)$, where $\sX_r^{[0]}=\prod_{i<j}\frac{a_i-a_j}{a_i+a_j}$ is the part of degree $0$ of $\sX_r$.
\item If $r\ge1$ and $\lambda_r=0$, then $\operatorname{Ext}_\lambda f$ equals the result of applying $\operatorname{Ext}_{(\lambda_1,\ldots,\lambda_{r-1})}$ to $f(a_1,\dots,a_{r-1},0)$.
\item For an ordinary power series $f$ in $\bZ$ and $\bA$, the functionals $\operatorname{Ext}^{\bZ}_\mu$ and $\operatorname{Ext}^{\bA}_\lambda$ commute.
\end{enumerate}
\end{lemma}

\begin{proof}
For an empty list the assertions follow from the conventions above. For a nonempty list, we argue as follows. (a) $\sX_rf$ is a power series in the ratio variables. By Corollary~\ref{cor:ratio}(a), the coefficient is a finite sum, and by Corollary~\ref{cor:ratio}(b) every monomial of $\sX_r$ has total degree at least $0$. Thus only terms of $f$ of total degree at most $|\lambda|$ can contribute to $\operatorname{Ext}_\lambda f$. If there are no such terms, this coefficient vanishes.

(b) By the same degree argument, a term of $f$ of degree $|\lambda|$ can only be combined with the monomials of $\sX_r$ of degree $0$. In ratio variables, these are precisely the monomials independent of $w_1$. With $\xi=a_j/a_i$ for $i<j$, set $w_1=0$ in $\sX(a_i,a_j)=\frac{1-\xi}{(1+\xi-a_j)h(a_j,a_i)}$. Since $\xi=w_{i+1}\cdots w_j$ is independent of $w_1$, the part of degree $0$ in $\sX(a_i,a_j)$ is $\frac{1-\xi}{1+\xi}=\frac{a_i-a_j}{a_i+a_j}$. Multiplying over all pairs $i<j$ gives the desired identity.

(c) By Corollary~\ref{cor:ratio}(c), the coefficient of $a_r^0$ is obtained by setting the last ratio variable $w_r$ to zero, equivalently specializing $a_r$ to zero, and $\sX(a_i,0)=1$.

(d) $\sX_k(\bZ)\sX_r(\bA)f$ is a power series in the ratio variables of both lists, and both orders compute the coefficient of the same monomial.
\end{proof}

\subsection{The extraction identity}\label{ssec:extrac}

\begin{lemma}[Extraction identity]\label{lem:extract} 
For $k,r\ge0$ and every strict partition $\lambda$ with $\ell(\lambda)\le r$,
\begin{equation}\label{eq:extract}
 \operatorname{Ext}^{\bA}_\lambda\,C_{k,r}(\bZ,\bA)=\Psi^k_\lambda(\bZ).
\end{equation}
The right side is $0$ if $\ell(\lambda)>k$.
\end{lemma}

\begin{proof}
We proceed by induction on $r$, proving the identity for all $k$ simultaneously.

For $r=0$,  we have $C_{k,0}=\Dh_k=\Psi^k_0$, and \eqref{eq:extract} follows. Now let $r\ge1$. If $\lambda_r=0$, Lemma~\ref{lem:Ebasic}(c) allows us to set $a_r=0$. By Proposition~\ref{prop:D}(D2),  \[C_{k,r}(\bZ,(a_1,\dots,a_{r-1},0))=C_{k,r-1}(\bZ,(a_1,\dots,a_{r-1})),\] so the induction hypothesis at $r-1$ gives the claim.
It remains to consider $\lambda_1>\dots>\lambda_r>0$.

Write $p=a_1$, $\bA'=(a_2,\dots,a_r)$, $\lambda'=(\lambda_2,\dots,\lambda_r)$, and
\[
 \sB(p)=C_{k,r}(\bZ,(p,\bA'))\prod_{j=2}^{r}\sX(p,a_j),\qquad\text{so that}\qquad \sX_r(\bA)\,C_{k,r}=\sX_{r-1}(\bA')\,\sB(p).
\]
Work in the field $\bK(a_1,\dots,a_r)$ over $\mathbb{L}=\Q(\bZ)$. By Lemma~\ref{lem:partial},
\begin{equation}\label{eq:split}
 \operatorname{Ext}_\lambda C_{k,r}=[\bA'^{\lambda'}]\ \sX_{r-1}(\bA')\cdot[p^{\lambda_1}]\,\sB(p),
\end{equation}
and $[p^{\lambda_1}]$ is linear over the field $\bK(a_2,\dots,a_r)$, which contains all rational functions of $\bZ$ and $\bA'$.

Regard $\sB$ as a rational function of $p$ over $\Q(\bZ,\bA')$. We first compare the degrees of its numerator and denominator.

 $\Dh_{k+r}$ is a polynomial in $u(p)$ of degree at most $\lfloor(k+r-1)/2\rfloor$ by Proposition~\ref{prop:D}(D3). Since $u(p)$ has degree $2$ in $p$,  the  degree of $\Dh_{k+r}$ in $p$ is at most $k+r-1$. The numerator $p-a_j$ of each $\sX(p,a_j)$ has degree $1$ in $p$. Thus the numerator of $\sB$ has degree at most $k+2r-2$ in $p$.

The product $\prod_i(1-z_ip)$ has degree $k$ in $p$. For each $j\ge2$, $\sigma(p,a_j)=a_j+(1-a_j)p$ and $h(a_j,p)=1-a_j+a_jp$ have degree $1$. Thus the displayed factors give a common denominator of degree $k+2r-2$. It follows that $\sB$ is regular at $p=\infty$, and its polynomial part is a constant $c_0$ independent of $p$.

The possible poles of $\sB$ are the zeros of this denominator, namely
\[
 p=\frac1{z_i}\ (\text{from $(1-z_ip)$, for $1\le i \le k$}),\]\[ p=\bar a_j\ \ (\text{from } \sigma(p,a_j)),\qquad p=1-\frac1{a_j}\ \ (\text{from } h(a_j,p)),\qquad 2\le j\le r .
\]
These $k+2(r-1)$ rational functions of $\bZ$, $\bA'$ are pairwise distinct. Thus all poles are simple.

Hence
\[
 \sB(p)=c_0+\sum_{c}\frac{b_c}{1-p/c},
\]
where $b_c=\Bigl[(1-p/c)\,\sB(p)\Bigr]_{p=c}$ is the partial fraction coefficient at $p=c$. The residue is $-c\,b_c$.
Here $c$ runs over all the possible poles, and $c_0$ and the $b_c$ are independent of $p$.

The partial fractions are identities of rational functions, so the substitutions used to compute $b_c$ are made after cancellation in the rational function field. We expand the resulting terms in $\bK(a_1,\dots,a_r)$, with $p$ first. For the last two cases, write $q=a_j$.
\begin{itemize}[leftmargin=2em,itemsep=2pt]
\item If $c=1/z_i$, then $\dfrac1{1-pz_i}=\sum_{d\ge0}z_i^{\,d}p^{\,d}$.
\item If $c=1-1/q$, then $1/c=\bar q$, and $p\bar q$ is a power series without constant term in the ratio variables. Thus, $\dfrac1{1-p\bar q}=\sum_{d\ge0}\bar q^{\,d}p^{\,d}$.
\item If $c=\bar q$, then $\bar q/p$ is a power series without constant term in the ratio variables (it is $-\frac{q/p}{1-q}$, and $q/p=w_2\cdots w_j$). Thus,
$\dfrac1{1-p/\bar q}=-\dfrac{\bar q/p}{1-\bar q/p}=-\sum_{d\ge1}\bar q^{\,d}p^{-d}$. Only negative powers of $p$ occur.
\end{itemize}
Since $\lambda_1\ge1$, the constant $c_0$ and the terms with $c=\bar a_j$ do not contribute to $[p^{\lambda_1}]$. Therefore
\begin{equation}\label{eq:pf}
 [p^{\lambda_1}]\,\sB(p)=\sum_{i=1}^{k}b_{1/z_i}\,z_i^{\lambda_1}+\sum_{j=2}^{r}b_{1-1/a_j}\,\bar a_j^{\,\lambda_1}.
\end{equation}

\medskip

Fix $1\le i\le k$ and write $z=z_i$. To evaluate $b_{1/z_i}$, first cancel the factor $1-pz$ in $(1-pz)\sB(p)$ and then set $p=1/z$. We group the resulting factors as follows.
\begin{itemize}[leftmargin=2em,itemsep=2pt]
\item The determinant $\Dh_{k+r}$ in the kernel $C_{k,r}(\bZ,(p,\bA'))$  has the two arguments $z$ and $1/z$. By Corollary~\ref{cor:wheel}(W2), it equals $\Dh_{k+r-2}(\bZ\setminus z_i,\bA')$ times one factor $h(t,z)\sigma(z,t)/z$ for every variable $t$ in the concatenated list $(\bZ\setminus z_i,\bA')$.
\item  Let $t=z_b$ with $b\ne i$. The determinant gives the factor $h(z_b,z)\sigma(z,z_b)/z$. The denominator of the kernel contains the factor $1-z_bp$, which is $(z-z_b)/z$ at $p=1/z$. The quotient of these two factors is
$\dfrac{h(z_b,z)\,\sigma(z,z_b)}{z-z_b}$, which equals $H(z_i,z_b)$.
\item Let $t=a_j$ with $j\ge2$. Three factors involve both $t$ and $z$. The determinant contributes $h(t,z)\sigma(z,t)/z$, the kernel contributes $1/(1-zt)$, and $\sB$ contains $\sX(p,t)$, which is $\sX(1/z,t)$ at $p=1/z$. Since $\sigma(1/z,t)=h(t,z)/z$ and $h(t,1/z)=\sigma(z,t)/z$, we have
$\sX(1/z,t)=\dfrac{1/z-t}{\sigma(1/z,t)\,h(t,1/z)}=\dfrac{z\,(1-zt)}{h(t,z)\,\sigma(z,t)}$. Therefore the product of the three factors is $\dfrac{h(t,z)\sigma(z,t)}{z}\cdot\dfrac{1}{1-zt}\cdot\sX(1/z,t)=1$. Thus these three factors cancel, leaving the dependence on $t$ in the smaller kernel.
\item The remaining factors combine to give the quotient of $\Dh_{k+r-2}(\bZ\setminus z_i,\bA')$ by the product of the factors $1-z_ba_j$ with $b\ne i$ and $j\ge2$. This quotient is $C_{k-1,r-1}(\bZ\setminus z_i,\bA')$.
\end{itemize}
Thus,
\begin{equation*}
 b_{1/z_i}=\prod_{b\ne i}H(z_i,z_b)\ \,C_{k-1,r-1}(\bZ\setminus z_i,\bA').
\end{equation*}
By the induction hypothesis for $r-1$, \[[\bA'^{\lambda'}]\,\sX_{r-1}(\bA')\,C_{k-1,r-1}(\bZ\setminus z_i,\bA')=\Psi^{k-1}_{\lambda'}(\bZ\setminus z_i).\]
Thus
 \begin{equation}\label{eq:extractb}
 [\bA'^{\lambda '}] \sX_{r-1}(\bA')b_{1/z_i} z_i^{\lambda_1}=z_i^{\lambda_1}\prod_{b\ne i}H(z_i,z_b)\ \Psi^{k-1}_{\lambda'}(\bZ\setminus z_i).
 \end{equation}


It remains to treat the terms with $p_0=1-1/q$, where $q=a_j$ and $2\le j\le r$. 

\begin{claim}
Every monomial of $\sX_{r-1}(\bA')\,b_{p_0}\,\bar q^{\,\lambda_1}$ has $q$-exponent at least $\lambda_1$. Since $\lambda_1>\lambda_j$, the coefficient of $\bA'^{\lambda'}$ in this product is $0$.
\end{claim}

\begin{proof}[Proof of claim]
Let $\bA''$ be $\bA$ without $a_1$ and $a_j$. We collect the factors of $\sX_{r-1}(\bA')\,(1-p/p_0)\sB(p)$ at $p=p_0$ in five groups.
\begin{itemize}[leftmargin=2em,itemsep=2pt]

\item \emph{The factor with the pole. We rewrite the factor $h(q,p)$ in the denominator of $\sX(p,q)$ as \[h(q,p)=q\,(p-p_0)=-q\,p_0\,(1-p/p_0),\] so the factor $1-p/p_0$ cancels in the product}
\[
 (1-p/p_0)\,\sX(p,q)=\frac{(1-p/p_0)\,(p-q)}{\sigma(p,q)\cdot(-q\,p_0)\,(1-p/p_0)}=\frac{p-q}{\sigma(p,q)\cdot(-q\,p_0)} .
\]
The right side has no pole at $p_0$. Its value at $p=p_0$ is $\dfrac{p_0-q}{\sigma(p_0,q)\cdot(-q\,p_0)}$.
We substitute $p_0=(q-1)/q$. This gives $p_0-q=-(1-q+q^2)/q$, $\sigma(p_0,q)=(2q-1)/q$, and $-q\,p_0=1-q$. Therefore the value is $\dfrac{1-q+q^2}{(1-2q)(1-q)}$, which is an ordinary power series in $q$.
\item \emph{Factors from the determinant.} By Corollary~\ref{cor:wheel}(W3), the determinant $\Dh_{k+r}(\bZ,\bA)$ equals $\Dh_{k+r-2}(\bZ,\bA'')$ times one factor $h(t,q)\sigma(q,t)/q$ for each $t$ in $(\bZ,\bA'')$. By Lemma~\ref{lem:elem}(f) with $z=q$, each of these factors can be written as
\[h(t,q)\sigma(q,t)/q=1+(1-q)^2u(t)/q=(1-p_0t)\bigl(1-(1-q)t\bigr).\] 
\item \emph{For $t=z_i$ with $1\le i\le k$.} The determinant contributes $(1-p_0z_i)\bigl(1-(1-q)z_i\bigr)$, and the kernel contributes the reciprocal factors $1/(1-z_ip_0)$ and $1/(1-z_iq)$. Canceling $1-p_0z_i$ gives $\dfrac{1-(1-q)z_i}{1-qz_i}$. This quotient expands in $\Q[z_i][[q]]$. The factor $1/(1-z_ip_0)=q/(z_i+(1-z_i)q)$ alone expands in $\Q(z_i)[[q]]$, with coefficient $1/z_i$ at $q^1$.
\item \emph{For $t=a_b$ with $b\ne1,j$.} The three factors involving both $q$ and $t$ are the factor $h(t,q)\sigma(q,t)/q$ of the determinant, the factor $\sX(p,t)$ of $\sB$, which is $\sX(p_0,t)$ at $p=p_0$, and the factor of $\sX_{r-1}(\bA')$ that joins $q$ and $t$. The last one is $\sX(q,t)$ if $j<b$ and $\sX(t,q)$ if $b<j$.
Substituting $p_0=(q-1)/q$ gives $p_0-t=-h(q,t)/q$, $\sigma(p_0,t)=-(1-q-t)/q$, and $h(t,p_0)=(q-t)/q$. Thus,  $\sX(p_0,t)=\dfrac{q\,h(q,t)}{(1-q-t)(q-t)}$. Multiplying and canceling the common factors gives
\begin{align*}
 \frac{h(t,q)\sigma(q,t)}{q}\,\sX(p_0,t)\,\sX(q,t)&=\frac{h(q,t)}{1-q-t}\qquad(j<b),\\
 \frac{h(t,q)\sigma(q,t)}{q}\,\sX(p_0,t)\,\sX(t,q)&=-\frac{h(t,q)}{1-q-t}\qquad(b<j).
\end{align*}
Both are ordinary power series in $q$ and $t$.
\item \emph{The remaining factors} are $\Dh_{k+r-2}(\bZ,\bA'')$, the factors $1/(1-z_ia_b)$ of the kernel with $b\ne1,j$, and the factors of $\sX_{r-1}(\bA')$ that do not contain $q$. Their product is $U_{\rm rest}=C_{k,r-2}(\bZ,\bA'')\,\sX_{r-2}(\bA'')$, which does not contain $q$.
\end{itemize}

After the cancellations in the third and fourth groups, the factors involving $q$ consist of the value in the first group and the simplified factors in the third and fourth groups. Each has an ordinary power series expansion in $\bA''$ and $q$ over $\Q(\bZ)$. Let $U_q$ be their product. Then
$\sX_{r-1}(\bA')\,b_{p_0}\,\bar q^{\,\lambda_1}=\bar q^{\,\lambda_1}\,U_q\cdot U_{\rm rest}$. Since $\bar q=-q/(1-q)$, the power $\bar q^{\,\lambda_1}$ is $q^{\lambda_1}$ times an ordinary power series in $q$. Thus, $\bar q^{\,\lambda_1}U_q$ is an ordinary power series in which every monomial has a $q$-exponent of at least $\lambda_1$. The series $U_{\rm rest}$ does not contain $q$, so multiplication by $U_{\rm rest}$ does not change exponents of $q$. This proves the claim.
\end{proof}

For $k\ge1$, combining the claim with \eqref{eq:split}, \eqref{eq:pf}, \eqref{eq:extractb}, and Lemma~\ref{lem:Psi2}(a), we obtain
\begin{align*}
 \operatorname{Ext}_\lambda C_{k,r}&=  \sum_{i=1}^{k}[\bA'^{\lambda '}] \sX_{r-1}(\bA')b_{1/z_i} z_i^{\lambda_1}+ \sum_{j=2}^{r}[\bA'^{\lambda '}] \sX_{r-1}(\bA') b_{1-1/a_j}\,\bar a_j^{\,\lambda_1}\\
 &=\sum_{i=1}^{k}[\bA'^{\lambda '}] \sX_{r-1}(\bA')b_{1/z_i} z_i^{\lambda_1}\\
&= \sum_{i=1}^{k}z_i^{\lambda_1}\prod_{b\ne i}H(z_i,z_b)\ \Psi^{k-1}_{\lambda'}(\bZ\setminus z_i)=\Psi^k_\lambda(\bZ).
\end{align*}
For $k=0$, use \eqref{eq:split} and \eqref{eq:pf} directly. There are no poles of the form $1/z_i$, and the claim eliminates the second sum, which is empty for $r=1$. This agrees with $\Psi^0_\lambda=0$ for nonempty $\lambda$.
\end{proof}

\subsection{Duality}\label{ssec:dual}

\begin{proposition}[Duality]\label{prop:dual} 
For strict partitions $\lambda$ and $\mu$ of length at most $r$, we have $\operatorname{Ext}_\lambda\,\Psi^r_\mu(\bA)=\one_{\lambda=\mu}$.
\end{proposition}

\begin{proof}
 Take $k=r$. By the symmetry of the kernel and Lemma~\ref{lem:extract} with the lists exchanged, $\Psi^r_\mu(\bA)=\operatorname{Ext}^{\bZ}_\mu C_{r,r}(\bZ,\bA)$. Thus, by Lemma~\ref{lem:Ebasic}(d) and Lemma~\ref{lem:extract},
\[
 \operatorname{Ext}^{\bA}_\lambda\Psi^r_\mu(\bA)=\operatorname{Ext}^{\bA}_\lambda\operatorname{Ext}^{\bZ}_\mu C_{r,r}=\operatorname{Ext}^{\bZ}_\mu\operatorname{Ext}^{\bA}_\lambda C_{r,r}=\operatorname{Ext}^{\bZ}_\mu\Psi^r_\lambda(\bZ).
\]
The value does not change when $\lambda$ and $\mu$ are exchanged.


If $|\mu|>|\lambda|$,  then $\operatorname{Ext}_\lambda\,\Psi^r_\mu(\bA)=0$  by Lemma~\ref{lem:Ebasic}(a) and Lemma~\ref{lem:Psi2}(c). If $|\mu|<|\lambda|$, symmetry gives the same conclusion with $\lambda$ and $\mu$ interchanged.

Suppose that $|\lambda|=|\mu|$. Let $b=\ell(\lambda)$. By Lemma~\ref{lem:Ebasic}(c) and Proposition~\ref{prop:Psi}(P2), we may set $a_{b+1}=\dots=a_r=0$. This replaces $\Psi^r_\mu$ by $\Psi^b_\mu$, which is $0$ if $\ell(\mu)>b$. Thus, we may assume $r=b$, so that all $\lambda_i>0$, and $\ell=\ell(\mu)\le b$.

By Lemma~\ref{lem:Ebasic}(b) and Lemma~\ref{lem:Psi2}(c), we seek the coefficient of $\bA^\lambda$ in the product of $\sX_b^{[0]}$ and the homogeneous component of $\Psi^b_\mu$ of degree $|\mu|$. For a fixed ordered choice $(p_1,\dots,p_\ell)$, the corresponding summand of this product is
\[
 \prod_{i<j}\frac{a_i-a_j}{a_i+a_j}\ \cdot\ \prod_{i}p_i^{\mu_i}\prod_{i<j\le \ell}\frac{p_i+p_j}{p_i-p_j}\prod_{i\le \ell,\ t\in\bC}\frac{p_i+t}{p_i-t},
\]
where $\bC$ is the list of unselected variables.
Every pair of variables that contains a selected variable occurs once in each of the two groups of factors, and the two factors cancel up to a sign. What remains is
\[
 \pm\prod_{i=1}^{\ell}p_i^{\mu_i}\prod_{\substack{i<j\\ a_i,a_j\ \text{unselected}}}\frac{a_i-a_j}{a_i+a_j}.
\]
\begin{itemize}[leftmargin=2em,itemsep=1pt]
\item \emph{If some variable is unselected,} let $a_c$ be the unselected variable with the smallest index. In every remaining pair containing $a_c$, it is the first variable, and $\frac{a_c-a_j}{a_c+a_j}=\frac{1-a_j/a_c}{1+a_j/a_c}$ contains only powers $a_c^{-d}$ with $d\ge0$. Thus, the exponent of $a_c$ is at most $0$ in every monomial, while $\lambda_c>0$. The term contributes $0$ to the coefficient of $\bA^\lambda$.
\item \emph{If all variables are selected} ($\ell=b$), then the term is $\pm\,a_{\pi(1)}^{\mu_1}\cdots a_{\pi(b)}^{\mu_b}$ for a permutation $\pi$. It equals $\bA^\lambda$ only if $\lambda_{\pi(i)}=\mu_i$ for all $i$. Both sequences decrease strictly, so $\pi$ is the identity and $\lambda=\mu$. For the identity permutation, every pair cancels with positive sign.
\end{itemize}
Thus, $\operatorname{Ext}_\lambda\,\Psi^r_\mu(\bA)$ is $1$ if $\lambda=\mu$ and $0$ otherwise. For $b=0$, both partitions are empty and the value is $\Dh_r(0,\dots,0)=1$.
\end{proof}

\begin{corollary}[Comparison of coefficients]\label{cor:compare}
Let $(\eta_\mu)$ and $(\eta'_\mu)$ be two families, indexed by the strict partitions of length at most $r$, with values in a vector space over $\Q$. If
$\sum_\mu \eta_\mu\,\Psi^r_\mu(\bA)=\sum_\mu \eta'_\mu\,\Psi^r_\mu(\bA)$ as power series in $\bA$, then $\eta_\lambda=\eta'_\lambda$ for all $\lambda$.
\end{corollary}

\begin{proof}
The sums are defined because $\Psi^r_\mu$ has no terms of degree less than $|\mu|$. We apply $\operatorname{Ext}_\lambda$ to both sides. By Lemma~\ref{lem:Ebasic}(a), only the finitely many $\mu$ with $|\mu|\le|\lambda|$ contribute. By Proposition~\ref{prop:dual}, the result is $\eta_\lambda$ on the left side and $\eta'_\lambda$ on the right side.
\end{proof}

\subsection{The Cauchy identity}\label{ssec:cauchy}

\begin{lemma}[Pair specialization]\label{lem:pair} 
Let $r\ge2$, let $\bC$ be a list of $r-2$ variables, let $p$ be a variable, and let $\lambda$ be a strict partition. Then
 \begin{equation}\label{eq:pair1}
 C_{k,r}(\bZ,(p,\bar p,\bC))=C_{k,r-2}(\bZ,\bC)\prod_{t\in\bC}\bigl(1-p\bar p\,u(t)\bigr),
 \end{equation}
\begin{equation}\label{eq:pair2}
 \Psi^r_\lambda(p,\bar p,\bC)=\Psi^{r-2}_\lambda(\bC)\prod_{t\in\bC}\bigl(1-p\bar p\,u(t)\bigr).
 \end{equation}
\end{lemma}

\begin{proof}
By Corollary~\ref{cor:wheel}(W1), $\Dh_{k+r}(\bZ,p,\bar p,\bC)=\Dh_{k+r-2}(\bZ,\bC)\prod_{i}(1-p\bar p\,u(z_i))\prod_{t}(1-p\bar p\,u(t))$. By Lemma~\ref{lem:elem}(b), $(1-z_ip)(1-z_i\bar p)=1-p\bar p\,u(z_i)$. The factor for each $z_i$ therefore cancels the two corresponding factors in the denominator of the kernel. This gives \eqref{eq:pair1}.

\medskip

To prove \eqref{eq:pair2}, first observe that both sides vanish if $\ell(\lambda)>r$. Otherwise the substitution is valid term by term in the rational function field, since $p$, $\bar p$, and the entries of $\bC$ are pairwise distinct there. Fix an ordered choice from $(p,\bar p,\bC)$ and consider its summand in $\Psi^r_\lambda(p,\bar p,\bC)$.
\begin{itemize}[leftmargin=2em,itemsep=1pt]
\item If $p$ or $\bar p$ is selected, the summand contains $H(p,\bar p)$ or $H(\bar p,p)$. Both have the factor $\sigma(p,\bar p)=0$ in the numerator. Thus, the summand is $0$.
\item If neither $p$ nor $\bar p$ is selected, let $\bC'$ be the list of unselected entries of $\bC$. Suppressing the rank of $\Dh$ when it is clear from the list, we obtain from Corollary~\ref{cor:wheel}(W1)
 \[\Dh(p,\bar p,\bC')=\Dh(\bC')\prod_{t\in \bC'}(1-p\bar p\,u(t)).\]
Since $p$ and $\bar p$ are unselected, every selected variable $q$ comes with the two factors $H(q,p)$ and $H(q,\bar p)$.
From $1-\bar p=\frac1{1-p}$, we obtain $h(\bar p,q)=\frac{1-pq}{1-p}$ and $\sigma(q,\bar p)=\frac{q-p}{1-p}$. By the symmetry between $p$ and $\bar p$, we also have $h(p,q)=\frac{1-\bar pq}{1-\bar p}$ and $\sigma(q,p)=\frac{q-\bar p}{1-\bar p}$. Hence
\[
 H(q,p)\,H(q,\bar p)=\frac{\sigma(q,p)h(p,q)}{q-p}\cdot\frac{\sigma(q,\bar p)h(\bar p,q)}{q-\bar p}=\frac{(1-pq)(1-\bar pq)}{(1-p)^2(1-\bar p)^2}=1-p\bar p\,u(q).
\]
Thus we recover the summand corresponding to the same ordered choice in $\Psi^{r-2}_\lambda(\bC)$, times one factor $1-p\bar p\,u(t)$ for every $t\in\bC$.
\end{itemize}
Summing over all ordered choices gives \eqref{eq:pair2}.
\end{proof}

\begin{theorem}[Cauchy identity]\label{thm:cauchy} 
For all $k,r\ge0$,
\begin{equation}\label{eq:cauchy}
 \sum_{\lambda:\ \ell(\lambda)\le\min(k,r)}\Psi^k_\lambda(\bZ)\,\Psi^r_\lambda(\bA)= C_{k,r}(\bZ,\bA)=\frac{\Dh_{k+r}(\bZ,\bA)}{\prod_{i=1}^{k}\prod_{j=1}^{r}(1-z_ia_j)} .
\end{equation}
The sum is over strict partitions, including the empty one. The identity holds in $\Q[[\bZ,\bA]]$.
On both sides the coefficient of a monomial in $\bA$ is a polynomial in $\bZ$, and the coefficient of a monomial in $\bZ$ is a polynomial in $\bA$.
Consequently, when we view the identity as a power series in one list, we may specialize the variables in the other list. For example, we may set $a_r=1$ for $r\ge1$ when expanding in $\bZ$.
\end{theorem}

\begin{proof}
For a fixed monomial of degree $d$ in $\bA$, only the finitely many partitions with $|\lambda|\le d$ contribute by Lemma~\ref{lem:Psi2}(c). Its coefficient is therefore a polynomial in $\bZ$. The same conclusion holds for the kernel by expanding its denominator geometrically, and both arguments apply with the lists exchanged. This justifies the stated specializations in one list when the other list remains formal.
Fix $k$ and let $\sY_r(\bA)$ be the left side minus the right side. We prove $\sY_r=0$ by induction on $r$. For $r=0$ both sides are $\Dh_k$. Assume $r\ge1$ and $\sY_b=0$ for every $0\le b<r$.

Let $\lambda$ be strict with $\ell(\lambda)\le r$. Applying $\operatorname{Ext}_\lambda$ to the left side gives $\Psi^k_\lambda(\bZ)$ by Proposition~\ref{prop:dual} (Lemma~\ref{lem:Ebasic}(a) makes the sum finite). Applying $\operatorname{Ext}_\lambda$ to the right side also gives $\Psi^k_\lambda(\bZ)$ by Lemma~\ref{lem:extract}. Thus, $\operatorname{Ext}_\lambda\sY_r=0$.

We use three properties of $\sY_r$.
\begin{itemize}[leftmargin=2em,itemsep=1pt]
\item $\sY_r$ is symmetric in $\bA$, by Proposition~\ref{prop:Psi}(P1) and Proposition~\ref{prop:D}(D1).
\item $\sY_r(a_1,\dots,a_{r-1},0)=\sY_{r-1}(a_1,\dots,a_{r-1})$, by Proposition~\ref{prop:Psi}(P2) and Proposition~\ref{prop:D}(D2).

\item For $r\ge2$, we have $\sY_r(p,\bar p,\bC)=\sY_{r-2}(\bC)\prod_{t\in\bC}(1-p\bar p\,u(t))$, by Lemma~\ref{lem:pair}. Here substitution into the series is valid because both $p$ and $\bar p$ have zero constant term. The terms with $\ell(\lambda)>r-2$ vanish after specialization.
\end{itemize}

We now show that these properties force any nonzero $\sY_r$ to have a nonzero extraction.
Suppose $\sY_r\ne0$, and let $\sY_{r,d}$ be its lowest-degree nonzero homogeneous component, of degree $d$ in $\bA$. \begin{itemize}[leftmargin=2em,itemsep=1pt]
\item By the induction hypothesis, $\sY_r(a_1,\dots,a_{r-1},0)=\sY_{r-1}(a_1,\dots,a_{r-1})=0$. Thus, $a_r$ divides $\sY_{r,d}$, and by symmetry every $a_i$ does.
\item For $r\ge2$, we have $\sY_r(p,\bar p,\bC)=\sY_{r-2}(\bC)\prod_{t\in\bC}(1-p\bar p\,u(t))=0$ by the induction hypothesis. Since $\bar p=-p-p^2-\dots$, the part of degree $d$ of $\sY_r(p,\bar p,\bC)$ is $\sY_{r,d}(p,-p,\bC)$. Thus, $\sY_{r,d}$ vanishes when $a_2=-a_1$. Hence $a_1+a_2$ divides it, and by symmetry so does every $a_i+a_j$ with $i<j$.
\item These factors are pairwise coprime. Thus, $\prod_ia_i\prod_{i<j}(a_i+a_j)$ divides $\sY_{r,d}$.
\end{itemize}

For any strict partition $\lambda$ of size $d$ and length at most $r$, parts (a) and (b) of Lemma~\ref{lem:Ebasic} show that the polynomial $\operatorname{Ext}_\lambda\sY_r$ is the coefficient of $\bA^\lambda$ in
\[
 \sX_r^{[0]}\,\sY_{r,d}=\frac{\prod_{i<j}(a_i-a_j)}{\prod_{i<j}(a_i+a_j)}\,\sY_{r,d}.
\]
Since  $\prod_ia_i\prod_{i<j}(a_i+a_j)$ divides $\sY_{r,d}$, this expression is a nonzero alternating polynomial divisible by $\prod_i a_i$.
In an alternating polynomial, a monomial with two equal exponents has coefficient $0$, and permuting the exponents changes a coefficient only by a sign. Thus, there is a nonzero coefficient at a monomial $\bA^\lambda$ with $\lambda_1>\dots>\lambda_r\ge1$, where the last inequality follows from the factor $\prod_i a_i$.
This strict partition $\lambda$ has size $d$ and satisfies $\operatorname{Ext}_\lambda\sY_r\ne0$, contradicting the vanishing of all extractions proved above. Therefore $\sY_r=0$.
\end{proof}

Recall that $d_r=\prod_{i=1}^{r}(1-z_i)$ from Section~\ref{sec:conv}, with $d_0=1$. For a list of length $k$, we write $d(\bZ)=\prod_{z\in \bZ}(1-z)$.

\begin{corollary}[The one-row sums]\label{cor:onerow} 
For a variable $y$,
\begin{equation}\label{eq:onerow}
 \sum_{j\ge0}y^{\,j}\,\Psi^k_{(j)}(\bZ)=\frac{\Dh_{k+1}(\bZ,y)}{\prod_{i=1}^{k}(1-yz_i)},\qquad\qquad \sum_{j\ge0}\Psi^k_{(j)}(\bZ)=\frac{\Dh_k(\bZ)}{d(\bZ)} .
\end{equation}
Here $(0)$ is the empty state. The first identity holds in $\Q[\bZ][[y]]$. Both identities also hold as power series in $\bZ$, with coefficients in $\Q[y]$ and $\Q$, respectively.
\end{corollary}

\begin{proof}
By Lemma~\ref{lem:Psi2}(b), the first identity is \eqref{eq:cauchy} for $r=1$. We show that the coefficient of each monomial $\bZ^\gamma$ is a polynomial in $y$ on both sides.

 Indeed, by Lemma~\ref{lem:Psi2}(c), the coefficient of $\bZ^\gamma$ on the left side is
\[ \sum_{j\ge0}y^{\,j}\,[\bZ^\gamma]\Psi^k_{(j)}(\bZ)= \sum_{0\le j\leq |\gamma|}y^{\,j}\,[\bZ^\gamma]\Psi^k_{(j)}(\bZ),\]
which is a polynomial in $y$ of degree at most $|\gamma|$.
On the right, expand the reciprocal of each denominator factor as a geometric series.
\[
 \frac1{\prod_{i=1}^k(1-yz_i)}=\prod_{i=1}^k\ \sum_{a\ge0}y^{\,a}z_i^{\,a}=\sum_{\gamma}y^{\,|\gamma|}\,\bZ^\gamma.
\]
The last sum is over all vectors $\gamma$ of $k$ nonnegative integers.
The coefficient of $\bZ^\gamma$ on the right is therefore
\[
[\bZ^\gamma] \bigl(\sum_{\nu\leq \gamma}y^{\,|\nu|}\,\bZ^\nu \bigr)\Dh_{k+1}(\bZ,y).
\]
Here $\nu\le\gamma$ means componentwise inequality. The sum is finite, and $\Dh_{k+1}(\bZ,y)$ is a polynomial by Proposition~\ref{prop:D}(D1). Hence the coefficient is a polynomial in $y$.

We may therefore set $y=1$ coefficientwise. Since $u(1)=0$, Proposition~\ref{prop:D}(D2) gives $\Dh_{k+1}(\bZ,1)=\Dh_k(\bZ)$, proving the second identity.
\end{proof}

\subsection{Interlacing as multiplication}\label{ssec:interlace}

\begin{lemma}[Local summation rule]\label{lem:local} Let $1\le b\le k$ and let $\delta=(\delta_1,\dots,\delta_b)$ be an integer vector with
\[
 \delta_1>\delta_2>\dots>\delta_{b-1}\ge\delta_b\ge1 .
\]
Only the last two entries may coincide. For $b=1$, the condition is simply $\delta_1\ge1$. Let $\operatorname{Int}(\delta)$ consist of the vectors $\gamma\in\Z^b$ satisfying the interlacing conditions
\[
 \gamma_i\ge\delta_i\ (1\le i\le b),\qquad \gamma_{i+1}\le\delta_i\ \text{ and }\ \gamma_i>\gamma_{i+1}\ (1\le i<b).
\]
For an ordered choice $(p_1,\dots,p_b)$ of distinct entries of $\bZ$, with remaining list $\bC$, put
\[\sH(p_1,\dots,p_b)=\Dh_{k-b}(\bC)\prod_{i<j}H(p_i,p_j)\prod_{i,\ t\in\bC}H(p_i,t).\] Then
\[
 \sum_{(p_1,\dots,p_b)}\sH(p_1,\dots,p_b)\sum_{\gamma\in\operatorname{Int}(\delta)}p_1^{\gamma_1}\cdots p_b^{\gamma_b}
 \;=\;\sum_{(p_1,\dots,p_b)}\sH(p_1,\dots,p_b)\prod_{i=1}^{b}\frac{p_i^{\delta_i}}{1-p_i} .
\]
After multiplication by $\Delta_k$, the identity is an equality of power series in $\bZ$.
\end{lemma}

\begin{proof}
As in the proof of Lemma~\ref{lem:Psi2}(c), multiplying $\sH$ by $\Delta_k$ cancels all denominators of the $H$-factors. Since $\Dh_{k-b}(\bC)$ is a polynomial by Proposition~\ref{prop:D}(D1), so is $\Delta_k\sH$. For each total degree, the cleared sums involve only finitely many $\gamma$ because every $\gamma_i$ is positive. Thus we may group these terms freely while retaining the common factor $\Delta_k$.

For a fixed ordered choice $(p_1,\dots,p_b)$, we have
\[
 \sum_{\gamma\in\operatorname{Up}(\delta)}\Delta_k\sH\,p_1^{\gamma_1}\cdots p_b^{\gamma_b}=\Delta_k\sH\prod_{i=1}^{b}\frac{p_i^{\delta_i}}{1-p_i}.
\]
Here $\operatorname{Up}(\delta)=\{\gamma\in\Z^b:\ \gamma_i\ge\delta_i\ \text{for all } i\}$.
Summing over all ordered choices and suppressing the common factor $\Delta_k$, we obtain
\[
\sum_{(p_1,\dots,p_b)} \sum_{\gamma\in\operatorname{Up}(\delta)}\sH\,p_1^{\gamma_1}\cdots p_b^{\gamma_b}= \sum_{(p_1,\dots,p_b)} \sH\prod_{i=1}^{b}\frac{p_i^{\delta_i}}{1-p_i}.
\]
 Thus, it suffices to show that 
 \[
\sum_{(p_1,\dots,p_b)} \sum_{\gamma\in\operatorname{Up}(\delta)\setminus \operatorname{Int}(\delta)}\sH\,p_1^{\gamma_1}\cdots p_b^{\gamma_b}= 0.
\]

We say that $\gamma\in\operatorname{Up}(\delta)$ \emph{fails at $j$} ($1\le j<b$) if $\gamma_{j+1}>\delta_j$ or $\gamma_j\le\gamma_{j+1}$. Given $\gamma_j\ge\delta_j$, this means
\[
 \gamma_{j+1}>\delta_j\qquad\text{or}\qquad \gamma_j=\gamma_{j+1}=\delta_j .
\]
A vector in $\operatorname{Up}(\delta)$ belongs to $\operatorname{Int}(\delta)$ if and only if it has no failures. We obtain the disjoint union 
\[\operatorname{Up}(\delta)\setminus \operatorname{Int}(\delta)=\bigcup_{j=1}^{b-1} \mathcal{A}_j,\]
where $\mathcal{A}_j$ consists of the vectors whose last failure occurs at $j$.

A vector $\gamma$ in $\operatorname{Up}(\delta)$ has its last failure at $j$ exactly when the following three conditions hold.
\begin{itemize}[leftmargin=2em,itemsep=1pt]
\item The entries $\gamma_1,\dots,\gamma_{j-1}$ satisfy only the bounds $\gamma_i\ge\delta_i$.
\item The pair $(\gamma_j,\gamma_{j+1})$ lies in $\mathcal P_j=\{(c,c')\in\Z^2:\ c\ge\delta_j,\ c'\ge\delta_j+1\}\cup\{(\delta_j,\delta_j)\}$. (The bound $\gamma_{j+1}\ge\delta_{j+1}$ follows, since $\delta_j\ge\delta_{j+1}$.)
\item The entries $\gamma_{j+2},\dots,\gamma_b$ satisfy the bounds $\gamma_i\ge\delta_i$, and there is no failure at $j+1,\dots,b-1$.
\end{itemize}
If $j+1<b$, the assumption on $\delta$ implies $\delta_j>\delta_{j+1}$. Every pair $(\gamma_j,\gamma_{j+1})\in\mathcal P_j$ therefore satisfies $\gamma_{j+1}\ge\delta_j>\delta_{j+1}$. Thus there is no failure at $j+1$ precisely when $\gamma_{j+2}\le\delta_{j+1}$.
The restrictions on the tail $(\gamma_{j+2},\dots,\gamma_b)$ are therefore independent of the pair $(\gamma_j,\gamma_{j+1})$. This is automatic when the tail is empty. 

Write $p=p_j$, $q=p_{j+1}$. The generating function of $\mathcal P_j$ is
\[
 \frac{p^{\delta_j}}{1-p}\cdot\frac{q^{\delta_j+1}}{1-q}+(pq)^{\delta_j}=(pq)^{\delta_j}\,\frac{q+(1-p)(1-q)}{(1-p)(1-q)}=\frac{(pq)^{\delta_j}\,h(p,q)}{(1-p)(1-q)} .
\]

Fix $j$ and pair each ordered choice with the one obtained by exchanging $p_j$ and $p_{j+1}$. We compare the contributions of the two choices to the sum  \[
\sum_{(p_1,\dots,p_b)} \sum_{\gamma\in\mathcal{A}_j}\sH\,p_1^{\gamma_1}\cdots p_b^{\gamma_b},\] with $p=p_j$ and $q=p_{j+1}$.
Since the two positions are adjacent, the product of the two factors coupling any third variable to $p$ and $q$ is unchanged by their exchange. The set of unselected variables also stays fixed. By the independence of the tail proved above, only two factors of the summed contribution can change.
\begin{itemize}
\item The function $\sH$ contains the factor $H(p,q)$ for one choice and $H(q,p)$ for the other. 
\item The sum of $p^{\gamma_j}q^{\gamma_{j+1}}$ over $(\gamma_j,\gamma_{j+1})\in\mathcal P_j$ is $(pq)^{\delta_j}h(p,q)/((1-p)(1-q))$. Exchanging $p$ and $q$ replaces $h(p,q)$ by $h(q,p)$.
\end{itemize}
The identity $\sigma(p,q)=\sigma(q,p)$ gives
\[
 H(p,q)\,h(p,q)+H(q,p)\,h(q,p)=\frac{\sigma(p,q)\,h(q,p)\,h(p,q)}{p-q}+\frac{\sigma(q,p)\,h(p,q)\,h(q,p)}{q-p}=0 .
\]
Thus the two contributions cancel.
Therefore, for every $j$, \[\sum_{(p_1,\dots,p_b)} \sum_{\gamma\in\mathcal{A}_j}\sH\,p_1^{\gamma_1}\cdots p_b^{\gamma_b}=0.\] Summing over $1\le j<b$ gives
 \[
\sum_{(p_1,\dots,p_b)} \sum_{\gamma\in\operatorname{Up}(\delta)\setminus \operatorname{Int}(\delta)}\sH\,p_1^{\gamma_1}\cdots p_b^{\gamma_b}= 0,
\]
as desired.
\end{proof}

\begin{proposition}[Interlacing as multiplication]\label{prop:inter} For every integer $k\ge1$ and every strict partition $\lambda$ with $\ell(\lambda)\le k$,
\begin{equation}\label{eq:inter}
 \sum_{\mu}T(\lambda,\mu)\,\Psi^k_\mu(\bZ)=\frac{\Psi^k_\lambda(\bZ)}{d(\bZ)}.
\end{equation}
The sum is over all states $\mu$, with no bound on $\mu_1$. The identity holds as an equality of power series in $\bZ$.
\end{proposition}

\begin{proof}
The sum is a power series because $\Psi^k_\mu$ has no terms of degree less than $|\mu|$. Let $\ell=\ell(\lambda)$. If $\ell=0$, the states $\mu$ with $T(0,\mu)=1$ are precisely $(j)$ for $j\ge0$. In this case \eqref{eq:inter} is the second identity in \eqref{eq:onerow}. Now assume $\ell\ge1$.

Taking $\mu_i=0$ for $i>k$, we see that $T(\lambda,\mu)=1$ is equivalent to \[\mu_1\ge\lambda_1\ge\mu_2\ge\dots\ge\mu_\ell\ge\lambda_\ell\ge\mu_{\ell+1}\ge0\] and $\mu_i=0$ for $i\ge \ell+2$. Thus, $\mu$ has length $\ell$ or $\ell+1$.
\begin{itemize}[leftmargin=2em,itemsep=1pt]
\item If $\mu$ has length $\ell$, then its positive parts form a vector in $\operatorname{Int}(\lambda_1,\dots,\lambda_\ell)$.
\item If $\mu$ has length $\ell+1$ (possible only when $\ell<k$), then its positive parts form a vector in $\operatorname{Int}(\lambda_1,\dots,\lambda_\ell,1)$.
\end{itemize}
Each applicable list of bounds satisfies the hypotheses of Lemma~\ref{lem:local}. In the second list, the final two bounds coincide exactly when $\lambda_\ell=1$. We call a state $\mu$ with $T(\lambda,\mu)=1$ a \emph{successor} of $\lambda$.

By Definition~\ref{def:Psi}, the sum of $\Psi^k_\mu$ over the successors of length $b$ is
$\sum_{(p_1,\dots,p_b)}\sH\sum_\gamma\prod_{i=1}^b p_i^{\gamma_i}$, with $\gamma$ ranging over $\operatorname{Int}(\lambda_1,\dots,\lambda_\ell)$ or $\operatorname{Int}(\lambda_1,\dots,\lambda_\ell,1)$. The second sum below is empty if $\ell=k$. We may carry out all the following regroupings after multiplication by $\Delta_k$, as in Lemma~\ref{lem:local}, and cancel it at the end because $\Q[[\bZ]]$ is an integral domain. The lemma gives
\begin{equation}\label{eq:inter2}
 \sum_\mu T(\lambda,\mu)\Psi^k_\mu=\sum_{(p_1,\dots,p_\ell)}\sH(p_1,\dots,p_\ell)\prod_{i\le \ell}\frac{p_i^{\lambda_i}}{1-p_i}
 +\sum_{(p_1,\dots,p_{\ell+1})}\sH(p_1,\dots,p_{\ell+1})\prod_{i\le \ell}\frac{p_i^{\lambda_i}}{1-p_i}\cdot\frac{p_{\ell+1}}{1-p_{\ell+1}} .
\end{equation}

Fix $(p_1,\dots,p_\ell)$ and let $\bC$ be the list of remaining variables. We abbreviate $\Dh_{|\bC|}(\bC)$ to $\Dh(\bC)$, and likewise for shorter lists. On a list of length $b$, $\Psi_\mu$ means $\Psi^b_\mu$. For each $q=p_{\ell+1}\in\bC$, the definition of $\sH$ gives
\[
 \sH(p_1,\dots,p_\ell,q)=\Bigl[\prod_{i<j\le \ell}H(p_i,p_j)\prod_{i\le \ell,\ t\in\bC}H(p_i,t)\Bigr]\cdot\Dh(\bC\setminus q)\prod_{t\in\bC\setminus q}H(q,t).
\]
Expanding $q/(1-q)=\sum_{j\ge1}q^j$ and applying Corollary~\ref{cor:onerow}, we obtain 
\[
 \Dh(\bC)+\sum_{q\in\bC}\frac{q}{1-q}\,\Dh(\bC\setminus q)\prod_{t\in\bC\setminus q}H(q,t)=\Psi_0(\bC)+\sum_{j\ge1}\Psi_{(j)}(\bC)=\frac{\Dh(\bC)}{d(\bC)},
\]
where the identity also holds for the empty list $\bC$ when $\ell=k$.
Substituting these two identities into \eqref{eq:inter2} gives
\begin{equation}\label{eq:inter3}
 \sum_\mu T(\lambda,\mu)\Psi^k_\mu=\sum_{(p_1,\dots,p_\ell)} \Bigl[\prod_{i<j\le \ell}H(p_i,p_j)\prod_{i\le \ell,\ t\in\bC}H(p_i,t)\Bigr] \prod_{i\le \ell}\frac{p_i^{\lambda_i}}{1-p_i} \frac{\Dh(\bC)}{d(\bC)}=\frac{\Psi^k_\lambda(\bZ)}{d(\bZ)}.
\end{equation}
The last equality uses $d(\bZ)=d(\bC)\prod_{i=1}^\ell(1-p_i)$. 
\end{proof}

\section{Coefficients of alternating families}\label{sec:coef}

We now study coefficients of ordered expansions of alternating rational functions. Throughout this section, $\mathbb{L}$ is a field of characteristic zero and may contain parameters.

\subsection{Admissible families}\label{ssec:admis}

\begin{definition}\label{def:adm} 
A family $W=(W_r)_{0\le r\le k}$, where $W_r$ is a rational function of $z_1,\dots,z_r$ over $\mathbb{L}$, is called \emph{admissible} if it has the following four properties.
\begin{enumerate}[label=\textup{(A\arabic*)},leftmargin=3em,itemsep=1pt]
\item $W_r$ is alternating, so exchanging two variables changes its sign.
\item $W_r$ can be written as $W_r=\dfrac{\mathsf{num}_r}{\mathsf{den}_r\,\Sigma_r}$ for polynomials $\mathsf{num}_r$ and $\mathsf{den}_r$ with $\mathsf{den}_r(0)\ne0$. Here $\Sigma_r=\prod_{i<j}\sigma(z_i,z_j)$ as in Section~\ref{sec:conv}.
\item (Stability.) For $r\ge1$, $W_r(z_1,\dots,z_{r-1},0)=W_{r-1}(z_1,\dots,z_{r-1})$.
\item (Pair reduction.) Let $r\ge2$ and $1\le i<r$, and write $p=z_i$, $q=z_{i+1}$. Then the function $W_r/e(p,q)$ is defined at $q=\bar p$, and
\[
 \frac{W_r}{e(p,q)}\Big|_{q=\bar p}=W_{r-2}(z_1,\dots,z_{i-1},z_{i+2},\dots,z_r).
\]
\end{enumerate}
We write $dW=(d_rW_r)_{0\le r\le k}$ and $W/d=(W_r/d_r)_{0\le r\le k}$, where $d_r=\prod_{i=1}^r(1-z_i)$ and $d_0=1$.
\end{definition}

Recall that $\displaystyle E_r=\prod_{1\le i<j \le r} e(z_i,z_j)=\prod_{1\le i<j \le r} \frac{z_i-z_j}{\sigma(z_i,z_j)}=\prod_{1\le i<j \le r} \frac{z_i-z_j}{z_i+z_j-z_iz_j}$ and
$\Lambda_r=\prod_{i=1}^{r}(1-z_i)^{i-1}$.

\begin{lemma}\label{lem:adm}
Let $W$ be admissible.
\begin{enumerate}[label=\textup{(\alph*)},leftmargin=2.2em,itemsep=1pt]
\item We can write $W_r=E_r\,\Phi_r$ for a symmetric ordinary power series $\Phi_r$ in $z_1,\dots,z_r$. Thus, $W_r$ and $W_r/\Lambda_r$ are power series in the ratio variables.
\item Both $dW$ and $W/d$ are admissible.
\end{enumerate}
\end{lemma}

\begin{proof}
(a) $\Sigma_rW_r=\mathsf{num}_r/\mathsf{den}_r$ is an ordinary power series, and it is alternating because $\Sigma_r$ is symmetric. Each homogeneous component is an alternating polynomial and is therefore divisible by $\Delta_r$, with symmetric quotient.
Thus $\Sigma_rW_r=\Delta_r\Phi_r$ with $\Phi_r$ a symmetric power series. In fact, setting any two variables equal makes $\mathsf{num}_r$ vanish because $\mathsf{den}_r$ is a unit. Hence $\Delta_r$ divides $\mathsf{num}_r$ in the polynomial ring, so $\Phi_r=(\mathsf{num}_r/\Delta_r)/\mathsf{den}_r$ is regular at the origin. We obtain $W_r=(\Delta_r/\Sigma_r)\,\Phi_r=E_r\Phi_r$. By Lemma~\ref{lem:factors}, $E_r$ and $1/\Lambda_r$ are power series in the ratio variables, and therefore so are $W_r$ and $W_r/\Lambda_r$.

(b) We check (A1)--(A4) for $dW$. The polynomial $d_r$ is symmetric, so (A1) holds. Condition (A2) holds with $\mathsf{num}_r$ replaced by $d_r\mathsf{num}_r$. Since $d_r(z_1,\dots,z_{r-1},0)=d_{r-1}$, (A3) holds. At $q=\bar p$ the two factors $(1-p)(1-\bar p)$ of $d_r$ give $1$ by Lemma~\ref{lem:elem}(a), so $d_r$ becomes $d_{r-2}$ of the other variables, and (A4) holds. The same arguments apply to $W/d$ because $d_r(0)=1$. In (A2), replace $\mathsf{den}_r$ by $d_r\mathsf{den}_r$.
\end{proof}

\begin{definition}\label{def:c}
For an admissible family $W$ and a vector $\gamma$ of $r\le k$ nonnegative integers, define
\[
 c_\gamma(W)=[z_1^{\gamma_1}\cdots z_r^{\gamma_r}]\ \frac{W_r}{\Lambda_r},\qquad \Lambda_r=\prod_{i=1}^{r}(1-z_i)^{i-1},\qquad c_{\emptyset}(W)=W_0.
\]
On a fixed state space $I_{n,k}$ we write $\mathbf{c}(W)=(c_\mu(W))_{\mu\in I_{n,k}}$ as a row vector. For a padded state $0$ we use $c_0(W)$, and for the vector of length zero we use $c_{\emptyset}(W)$.
\end{definition}

\begin{lemma}\label{lem:pad}
For every vector $\gamma$ of $r<k$ nonnegative integers, $c_{(\gamma,0)}(W)=c_\gamma(W)$. Thus padding a state $\mu$ with trailing zeros up to length $k$ leaves $c_\mu(W)$ unchanged.
\end{lemma}

\begin{proof}
The vector $(\gamma,0)$ has $r+1$ entries. Thus, Definition~\ref{def:c} uses the entry $W_{r+1}$ of the family, and
\[
 c_{(\gamma,0)}(W)=[z_1^{\gamma_1}\cdots z_r^{\gamma_r}\,z_{r+1}^{\,0}]\ R,\qquad R=\frac{W_{r+1}}{\Lambda_{r+1}} .
\]
The exponent $0$ on $z_{r+1}$ specifies that we take the constant term in the last variable.

By Lemma~\ref{lem:adm}(a), $R$ is a power series in the ratio variables $w_1,\dots,w_{r+1}$. By Corollary~\ref{cor:ratio}(b), it has no negative powers of the last variable $z_{r+1}$. Writing $R=\sum_{j\ge0}z_{r+1}^{\,j}R_j$ with $R_j\in\bK_r$, we obtain $c_{(\gamma,0)}(W)=[z_1^{\gamma_1}\cdots z_r^{\gamma_r}]\,R_0$.

By the factorization in the proof of Lemma~\ref{lem:adm}(a) and the formula for $e$ in Lemma~\ref{lem:factors}(b), $R$ is a quotient $A/B$ of polynomials in the ratio variables with $B(0)\ne0$. Thus, Corollary~\ref{cor:ratio}(c), applied with $r+1$ variables, says that $R_0$ is the expansion, in $z_1,\dots,z_r$, of the rational function $R|_{z_{r+1}=0}$.


By (A3), $W_{r+1}(z_1,\dots,z_r,0)=W_r(z_1,\dots,z_r)$. Also $\Lambda_{r+1}=\Lambda_r\cdot(1-z_{r+1})^{r}$, and this becomes $\Lambda_r$ at $z_{r+1}=0$. Thus, $R|_{z_{r+1}=0}=W_r/\Lambda_r$. Hence $R_0$ is the expansion of $W_r/\Lambda_r$, and $[z_1^{\gamma_1}\cdots z_r^{\gamma_r}]\,R_0=c_\gamma(W)$ by Definition~\ref{def:c}.
For $r=0$ this reads $c_{(0)}(W)=W_1(0)=W_0=c_\emptyset(W)$.

For a state $\mu$ with $\ell$ positive parts, repeated application of the first assertion gives the same coefficient for every padded length from $\ell$ to $k$.
\end{proof}

\subsection{Exchanging two neighboring variables}

We denote the expansion of $e(p,q)$ with $p$ first by $e^{(1)}\in\mathbb{L}((p))((q))$ and the expansion with $q$ first by $e^{(2)}\in\mathbb{L}((q))((p))$.

\begin{lemma}[The two expansions of $e(p,q)$]\label{lem:exch2} 
\leavevmode
\begin{enumerate}[label=\textup{(\alph*)},leftmargin=2.2em,itemsep=2pt]
\item $e^{(1)}=1+\dfrac{2-p}{1-p}\displaystyle\sum_{d\ge1}\bar p^{\,-d}q^{\,d}$ \quad and \quad $e^{(2)}=-\dfrac1{1-p}-\dfrac{2-p}{1-p}\displaystyle\sum_{d\ge1}\bar p^{\,d}q^{-d}$.
\item Let $c$ be a nonnegative integer and let $g=\sum_{i',j'\ge-c}g_{i',j'}\,p^{i'}q^{j'}$ be a formal series with $g_{i',j'}\in\mathbb{L}$. Then for all integers $i$, $j$,
\begin{equation}\label{eq:exch2}
 [p^{\,i}q^{\,j}]\ e^{(1)}g\ -\ [p^{\,i}q^{\,j}]\ e^{(2)}g\ =\ [p^{\,i}]\ \frac{2-p}{1-p}\ \bar p^{\,-j}\ g(p,\bar p),
\end{equation}
where $g(p,\bar p)=\sum_{i',j'}g_{i',j'}\,p^{i'}\bar p^{\,j'}$ is a Laurent series in $p$.
\end{enumerate}
\end{lemma}

\noindent Here $\bar p^{\,d}=(-p)^d(1-p)^{-d}$ is a power series in $p$ that begins with $(-p)^d$, and $\bar p^{\,-d}=(-1)^dp^{-d}(1-p)^d$ is a Laurent polynomial in $p$.

\begin{proof}
(a) As a function of $q$, $e(p,q)$ has one pole, at $q=\bar p$, because $\sigma(p,q)=(1-p)(q-\bar p)$. Since $p-q=-(q-\bar p)+(p-\bar p)$ and $p-\bar p=\frac{p(2-p)}{1-p}=-\bar p\,(2-p)$,
\[
 e(p,q)=-\frac1{1-p}-\frac{2-p}{1-p}\cdot\frac{\bar p}{q-\bar p}.
\]
In the expansion with $q$ first, $\bar p/q$ is a power series in $p$ without constant term, so \[\frac{\bar p}{q-\bar p}=\frac{\bar p/q}{1-\bar p/q}=\sum_{d\ge1}(\bar p/q)^d.\] Substituting this series into the partial fraction decomposition gives $e^{(2)}$.
In the expansion with $p$ first, $q/\bar p=-q(1-p)/p$ is a power series in $q$ without constant term, so \[\frac{\bar p}{q-\bar p}=-\frac{1}{1-q/\bar p}=-\sum_{d\ge0}(q/\bar p)^d.\] This gives $e^{(1)}$ because the constant terms combine to give $-\frac1{1-p}+\frac{2-p}{1-p}=1$.

(b) We write $g=\sum_{j'\ge-c}\widehat g_{j'}(p)\,q^{j'}$ with $\widehat g_{j'}(p)=\sum_{i'}g_{i',j'}p^{i'}$, a Laurent series in $p$ with exponents at least $-c$. Set $\widehat g_{j'}=0$ for $j'<-c$. By (a),
\begin{align*}
 [q^{\,j}]\,e^{(1)}g&=\widehat g_j+\frac{2-p}{1-p}\sum_{d\ge1}\bar p^{\,-d}\widehat g_{j-d},\\
 [q^{\,j}]\,e^{(2)}g&=-\frac{\widehat g_j}{1-p}-\frac{2-p}{1-p}\sum_{d\ge1}\bar p^{\,d}\widehat g_{j+d}.
\end{align*}
The first sum is finite because $\widehat g_{j-d}=0$ for $j-d<-c$. In the second sum, the term with index $d$ has no powers of $p$ below $d-c$, so each power receives only finitely many contributions.
Subtracting the second line from the first gives \[\frac{2-p}{1-p}\sum_{d\in\Z}\bar p^{\,-d}\widehat g_{j-d}.\] With $j'=j-d$ this is \[\frac{2-p}{1-p}\,\bar p^{\,-j}\sum_{j'}\bar p^{\,j'}\widehat g_{j'}(p)=\frac{2-p}{1-p}\,\bar p^{\,-j}g(p,\bar p).\] Taking the coefficient of $p^{\,i}$ gives \eqref{eq:exch2}.
\end{proof}

\noindent For $\bZ=(z_1,\dots,z_r)$, an expression $R$ in these variables and a fixed $i<r$, let $R^{\mathrm{sw}}$ be the result of exchanging $z_i$ and $z_{i+1}$. For $\gamma\in\Z^r$, $\gamma^{\mathrm{sw}}$ is $\gamma$ with the entries in positions $i$ and $i+1$ exchanged, and $\gamma''$ is $\gamma$ without these two entries. Finally, $\bZ''$ is the list $\bZ$ without $z_i$, $z_{i+1}$.

\begin{lemma}[Exchange in an admissible family]\label{lem:exch}
Let $W$ be admissible. Fix $2\le r\le k$ and $1\le i<r$, and set $p=z_i$ and $q=z_{i+1}$. Let $\varphi$ be an ordinary power series in $z_1,\dots,z_r$. Then for every $\gamma\in\Z^r$,
\begin{equation}\label{eq:exch}
 [\bZ^\gamma]\,W_r\varphi\ +\ [\bZ^{\gamma^{\mathrm{sw}}}]\,W_r\varphi^{\mathrm{sw}}
 \ =\ [\bZ''^{\gamma''}]\ \Bigl(W_{r-2}(\bZ'')\cdot[p^{\gamma_i}]\ \frac{2-p}{1-p}\ \bar p^{\,-\gamma_{i+1}}\ \varphi\big|_{q=\bar p}\Bigr).
\end{equation}
All coefficients on the left are taken in the expansion with $z_1$ first.
\end{lemma}

\begin{proof}
We put $\Omega_i=(W_r/e(p,q))\,\varphi$. By Lemma~\ref{lem:adm}(a), $W_r/e(p,q)=\Phi_r\prod e(z_a,z_b)$, where the product runs over all pairs $a<b$ except $(i,i+1)$. This function is unchanged by the exchange of $p$ and $q$, because $W_r$ and $e(p,q)$ both change sign.
Thus, $W_r\varphi=e(p,q)\,\Omega_i$ and $W_r\varphi^{\mathrm{sw}}=e(p,q)\,\Omega_i^{\mathrm{sw}}$.

 By Lemma~\ref{lem:factors}, $\Phi_r$, $\varphi$, and each remaining factor $e(z_a,z_b)$ are power series in the ratio variables. Hence so is $\Omega_i$. We claim that every monomial $\bZ^\zeta=z_1^{\zeta_1}\cdots z_r^{\zeta_r}$ of $\Omega_i$ satisfies
\begin{equation}\label{eq:cone}
\zeta_i+(\zeta_{i+2}+\dots+\zeta_r)\ge0,
\end{equation}
\begin{equation}\label{eq:cone2}
\zeta_{i+1}+(\zeta_{i+2}+\dots+\zeta_r)\ge0.
\end{equation}

Recall that $p=z_i$ and $q=z_{i+1}$. Let $c=\zeta_{i+2}+\dots+\zeta_r$ be the sum of the exponents of the variables after $q$. Then \eqref{eq:cone}  and \eqref{eq:cone2} say that $\zeta_i\ge-c$ and $\zeta_{i+1}\ge-c$, respectively. For fixed exponents after $q$, we therefore have a common lower bound on the exponents of $p$ and $q$. 

Inequality \eqref{eq:cone2} is the suffix bound in Corollary~\ref{cor:ratio}(b).

Inequality \eqref{eq:cone} concerns the sum of the exponents in positions $i,i+2,\dots,r$, omitting $i+1$. Since this sum is additive under multiplication of monomials, it suffices to prove the bound for every monomial of each factor of $\Omega_i$.
\begin{itemize}[leftmargin=2em,itemsep=1pt]
\item The factors $\varphi$ and $\Phi_r$ are ordinary power series. All exponents of their monomials are nonnegative, so every sum of exponents is nonnegative.
\item Let $a<b$ with $(a,b)\ne(i,i+1)$. By Lemma~\ref{lem:factors}(b), $e(z_a,z_b)=\dfrac{1-\xi}{1+\xi-z_b}$ with $\xi=z_b/z_a$, and this is a power series in $\xi$ and $z_b$. Thus, its monomials are $\xi^{\,d}z_b^{\,d'}=z_a^{-d}\,z_b^{\,d+d'}$ with $d,d'\ge0$. There are four cases.
 \begin{itemize}[leftmargin=1.5em,itemsep=1pt]
 \item If $a=i$, then $b\ge i+2$, because the pair $(i,i+1)$ does not occur. Both positions are counted, and the sum is $-d+(d+d')=d'\ge0$.
 \item If $a=i+1$, then the position $a$ is not counted and the position $b\ge i+2$ is counted. The exponent sum is $d+d'\ge0$.
\item If $a<i$, then the position $a$ is not counted. The sum is $d+d'\ge0$ if $b=i$ or $b\ge i+2$, and it is $0$ if $b<i$ or $b=i+1$.
 \item If $a\ge i+2$, then both positions are counted, and the exponent sum is $d'\ge0$.
 \end{itemize}
\end{itemize}
This proves \eqref{eq:cone}.

Consider the series supported on exponents satisfying all suffix bounds $\varepsilon_j\ge0$ of Lemma~\ref{lem:ratio}(a) together with \eqref{eq:cone}. They form a subring of the ratio power series ring because these inequalities are additive. Exchanging $\zeta_i$ and $\zeta_{i+1}$ interchanges \eqref{eq:cone} and \eqref{eq:cone2} and preserves all other suffix bounds. The exchange therefore induces a ring automorphism.
Since $p$ and $q$ are adjacent and the factor $e(p,q)$ is absent, this exchange preserves the relative order in every remaining $e$-factor. It therefore sends each factor to the expansion of the exchanged factor. Hence the expansion of $\Omega_i^{\mathrm{sw}}$ is obtained from that of $\Omega_i$ by exchanging $p$ and $q$ in every monomial.

We fix $\gamma''$ and let $c=\gamma_{i+2}+\dots+\gamma_r$. Let $g_{i',j'}$ be the coefficient in $\Omega_i$ of the monomial with exponents $i'$, $j'$ at $p$, $q$ and $\gamma''$ elsewhere, and $g=\sum g_{i',j'}p^{i'}q^{j'}$.
If $c<0$, then $g=0$ by the suffix bound in Corollary~\ref{cor:ratio}(b). Otherwise \eqref{eq:cone} and \eqref{eq:cone2} bound both exponents below by $-c$. Thus Lemma~\ref{lem:exch2}(b) applies in either case, with nonnegative bound parameter $\max\{0,c\}$. Since $e(p,q)$ contains only $p$ and $q$,
\[
 [\bZ^\gamma]\,e\,\Omega_i=[p^{\gamma_i}q^{\gamma_{i+1}}]\ e^{(1)}g .
\]
The corresponding series for $\Omega_i^{\mathrm{sw}}$ is $g(q,p)$. Thus, $[\bZ^{\gamma^{\mathrm{sw}}}]\,e\,\Omega_i^{\mathrm{sw}}=[p^{\gamma_{i+1}}q^{\gamma_i}]\ e^{(1)}(p,q)\,g(q,p)$.
We exchange the names of the variables $p$ and $q$. Then this coefficient becomes the coefficient of $q^{\gamma_{i+1}}p^{\gamma_i}$ in the product of the expansion of $e(q,p)$ with $q$ first and $g(p,q)$. Since $e(q,p)=-e(p,q)$, it equals $-[p^{\gamma_i}q^{\gamma_{i+1}}]\,e^{(2)}g$.
By \eqref{eq:exch2}, the left side of \eqref{eq:exch} is $[p^{\gamma_i}]\frac{2-p}{1-p}\bar p^{\,-\gamma_{i+1}}g(p,\bar p)$.

We justify the substitution $q=\bar p$ on the entire subring used above. For an input monomial with exponent vector $\zeta$, write $\varepsilon_a=\sum_{b=a}^{r}\zeta_b$ and $\varepsilon_{r+1}=0$. In these coordinates the suffix bounds and \eqref{eq:cone} give $0\le\varepsilon_{i+1}\le\varepsilon_i+\varepsilon_{i+2}$. Use $\widetilde w_a$ for the ratio variables of the shortened list obtained by deleting $q$, retaining the original indices $a\ne i+1$. Replacing $q$ first by $p$ simply deletes the factor with exponent $\varepsilon_{i+1}$ in the ratio monomial. Thus substituting $\bar p=-p/(1-p)$ gives
\[\bZ^\zeta\ \longmapsto\ (-1)^{\zeta_{i+1}}(1-p)^{-\zeta_{i+1}}\prod_{a\ne i+1}\widetilde w_a^{\varepsilon_a}.\]

Since $p=\widetilde w_1\cdots \widetilde w_i$, the prefactor has only nonnegative exponents in the $\widetilde w_a$. A fixed output monomial therefore bounds each $\varepsilon_a$ with $a\ne i+1$, and the preceding inequality bounds $\varepsilon_{i+1}$ as well. Only finitely many input monomials can contribute, even if $q$ is last. Each such input monomial also has only finitely many decompositions into two monomials with nonnegative ratio exponents. Consequently the multiplicative monomial rule extends by finite coefficientwise sums to a ring homomorphism into the power series ring in the $\widetilde w_a$. It sends the expansion of each factor of $\Omega_i$ to the expansion of the specialized factor, for the following reasons.
\begin{itemize}[leftmargin=2em,itemsep=1pt]
\item For an ordinary power series this holds because $\bar p$ is a power series in $p$ without constant term.
\item A factor $e(z_a,q)$ with $a<i$ is a power series in $q/z_a$ and $q$. After the substitution, $\bar p/z_a$ is again a series without constant term in the ratio variables.
\item A factor $e(q,z_b)$ with $b>i+1$ is a power series in $z_b/q$ and $z_b$. After the substitution, $z_b/\bar p=-(1-p)\,z_b/p$ is again a series without constant term in the ratio variables.
\item Factors independent of $q$ are unchanged.
\end{itemize}
Thus, $g(p,\bar p)$ is the coefficient of $\bZ''^{\gamma''}$ in the specialized series $\Omega_i|_{q=\bar p}$. By the pair reduction property (A4), $\Omega_i|_{q=\bar p}=W_{r-2}(\bZ'')\cdot\varphi|_{q=\bar p}$.
After specialization, $\varphi|_{q=\bar p}$ is an ordinary series, and $(2-p)\bar p^{-\gamma_{i+1}}/(1-p)$ is a Laurent series in $p$ bounded below. Their product therefore has an expansion in powers of $p$ bounded below with ordinary series in the remaining variables as coefficients. Since $W_{r-2}$ is independent of $p$, extracting $[p^{\gamma_i}]$ from this product before multiplying by $W_{r-2}$ is valid. This gives \eqref{eq:exch}.
\end{proof}

\subsection{Straightening}\label{ssec:straight}

\begin{lemma}[Straightening]\label{lem:straight}
Let $W$ be admissible, and let $\gamma$ be a vector of $r$ nonnegative integers ($2\le r\le k$) with two neighboring entries $\gamma_i=\gamma_{i+1}=j\ge1$. Then
\[
 c_{(\dots,j,j,\dots)}(W)=c_{(\dots,j,j-1,\dots)}(W).
\]
\end{lemma}

\begin{proof}
Write $p=z_i$, $q=z_{i+1}$. Since $[q^{\,j-1}]f=[q^{\,j}]\,qf$, the difference of the two sides is $[\bZ^\gamma]\,W_r\varphi$ with
\[
 \varphi=\frac{1-q}{\Lambda_r}=\frac{1}{(1-p)^{i-1}(1-q)^{i-1}}\prod_{b\ne i,i+1}\frac1{(1-z_b)^{b-1}} .
\]
Since $\varphi$ is an ordinary power series with $\varphi^{\mathrm{sw}}=\varphi$ and $\gamma^{\mathrm{sw}}=\gamma$, the left side of \eqref{eq:exch} in Lemma~\ref{lem:exch} equals $2\,[\bZ^\gamma]W_r\varphi$.
On the right side, $\varphi|_{q=\bar p}$ does not contain $p$, because $(1-p)(1-\bar p)=1$. Thus, the right side contains the factor
\[
 [p^{\,j}]\ \frac{2-p}{1-p}\ \bar p^{\,-j}=(-1)^j\,[p^{\,2j}]\ (2-p)(1-p)^{j-1}=0 ,
\]
because $(2-p)(1-p)^{j-1}$ is a polynomial of degree $j<2j$. Hence $[\bZ^\gamma]W_r\varphi=0$.
\end{proof}

\begin{proposition}[The inclusion matrix]\label{prop:Z} 
Let $W$ be admissible. For every state $\mu$,
\begin{equation}\label{eq:Z}
 c_\mu(W/d)=\sum_{\nu\le\mu}c_\nu(W),
\end{equation}
where the sum ranges over all states $\nu\le\mu$. Restricting to $I_{n,k}$ and using row vectors, we obtain $\mathbf{c}(W/d)=\mathbf{c}(W)\,Z$.
\end{proposition}

\begin{proof}
Fix a state $\mu$ and choose $n\ge k$ large enough that $\mu\in I_{n,k}$. Every state below $\mu$ also belongs to this finite set. For $\mu=0$, \eqref{eq:Z} follows from $d_0=1$. In general, let $r=\ell(\mu)$ and use only its positive parts, allowing the empty list when $r=0$. For each subset $A$ of $\{1,\dots,r\}$, let $\chi_{A}$ be its indicator vector, with $(\chi_A)_i=\one_{i\in A}$ for $1\le i\le r$. Since $d_r=\sum_{A}(-1)^{|A|}\prod_{i\in A}z_i$,
\[
 c_\mu(dW)=\sum_{A\subseteq\{1,\dots,r\}}(-1)^{|A|}\,c_{\mu-\chi_{A}}(W).
\]

Identify $\mu$ with its Ferrers diagram. 
We call a row $i$ \emph{removable} if $i=r$ or $\mu_i>\mu_{i+1}+1$. Equivalently, deleting the last cell of row $i$ leaves a state. Suppose $A$ contains a row that is not removable, and let $i$ be the smallest one. Then $i<r$ and $\mu_i=\mu_{i+1}+1$.
Form $A'$ by toggling membership of $i+1$ in $A$. This leaves $i$ as the smallest nonremovable row in the subset, so the operation is an involution. In positions $i$ and $i+1$, one of the vectors $\mu-\chi_{A}$ and $\mu-\chi_{A'}$ has entries $(j,j)$ and the other has $(j,j-1)$, where $j=\mu_{i+1}\ge1$.
By Lemma~\ref{lem:straight}, the two coefficients are equal, and their signs are opposite.

Only subsets $A$ consisting entirely of removable rows remain. For such a set, $\nu=\mu-\chi_{A}$ is a state, possibly with a last entry $0$. Indeed, if $i\in A$ and $i<r$, then $\nu_i=\mu_i-1>\mu_{i+1}\ge\nu_{i+1}$. Let $\mathsf{Mob}(\nu,\mu)=(-1)^{|A|}$ if $\nu=\mu-\chi_{A}$ for a set $A$ of removable rows of $\mu$, and $\mathsf{Mob}(\nu,\mu)=0$ otherwise. Applying Lemma~\ref{lem:pad} if a final part becomes zero, we obtain \[c_\mu(dW)=\sum_\nu c_\nu(W)\mathsf{Mob}(\nu,\mu).\]

For states $\lambda,\mu\in I_{n,k}$, the entry $(Z\mathsf{Mob})(\lambda,\mu)$ is the sum of $(-1)^{|A|}$ over the sets $A$ of removable rows of $\mu$ with $\lambda\le\mu-\chi_{A}$.
If $\lambda\not\le\mu$, the sum is empty. If $\lambda\le\mu$, the condition is that $A$ is a subset of the set $A_*$ of all removable rows $i$ with $\lambda_i<\mu_i$, and the sum $\sum_{A\subseteq A_*}(-1)^{|A|}$ is $1$ if $A_*$ is empty and $0$ otherwise.
If $\lambda=\mu$, $A_*$ is empty. If $\lambda\le\mu$ and $\lambda\ne\mu$, let $i$ be the largest index with $\lambda_i<\mu_i$. Then $i\le r$. We claim that $i$ is removable. If $i$ is not, then $i<r$, $\mu_i=\mu_{i+1}+1$, and $\lambda_{i+1}=\mu_{i+1}>0$. Since $\lambda$ is strict, $\lambda_i\ge\lambda_{i+1}+1=\mu_i$, a contradiction.
Thus, $Z\mathsf{Mob}$ is the identity matrix on the finite set $I_{n,k}$, and $\mathsf{Mob}=Z^{-1}$.

We have shown that $\mathbf{c}(dW)=\mathbf{c}(W)\,Z^{-1}$ for every admissible family. We apply this to the family $W/d$, which is admissible by Lemma~\ref{lem:adm}(b). Since $d\cdot(W/d)=W$, we obtain $\mathbf{c}(W)=\mathbf{c}(W/d)\,Z^{-1}$, which gives \eqref{eq:Z} after right multiplication by $Z$. The right side at $\mu$ includes all its predecessors for any such $n$, so this proves the identity for arbitrary $\mu$.
\end{proof}

Recall that $s=n-k+1$ and $\tau=(n,n-1,\dots,s)$. For $0\le i\le s$, the state $\tau^{[i]}$ is obtained by replacing the final part of $\tau$ by $i$.

\begin{proposition}[Marked ending]\label{prop:marked}
Let $W$ be admissible and $n\ge k\ge1$. Then
\begin{equation}\label{eq:marked}
 \sum_{\mu\in I_{n,k}}Q^{\,s-\mu_k}\,c_\mu(W)=[\bZ^\tau]\ \frac{W_k}{d_k\,\Lambda_k}\cdot\frac{1-z_k}{1-Qz_k}.
\end{equation}
\end{proposition}

\begin{proof}
We expand \[\frac{1-z_k}{1-Qz_k}=1+(Q-1)\sum_{j\ge1}Q^{\,j-1}z_k^{\,j}.\] By Lemma~\ref{lem:adm} and Corollary~\ref{cor:ratio}(b), $W_k/(d_k\Lambda_k)$ has no negative powers of $z_k$. Thus, the right side is
\[
 c_\tau(W/d)+(Q-1)\sum_{i=0}^{s-1}Q^{\,s-i-1}\,c_{\tau^{[i]}}(W/d) .
\]
By Proposition~\ref{prop:Z}, $c_{\tau^{[i]}}(W/d)$ is the sum of $c_\mu(W)$ over the states $\mu\le\tau^{[i]}$. These are precisely the states $\mu\in I_{n,k}$ with $\mu_k\le i$. Thus, each $c_\mu(W)$ with $\mu\in I_{n,k}$ occurs on the right side with the multiplier
\[1+(Q-1)\sum_{i=\mu_k}^{s-1}Q^{\,s-i-1}=1+(Q^{\,s-\mu_k}-1)=Q^{\,s-\mu_k}.\] Summing these weighted contributions over $\mu$ gives the left side of \eqref{eq:marked}.
\end{proof}

\section{The kernel family and the first-variable bound}\label{sec:kernel}

Recall that $J(x,y)=x+y-3xy+x^2y^2$, $F(x,y)=\frac{x-y}{J(x,y)}$, and $\vartheta(p,q)=\frac{1-p-q}{(1-pq)\,h(p,q)\,h(q,p)}$, where $h(p,q)=1-p+pq$.

\subsection{The kernel family} \label{ssec:kfamily}

\begin{definition}\label{def:kernel} 
For lists $\bU=(u_1,\dots,u_k)$ and $\bV=(v_1,\dots,v_r)$ of independent variables, define
\[
 \sK_{k,r}(\bU;\bV)=D_k(\bU)\,D_{k+r}(\bU,\bV)\prod_{1\le i<j\le k}F(u_i,u_j).
\]
Only the variables in $\bU$ occur in the product. When expanding in $\bU$, we treat $\bV$ as parameters. Since the only denominators are the $J(u_i,u_j)$, the ordered expansion has coefficients in $\Q[\bV]$. In particular, $\sK_{0,r}=D_r(\bV)$. For lists $\bZ=(z_1,\dots,z_k)$ and $\bA=(a_1,\dots,a_r)$ we use the entrywise convention $u(\bZ)=(u(z_1),\dots,u(z_k))$ and $u(\bA)=(u(a_1),\dots,u(a_r))$. For an integer $N\ge0$, set
\[
 L_{\bA}(z)=\prod_{j=1}^{r}(1-a_jz),\qquad g_N(z)=\frac{1-2z}{(1-z)^{N+1}},\qquad
 W_{k,N}(\bZ;\bA)=\sK_{k,r}\bigl(u(\bZ);u(\bA)\bigr)\prod_{i=1}^{k}\frac{g_N(z_i)}{L_{\bA}(z_i)} .
\]
\end{definition}

\begin{lemma}\label{lem:J2}
The polynomial $J(x,w)\,J(y,w)-(x-w)(y-w)(1-xyw)^2$ is a multiple of $J(x,y)$. Consequently, on the curve $J(x,y)=0$, the following identity holds wherever both sides are defined.
\[
 F(x,w)\,F(y,w)=\frac{1}{(1-xyw)^2}.
\]
\end{lemma}

\begin{proof}
Direct expansion gives $J(x,w)J(y,w)-(x-w)(y-w)(1-xyw)^2 = w\,J(x,y)\bigl(2-3w-wxy+w^2(x+y)\bigr)$.
\end{proof}

\medskip

\begin{proposition}\label{prop:kerneladm} 
Fix the list $\bA$ and an integer $N\ge0$. In this proposition $r$ indexes the number of active variables, while $|\bA|$ denotes the fixed number of auxiliary variables. For each $k\ge0$, the family $(W_{r,N}(\,\cdot\,;\bA))_{0\le r\le k}$ is admissible over $\mathbb{L}=\Q(\bA)$.
Moreover, $W_{r,N+1}=W_{r,N}/d_r$.
\end{proposition}

\begin{proof}
The last statement holds because $g_{N+1}(z)=g_N(z)/(1-z)$.

We verify the four admissibility conditions in Definition~\ref{def:adm}.

\emph{Properties (A1) and (A2).} By Lemma~\ref{lem:elem}(e), $F(u(z_i),u(z_j))=e(z_i,z_j)\,\vartheta(z_i,z_j)$, and $\vartheta$ is symmetric and its denominator has constant term $1$. Hence
\[
 W_{r,N}=E_r\cdot\Dh_r(\bZ)\,\Dh_{r+|\bA|}(\bZ,\bA)\prod_{i<j}\vartheta(z_i,z_j)\prod_i\frac{1-2z_i}{(1-z_i)^{N+1}L_{\bA}(z_i)} .
\]
The factor $E_r=\Delta_r/\Sigma_r$ is alternating, and every other factor is symmetric in $\bZ$. This proves (A1). The remaining factors have polynomial numerators and denominators, and all their denominators have constant term $1$. This proves (A2).

\emph{Property (A3).} We put $z_r=0$, so that $u(z_r)=0$. By symmetry and stability, Proposition~\ref{prop:D}(D1)--(D2), setting $z_r=0$ deletes that argument from each determinant and lowers its index by one. By Lemma~\ref{lem:elem}(g), $F(u(z_i),0)=1$ for $i<r$. Since $g_N(0)=L_{\bA}(0)=1$, the result is $W_{r-1,N}$.

\emph{Property (A4).} Let $p=z_i$ and $q=z_{i+1}$. Then $F(u(p),u(q))/e(p,q)=\vartheta(p,q)$, which is defined at $q=\bar p$. After dividing $W_{r,N}$ by $e(p,q)$, set $q=\bar p$ and write $x=u(p)$ and $y=u(\bar p)$. Then $J(x,y)=0$ and $xy=p\bar p$ by Lemma~\ref{lem:elem}(a), (b), and (d). We evaluate the factors of this quotient in turn.
\begin{itemize}[leftmargin=2em,itemsep=1pt]
\item By Corollary~\ref{cor:wheel}(W1), $\Dh_r$ reduces to $\Dh_{r-2}$ in the remaining variables multiplied by $\prod_c(1-xyc)$, where $c=u(z_b)$ for $b\notin\{i,i+1\}$.
\item The same factorization reduces $\Dh_{r+|\bA|}$ to $\Dh_{r-2+|\bA|}$ times $\prod_c(1-xy\,c)\prod_{a\in\bA}(1-p\bar p\,u(a))$.
\item For each such $c$, the two factors involving $c$ and either $x$ or $y$ have product $F(x,c)F(y,c)$, since reversing both pairs changes the sign twice. By Lemma~\ref{lem:J2}, this product is $(1-xyc)^{-2}$, which cancels one factor $1-xyc$ from each determinant.
\item By Lemma~\ref{lem:elem}(b), $\prod_{a}(1-p\bar p\,u(a))=\prod_a(1-pa)(1-\bar pa)=L_{\bA}(p)L_{\bA}(\bar p)$. This product cancels the denominators $L_{\bA}(p)L_{\bA}(\bar p)$ of $W_{r,N}$.
\item The quotient now equals $W_{r-2,N}$ in the remaining variables times $\vartheta(p,\bar p)\,g_N(p)\,g_N(\bar p)$. We show that this last factor equals $1$. Substituting $\bar p=-\frac p{1-p}$ gives
\begin{gather*}
 1-p-\bar p=\frac{1-p+p^2}{1-p},\qquad 1-p\bar p=\frac{1-p+p^2}{1-p},\\
 h(p,\bar p)=\frac{1-2p}{1-p},\qquad h(\bar p,p)=1+p,\qquad 1-2\bar p=\frac{1+p}{1-p}.
\end{gather*}
Thus, $\vartheta(p,\bar p)=\frac{1-p}{(1-2p)(1+p)}$, and $g_N(p)g_N(\bar p)=(1-2p)(1-2\bar p)=\frac{(1-2p)(1+p)}{1-p}$, since $(1-p)(1-\bar p)=1$. Hence, $\vartheta(p,\bar p)\,g_N(p)\,g_N(\bar p)=1$.
\end{itemize}
\end{proof}

\subsection{A polynomial in the first variable}\label{ssec:poly}

\begin{lemma}\label{lem:P53} 
Let $k\ge1$ and $r\ge0$. For $2\le j\le k$, let $\bU^{(1,j)}$ denote the list obtained by deleting $u_1$ and $u_j$ from $\bU$. Then
\[
 \mathsf{Poly}=\sK_{k,r}(\bU;\bV)-\sum_{j=2}^{k}(-1)^j\,F(u_1,u_j)\prod_{v\in\bV}(1-u_1u_jv)\ \sK_{k-2,r}(\bU^{(1,j)};\bV)
\]
is a polynomial in $u_1$ with coefficients in $\Q(u_2,\dots,u_k,v_1,\dots,v_r)$. Its degree in $u_1$ is at most $\max(\lfloor r/2\rfloor,\,r-1)$.
\end{lemma}

\begin{proof}
For $k=1$, the sum is empty and the assertion follows from (D3) applied to $D_{1+r}$. Let $k\ge2$. As a rational function of $u_1$, $\mathsf{Poly}$ can have finite poles only at the zeros of $J(u_1,u_j)$ for $2\le j\le k$, since the determinants are polynomials. Each $J(u_1,u_j)$ is quadratic in $u_1$ with discriminant $(1-3u_j)^2-4u_j^3=(1-u_j)^2(1-4u_j)$. 
The discriminant is nonzero because $u_j$ is an indeterminate. Thus $J(u_1,u_j)$ has two distinct roots,
\[
 x_\pm=\frac{3u_j-1\pm(1-u_j)\sqrt{1-4u_j}}{2u_j^2},\qquad J(u_1,u_j)=u_j^2\,(u_1-x_+)(u_1-x_-).
\]
Both roots are simple.
We work over the extension obtained by adjoining $\sqrt{1-4u_j}$ for $2\le j\le k$. 

We next show that the quadratics for distinct indices have no common root. Suppose $2\le j<b\le k$ and $x_0$ is a common root. Then \[J(x_0,u_j)-J(x_0,u_b)=(u_j-u_b)\bigl(1-3x_0+x_0^2(u_j+u_b)\bigr).\] The left side is $0$ and $u_j\ne u_b$, so $1-3x_0=-x_0^2(u_j+u_b)$.
Substituting into $J(x_0,u_j)=x_0+(1-3x_0)u_j+x_0^2u_j^2$ gives
 \[J(x_0,u_j)=x_0-x_0^2u_ju_b=x_0\,(1-x_0u_ju_b).\] Since $J(0,u_j)=u_j\ne0$, we have $x_0\ne0$. Thus, $x_0=1/(u_ju_b)$.
Substituting this value into $1-3x_0+x_0^2(u_j+u_b)=0$ and multiplying by $u_j^2u_b^2$, we get $u_j^2u_b^2-3u_ju_b+u_j+u_b=0$, that is, $J(u_j,u_b)=0$.

This contradicts the algebraic independence of $u_j$ and $u_b$. Hence the two quadratics have no common root.

It follows that $\prod_{j=2}^{k}J(u_1,u_j)$, a common denominator in $u_1$, has $2(k-1)$ distinct roots. Every possible finite pole of $\mathsf{Poly}$ is therefore simple.

Fix $j$ and a root $x_0$ of $J(u_1,u_j)$. Only $\sK_{k,r}$ and the summand indexed by $j$ can have a pole there. Factoring out $F(u_1,u_j)$ from their difference leaves a function regular at $x_0$. Since $J(u_j,u_j)=u_j(u_j-1)^2(u_j+2)\ne0$, we have $x_0\ne u_j$. Thus $F(u_1,u_j)$ has a simple pole at $x_0$, and it suffices to show that this remaining function vanishes at $x_0$, or equivalently that
\begin{equation}\label{eq:P53}
 \frac{\sK_{k,r}(\bU;\bV)}{F(u_1,u_j)}\Big|_{u_1=x_0}=(-1)^j\prod_{v\in\bV}(1-x_0u_jv)\ \sK_{k-2,r}(\bU^{(1,j)};\bV).
\end{equation}
Since $J(x_0,u_j)=0$, Proposition~\ref{prop:D}(D4) gives the following factorizations at $u_1=x_0$.
\begin{align*}
 D_k(\bU)&=D_{k-2}(\bU^{(1,j)})\prod_{c\in\bU^{(1,j)}}(1-x_0u_jc),\\
 D_{k+r}(\bU,\bV)&=D_{k+r-2}(\bU^{(1,j)},\bV)\prod_{c\in\bU^{(1,j)}}(1-x_0u_jc)\prod_{v\in\bV}(1-x_0u_jv).
\end{align*}
After canceling $F(u_1,u_j)$, consider the factors involving exactly one of $u_1$ and $u_j$. For each $b\notin\{1,j\}$ there are two such factors.
\begin{itemize}[leftmargin=2em,itemsep=1pt]
\item The pair $(1,b)$ contributes $F(u_1,u_b)$.
\item The pair involving $j$ and $b$ contributes $F(u_j,u_b)$ if $j<b$, and the factor $F(u_b,u_j)=-F(u_j,u_b)$ if $b<j$. 
\end{itemize}
The second factor contributes a minus sign for each $b=2,\dots,j-1$. The product is therefore
\[
 (-1)^{j-2}\prod_{b\ne1,j}F(u_1,u_b)\,F(u_j,u_b).
\]
Set $u_1=x_0$ and write $c=u_b$. Since $J(x_0,u_j)=0$, Lemma~\ref{lem:J2} with $x=x_0$, $y=u_j$ and $w=c$ gives $F(x_0,c)\,F(u_j,c)=1/(1-x_0u_jc)^2$. Also $(-1)^{j-2}=(-1)^j$. Thus, the product becomes
\[
 (-1)^{j}\prod_c F(x_0,c)\,F(u_j,c)=(-1)^j\prod_c\frac1{(1-x_0u_jc)^2} .
\] The factors $(1-x_0u_jc)^{-2}$ cancel the two products over $c$ in the determinant factorizations, leaving the sign $(-1)^j$. The remaining factors are the two smaller determinants $D_{k-2}(\bU^{(1,j)})$ and $D_{k+r-2}(\bU^{(1,j)},\bV)$, the factors $F$ that contain neither $u_1$ nor $u_j$, and $\prod_v(1-x_0u_jv)$.
By Definition~\ref{def:kernel}, the two smaller determinants and the remaining $F$-factors multiply to $\sK_{k-2,r}(\bU^{(1,j)};\bV)$. This implies \eqref{eq:P53}.
Thus $\mathsf{Poly}$ has no finite poles. It is a polynomial over the original coefficient field, since dividing the numerator by the common denominator over that field gives a remainder that vanishes at every one of the $2(k-1)$ distinct roots and has degree less than $2(k-1)$.

Assign degree $-\infty$ to the zero function. For a nonzero rational function of $u_1$, we take the degree to be the degree of its numerator minus that of its denominator. In $\sK_{k,r}$, the product of the two determinants has degree at most $\lfloor\frac{k-1}2\rfloor+\lfloor\frac{k+r-1}2\rfloor$ in $u_1$ by Proposition~\ref{prop:D}(D3). Each of the $k-1$ factors $F(u_1,u_j)$ has a numerator of degree $1$ and a denominator of degree $2$ in $u_1$, so it has degree $-1$.
Hence $\sK_{k,r}$ has degree at most 
\[\left\lfloor\frac{k-1}2+\frac{k+r-1}2\right\rfloor-(k-1)=\lfloor r/2\rfloor.\]
In the $j$-th term of the sum, $F(u_1,u_j)$ has degree $-1$ and $\prod_v(1-u_1u_jv)$ has degree $r$, so the term has degree at most $r-1$. Since $\mathsf{Poly}$ is a polynomial, its degree is at most the larger of the two bounds.
\end{proof}

\begin{lemma}[First-variable bound]\label{lem:first} 
Let $k\ge1$, $r\ge0$, and $N\ge1$ be integers with $N>\max(\lfloor r/2\rfloor,r-1)$. Expand $\sK_{k,r}(\bU;\bV)$ with $u_1$ first. Then
\[
 [u_1^N]\,\sK_{k,r}(\bU;\bV)=\sum_{j=2}^{k}\Theta_{N,j}(u_j)\cdot\sK^{[j]} ,
\]
where $\Theta_{N,j}\in u_j^{2N-r}\Q[\bV][[u_j]]$ and $\sK^{[j]}$ is independent of both $u_1$ and $u_j$. When $k=1$, the sum is empty and the coefficient is zero.
\end{lemma}

\begin{proof}
Each coefficient of the polynomial $\mathsf{Poly}$ expands in the remaining variables independently of $u_1$. Hence $[u_1^N]\mathsf{Poly}=0$ by Lemma~\ref{lem:P53}. We may pull the remaining kernel out of the coefficient extraction by Lemma~\ref{lem:partial}. Thus, $[u_1^N]\sK_{k,r}$ is the sum over $j$ of $(-1)^j\,\sK_{k-2,r}(\bU^{(1,j)};\bV)$ times $[u_1^N]\,F(u_1,u_j)\prod_v(1-u_1u_jv)$. Set $\sK^{[j]}=(-1)^j\sK_{k-2,r}(\bU^{(1,j)};\bV)$. It remains to bound the order in $u_j$ of $\Theta_{N,j}=[u_1^N]\,F(u_1,u_j)\prod_v(1-u_1u_jv)$.

Write $x=u_1$, $y=u_j$. Since $J(x,y)=x\,\bigl(1-(3y-y/x-xy^2)\bigr)$, the expansion with $x$ first is
\[
 F(x,y)=\Bigl(1-\frac yx\Bigr)\sum_{a\ge0}\Bigl(3y-\frac yx-xy^2\Bigr)^{a}.
\]
The monomials $y/x$, $y$, and $xy^2$ have zero constant term in the ratio variables, so the geometric series is well defined in the prescribed order. Each of $1,y/x,y,xy^2$ has the form $x^cy^d$ with $d\ge0$ and $-d\le c\le d/2$. These inequalities are preserved under multiplication and therefore hold for every monomial of $F(x,y)$.
For each $0\le b\le r$, the term of degree $b$ in $xy$ in $\prod_{v\in\bV}(1-xyv)$ is $(xy)^b$ times a coefficient in $\Q[\bV]$. A monomial $x^cy^d$ of $F(x,y)$ can contribute to $[x^N]$ through this term only if $c=N-b$. Its resulting $y$-exponent is $d+b\ge2c+b=2N-b\ge2N-r$, as required.
\end{proof}

\begin{lemma}\label{lem:54} 
For every Laurent polynomial $A$ and every integer $N\ge0$,
\[
 [z^N]\ g_N(z)\,A\bigl(z(1-z)\bigr)=[x^N]\,A(x).
\]
\end{lemma}

\begin{proof}
By linearity, it suffices to take $A(x)=x^j$ for $j\in\Z$. Then $A(z(1-z))=z^{\,j}(1-z)^{\,j}$, and the left side is $[z^{N-j}]\,(1-2z)(1-z)^{\,j-N-1}$.
The right side is $\one_{j=N}$. For $j>N$, the exponent $N-j$ is negative, so the left side is $0$. For $j=N$, the left side is $[z^0]\frac{1-2z}{1-z}=1$. For $j<N$, set $b=N-j>0$. Then the left side is $[z^b]\frac{1-2z}{(1-z)^{b+1}}=\binom{2b}{b}-2\binom{2b-1}{b-1}$, and this is $0$ because $\binom{2b}{b}=2\binom{2b-1}{b-1}$.
\end{proof}

\begin{corollary}[The bound in the variables $z$]\label{cor:first} 
Let $k\ge1$, $r\ge0$, and $N\ge1$ be integers with $N>\max(\lfloor r/2\rfloor,r-1)$. Let $\varphi_2,\dots,\varphi_k$ be ordinary power series in one variable over a common coefficient field containing $\Q(\bV)$, independent of the $z_i$. Let $\gamma_2,\dots,\gamma_k$ be integers with $\gamma_j<2N-r$ for all $j$. Then
\[
 [z_1^{N}z_2^{\gamma_2}\cdots z_k^{\gamma_k}]\ \ g_N(z_1)\ \sK_{k,r}\bigl(u(\bZ);\bV\bigr)\prod_{j=2}^{k}\varphi_j(z_j)=0 .
\]
\end{corollary}

\begin{proof}
We expand the kernel $\sK_{k,r}(\bU;\bV)$ with $u_1$ first. Writing $\kappa=(\kappa_2,\dots,\kappa_k)$ for the other exponents, we have
\[
 \sK_{k,r}=\sum_{\kappa}A_\kappa(u_1)\,u_2^{\kappa_2}\cdots u_k^{\kappa_k}.
\]
For fixed $\kappa$, the coefficient $A_\kappa$ is a Laurent polynomial in $u_1$. Indeed, write $u_1^{a_j}u_j^{b_j}$ for a monomial chosen from each $F(u_1,u_j)$. By the proof of Lemma~\ref{lem:first}, $b_j\ge0$ and $-b_j\le a_j\le b_j/2$. All remaining factors have nonnegative total degree in $u_2,\dots,u_k$ by Corollary~\ref{cor:ratio}(b), so $\sum_{j=2}^k b_j\le\sum_{j=2}^k\kappa_j$. This bounds every $a_j$, and the determinants add only finitely many powers of $u_1$.

Under $u_i=z_i(1-z_i)$, the first ratio variable becomes $z_1(1-z_1)$, and $u_i/u_{i-1}$ becomes $(z_i/z_{i-1})(1-z_i)/(1-z_{i-1})$ for $i\ge2$. Each image has zero constant term in the new ratio variables, so the substitution is well defined and gives the ordered expansion of $\sK_{k,r}(u(\bZ);\bV)$.

For fixed target exponents $\gamma_2,\dots,\gamma_k$, only finitely many $\kappa$ can contribute. Indeed, $\kappa_j\le\gamma_j$ for $j\ge2$, while $\sum_{j=2}^k\kappa_j\ge0$ by Corollary~\ref{cor:ratio}(b). In particular, $\kappa_j\ge-\sum_{b\ge2,\,b\ne j}\gamma_b$ for each $j\ge2$. For each such $\kappa$, the dependence on $u_1$ is the Laurent polynomial $A_\kappa$. Thus we may apply Lemmas~\ref{lem:partial} and~\ref{lem:54} coefficient by coefficient to obtain
\[
 [z_1^N]\ g_N(z_1)\,\sK_{k,r}(u(\bZ);\bV)=\bigl([u_1^N]\sK_{k,r}\bigr)\big|_{u_j=u(z_j),\ j\ge2}.
\]

By Lemma~\ref{lem:first}, the right side is $\sum_{j=2}^k\Theta_{N,j}(u(z_j))\sK^{[j]}$, where the same substitution is understood in $\sK^{[j]}$. Indeed, its kernel has the inherited order on the remaining variables. A ratio of successive variables in this shorter list is a product of the intervening ratios in the full list, so the shorter expansion embeds in the full one. The series $\Theta_{N,j}(u(z_j))$ is an ordinary power series in $z_j$ with all terms of degree at least $2N-r$, and $\sK^{[j]}$ does not contain $z_j$.
Multiplication by $\prod_{b=2}^k\varphi_b(z_b)$ cannot decrease the exponent of $z_j$ in the $j$th summand. Since $\gamma_j<2N-r$ for every $j$, no summand contributes to the desired coefficient. The argument also covers $k=1$, when the sum is empty. Since the kernel coefficients are polynomial in $\bV$, the result applies with $\bV=u(\bA)$, allowing additional parameters in the $\varphi_j$.
\end{proof}

\begin{remark}
Fix $r\in\{0,1\}$ and put $B_k(\bU)=\sK_{k,r}(\bU;\bV)$. The remainder in Lemma~\ref{lem:P53} is given by
\[
 \mathsf{Poly}=
 \begin{cases}
  0,& k\ \text{even},\\
  B_{k-1}(u_2,\ldots,u_k),& k\ \text{odd}.
 \end{cases}
\]
In particular, for odd $k$ the remainder is a nonzero rational function independent of $u_1$.

To prove this, put $A_{ij}=F(u_i,u_j)\prod_{v\in\bV}(1-u_i u_j v)$, so $A_{ji}=-A_{ij}$. For even $k$, let $\operatorname{Match}_k$ denote the sum subtracted from $B_k$ in Lemma~\ref{lem:P53}. We show $B_k=\operatorname{Match}_k$ by induction on even $k$. We have $B_0=1$, and $B_2=A_{12}$ since $D_2=1$ and $D_3(x,y,v)=1-xyv$.

Suppose $k\ge4$ is even. By induction, expanding the smaller kernel in each summand pairs all its remaining indices. More explicitly, write the pairs of a matching of $\{1,\ldots,k\}$ as $(i_1,j_1),\ldots,(i_{k/2},j_{k/2})$, with $i_a<j_a$ and $i_1<\cdots<i_{k/2}$. Its contribution to $\operatorname{Match}_k$ is $\prod_a A_{i_a j_a}$ times the sign of the permutation $(i_1,j_1,\ldots,i_{k/2},j_{k/2})$. Indeed, bringing the partner $j$ of $1$ to the second position contributes $(-1)^{j-2}=(-1)^j$, exactly the sign of the corresponding summand. Recursion gives the remaining signs and produces each matching once.

This sum is alternating. Reversing a pair changes both the permutation sign and the sign of its factor, and permuting whole pairs has even sign. Thus relabeling the indices by a transposition negates the sum. Since $B_k$ is also alternating, $B_k-\operatorname{Match}_k$ is alternating. Lemma~\ref{lem:P53} makes this difference independent of $u_1$ for $r\le1$. Exchanging $u_1$ with any other variable shows that it is independent of every $u_i$. An alternating constant in these variables is zero.

For odd $k$, apply the even identity in rank $k+1$ and set $u_{k+1}=0$. Stability of the determinants and $F(x,0)=1$ reduce the terms with $2\le j\le k$ to the sum in rank $k$. The term with $j=k+1$ has sign $+1$ and equals $B_{k-1}(u_2,\ldots,u_k)$. This includes $k=1$. The remaining kernel is nonzero because both determinants have constant term $1$ and every rational pair factor is nonzero.
\end{remark}

\section{The Magog side}\label{sec:magog}

Specialize to the one-element list $\bA=(P)$ and write
\[
 \mathcal{W}_N=\bigl(W_{r,N}(z_1,\dots,z_r;(P))\bigr)_{0\le r\le k}.
\]
By Proposition~\ref{prop:kerneladm}, $\mathcal{W}_N$ is admissible and $\mathcal{W}_{N+1}=\mathcal{W}_N/d$. Explicitly,
\begin{equation}\label{eq:WN}
 \frac{W_{r,N}(\bZ;(P))}{\Lambda_r}=D_r(\bU)\,D_{r+1}(\bU,u(P))\prod_{i<j}F(u_i,u_j)\prod_{i=1}^{r}\frac{1-2z_i}{(1-z_i)^{N+i}\,(1-Pz_i)},\qquad u_i=u(z_i).
\end{equation}
Setting $r=k$ and $N=n+m$, we obtain
\begin{align}\label{eq:coefW}
 [\bZ^\tau]&\ \frac{W_{k,n+m}(\bZ;(P))}{\Lambda_k}\cdot\frac{1-z_k}{1-Qz_k}\notag\\
 &= [z_1^{n}z_2^{n-1}\cdots z_k^{s}]\ \ \frac{1-z_k}{1-Qz_k}\,D_k(u_1,\dots,u_k)\,D_{k+1}(u_1,\dots,u_k,u(P))\notag\\
 &\qquad\times\prod_{i<j}F(u_i,u_j)\prod_{i=1}^{k}\frac{1-2z_i}{(1-z_i)^{n+m+i}(1-Pz_i)} .
\end{align}

\begin{proposition}\label{prop:alpha}
For $0\le N\le n$ and every state $\mu\in I_{n,k}$ with $\mu_1\le N$, we have $c_\mu(\mathcal{W}_N)=\alpha_N(\mu)$.
\end{proposition}

\begin{proof}
We use induction on $N$.

For $0\le N\le n$, Lemma~\ref{lem:pad} gives $c_0(\mathcal{W}_N)=c_{\emptyset}(\mathcal{W}_N)=W_{0,N}=D_0\,D_1(u(P))=1$. Also $\alpha_N(0)=1$ throughout this range, because $\alpha_0(0)=1$ and, for $N\ge1$, the recursion \eqref{eq:alpha} gives $\alpha_N(0)=\alpha_{N-1}(0)$.
This settles the base case $N=0$, since the empty state is the only state with $\mu_1\le0$.

Suppose that $N\ge1$ and $\mu_1<N$. By Proposition~\ref{prop:Z}, $c_\mu(\mathcal{W}_N)=c_\mu(\mathcal{W}_{N-1}/d)=\sum_{\nu\le\mu}c_\nu(\mathcal{W}_{N-1})$. Every $\nu\le\mu$ satisfies $\nu_1\le N-1$, so the induction hypothesis identifies this sum with $\sum_{\nu\le\mu}\alpha_{N-1}(\nu)$. Since $\mu_1<N$, this equals $\alpha_N(\mu)$ by \eqref{eq:alpha}.

Suppose that $N\ge1$ and $\mu_1=N$. By Lemma~\ref{lem:pad}, we may work in rank $b=\ell(\mu)$. We claim that
\begin{equation}\label{eq:vanish}
 [\bZ^\mu]\ (1-Pz_1)\,\frac{W_{b,N}(\bZ;(P))}{\Lambda_b}=0 .
\end{equation}
In \eqref{eq:WN}, multiplication by $1-Pz_1$ cancels the corresponding denominator factor. Since $\Lambda_b$ is independent of $z_1$, the resulting series is
\[g_N(z_1)\,\sK_{b,1}(u(\bZ);u(P))\prod_{j=2}^b\varphi_j(z_j)\] where $\varphi_j(z)=\frac{1-2z}{(1-z)^{N+j}(1-Pz)}$.
For $r=1$, the bound in Corollary~\ref{cor:first} requires $N>0$ and $\mu_j<2N-1$ for $2\le j\le b$. Both conditions hold because $\mu_j\le N-1$ for these indices. The corollary proves \eqref{eq:vanish}.
We expand the factor $1-Pz_1$ in \eqref{eq:vanish} and use $[\bZ^\mu]\,z_1f=[\bZ^{\mu-(1,0,\dots,0)}]f$. We obtain
\[
 c_\mu(\mathcal{W}_N)=P\cdot c_{(N-1,\mu_2,\dots,\mu_b)}(\mathcal{W}_N).
\]

 If $b=1$, the new vector is $(N-1)$, with $(0)$ representing the empty state. For $b\ge2$, the vector $(N-1,\mu_2,\dots,\mu_b)$ is a state unless $\mu_2=N-1$. In that case Lemma~\ref{lem:straight} allows us to replace the repeated pair by $(N-1,N-2)$ without changing the coefficient. If $b\ge3$ and $\mu_3=N-2$, we repeat the procedure, and so on.
At each repetition the common value is a positive part of $\mu$, as required by the lemma. We obtain
\begin{equation}\label{eq:muminus}
 c_\mu(\mathcal{W}_N)=P\cdot c_{\mu^-}(\mathcal{W}_N),\qquad \mu^-_i=\min\{\mu_i,\ \max(N-i,0)\}.
\end{equation}
Indeed, let $j$ be the length of the longest initial run $N,N-1,\ldots,N-j+1$. Each of these entries decreases by one. If $j<b$, the strict drop at the next position has size at least two, so $\mu_i\le N-i$ for all $j<i\le b$. These entries remain unchanged. Drop a trailing zero by Lemma~\ref{lem:pad}.

 With zero padding understood, $\mu^-$ is a state with $\mu^-_1=N-1<N$. The case already proved gives \[c_{\mu^-}(\mathcal{W}_N)=\sum_{\nu\le\mu^-}\alpha_{N-1}(\nu).\]
By \eqref{eq:alpha}, $\alpha_N(\mu)=P\sum_{\nu\le\mu}\alpha_{N-1}(\nu)$, and $\alpha_{N-1}(\nu)=0$ unless $\nu_1\le N-1$.
The states $\nu\le\mu$ with $\nu_1\le N-1$ are exactly the states $\nu\le\mu^-$. Indeed, a positive part of such a state $\nu$ satisfies $\nu_i\le\nu_1-(i-1)\le N-i$ and $\nu_i\le\mu_i$, so $\nu_i\le\mu^-_i$. Conversely, every state $\nu\le\mu^-$ satisfies $\nu\le\mu$ and $\nu_1\le N-1$.
Therefore \[\alpha_N(\mu)=P\sum_{\nu\le\mu^-}\alpha_{N-1}(\nu)=P\,c_{\mu^-}(\mathcal{W}_N),\] which, by \eqref{eq:muminus}, equals $c_\mu(\mathcal{W}_N)$.
\end{proof}

\begin{corollary}\label{cor:magog} 
If $m+k\ge2$, the coefficient \eqref{eq:coefW} equals $M_{m,n,k}$.
\end{corollary}

\begin{proof}
\emph{Case $m\ge1$.} By Proposition~\ref{prop:alpha} with $N=n$, $\mathbf{c}(\mathcal{W}_n)=\alpha_n$ on $I_{n,k}$. Applying Proposition~\ref{prop:Z} $m-1$ times gives $\mathbf{c}(\mathcal{W}_{n+m-1})=\alpha_nZ^{m-1}$.
Proposition~\ref{prop:marked} with $W=\mathcal{W}_{n+m-1}$ now yields
\[
 \alpha_nZ^{m-1}c(Q)=\sum_{\mu\in I_{n,k}}Q^{\,s-\mu_k}c_\mu(\mathcal{W}_{n+m-1})=[\bZ^\tau]\ \frac{W_{k,n+m-1}}{d_k\Lambda_k}\cdot\frac{1-z_k}{1-Qz_k} .
\]
Since $W_{k,n+m-1}/d_k=W_{k,n+m}$, the right side is \eqref{eq:coefW}. The left side is $M_{m,n,k}$ by Proposition~\ref{prop:magog}(d).

\emph{Case $m=0$, $k\ge2$.} As in the proof of Proposition~\ref{prop:marked}, we use the expansion \[\frac{1-z_k}{1-Qz_k}=1+(Q-1)\sum_{j\ge1}Q^{\,j-1}z_k^{\,j}.\]  Then \eqref{eq:coefW} becomes
\[
 c_\tau(\mathcal{W}_n)+(Q-1)\sum_{i=0}^{s-1}Q^{\,s-i-1}\,c_{\tau^{[i]}}(\mathcal{W}_n).
\]
Since $k\ge2$, replacing the last part of $\tau$ leaves its first part equal to $n$. This is the step that requires $k\ge2$ when $m=0$. By Proposition~\ref{prop:alpha} with $N=n$ and \eqref{eq:alpha},
\[
 c_{\tau^{[i]}}(\mathcal{W}_n)=\alpha_n(\tau^{[i]})=P\sum_{\nu\le\tau^{[i]}}\alpha_{n-1}(\nu)=P\sum_{\nu\in I_{n,k}:\ \nu_k\le i}\alpha_{n-1}(\nu).
\]
Similarly, $c_\tau(\mathcal{W}_n)=\alpha_n(\tau)=P\sum_{\nu\in I_{n,k}}\alpha_{n-1}(\nu)$. For each $\nu\in I_{n,k}$, the multiplier of $\alpha_{n-1}(\nu)$ is therefore $P\bigl(1+(Q-1)\sum_{i=\nu_k}^{s-1}Q^{s-i-1}\bigr)=P\,Q^{s-\nu_k}$. Thus, the coefficient is $P\,\alpha_{n-1}\,c(Q)$, which is $M_{0,n,k}$ by Proposition~\ref{prop:magog}(d).
\end{proof}

\section{The Gog side}\label{sec:gog}

In this section we allow $k\ge1$ and $n\ge k-1$. As before, $s=n-k+1$ and $\tau=(n,n-1,\dots,s)$. Allowing $n=k-1$ lets us apply the argument with $n$ replaced by $n-1$ when $n=k$. At $n=k-1$, we have $s=0$ and $\ell(\tau)=k-1$. The definition of $I_{n,k}$ is unchanged. A strict partition with largest part at most $k-1$ has at most $k-1$ positive parts, so the last coordinate is then necessarily zero.

\subsection{The functional \texorpdfstring{$V_{n,t}$}{V}}\label{ssec:V}

\begin{definition}\label{def:V} 
For an integer $t\ge0$ and an ordinary power series $f$ in $\bZ$, define
\[
 V_{n,t}(f)=[\bZ^\tau]\ f(\bZ)\cdot\Dh_k(\bZ)\prod_{i<j}F(u(z_i),u(z_j))\prod_{i=1}^{k}\frac{1-2z_i}{(1-z_i)^{t+i+1}}\cdot\frac{1-z_k}{1-Qz_k}.
\]
For every state $\lambda$ of length at most $k$, put $V_{n,t}(\lambda)=V_{n,t}(\Psi^k_\lambda)$. Write $\mathbf v_{n,t}=(V_{n,t}(\lambda))_{\lambda\in I_{n,k}}$ for the column of these values restricted to $I_{n,k}$. The functional acts only on $\bZ$. If the coefficients of $f$ lie in a $\Q$-vector space $\mathcal U$, such as $\Q[\bA]$, then $V_{n,t}(f)$ lies in $\mathcal U[Q]$, the space of polynomials in $Q$ with coefficients in $\mathcal U$.
\end{definition}

\begin{lemma}\label{lem:Vbasic}
\leavevmode
\begin{enumerate}[label=\textup{(\alph*)},leftmargin=2.2em,itemsep=1pt]
\item $V_{n,t}(f)$ is a finite $\Q[Q]$-linear combination of coefficients of monomials of $f$ of total degree at most $|\tau|$. In the next identity, both sums are over strict partitions with at most $k$ parts. If $f=\sum_\lambda \eta_\lambda\Psi^k_\lambda$, then $V_{n,t}(f)=\sum_{|\lambda|\le|\tau|}\eta_\lambda V_{n,t}(\lambda)$.
\item $V_{n,t}(f/d(\bZ))=V_{n,t+1}(f)$.
\item If $n\ge k$, then $V_{n,t}(z_1\cdots z_k\,f)=V_{n-1,t}(f)$.
\item If $n\ge k$ and $\ell(\nu)\ge k-1$, then $V_{n,t}(\nu+\iota_k)=V_{n-1,t}(\nu)$, where $\iota_k=(1,\dots,1)$.
\end{enumerate}
\end{lemma}

\begin{proof}
(a) By Lemma~\ref{lem:factors}, the kernel \[\Dh_k(\bZ)\prod_{i<j}F(u(z_i),u(z_j))\prod_{i=1}^{k}\frac{1-2z_i}{(1-z_i)^{t+i+1}}\cdot\frac{1-z_k}{1-Qz_k}\] is a power series in the ratio variables, so each monomial has nonnegative total degree. As in Lemma~\ref{lem:Ebasic}(a), only terms of $f$ of degree at most $|\tau|$ can contribute. Each relevant kernel coefficient is a polynomial in $Q$, since a term $Q^jz_k^j$ has total degree $j$ in $\bZ$. The assertion for the $\Psi^k_\lambda$-expansion now follows from Lemma~\ref{lem:Psi2}(c).

(b) The factor $1/d(\bZ)$ raises each exponent $t+i+1$ in the kernel by $1$, so (b) follows from the definition. 

(c) The kernel does not depend on $n$. Multiplying $f$ by $z_1\cdots z_k$ turns the coefficient of $\bZ^\tau$ into the coefficient of $\bZ^{\tau-\iota_k}$, and $\tau-\iota_k=(n-1,\dots,s-1)$ is the staircase for $n-1$. 

(d) By Lemma~\ref{lem:Psi2}(d), $\Psi^k_{\nu+\iota_k}=z_1\cdots z_k\,\Psi^k_\nu$. Then (d) follows from (c).
\end{proof}

\begin{lemma}\label{lem:Vbig} 
If $\lambda_1>n$, then $V_{n,t}(\lambda)=0$.
\end{lemma}

\begin{proof}
Fix an ordered choice $(p_1,\dots,p_\ell)$ for $\Psi^k_\lambda$, where $\ell=\ell(\lambda)$, and let $\bC$ be the list of unselected variables. Consider the summand 
\begin{equation}\label{eq:summand2}
 \Dh_{k-\ell}(\bC)\ \prod_{i=1}^{\ell}p_i^{\lambda_i}\prod_{1\le i<j\le \ell}H(p_i,p_j)\prod_{\substack{1\le i\le \ell\\ c\in\bC}}H(p_i,c) .
\end{equation}
 Multiply this summand by the kernel in Definition~\ref{def:V}, writing each $F$-factor as $F(u(z_i),u(z_j))=e(z_i,z_j)\,\vartheta(z_i,z_j)$.
For each pair containing at least one selected variable, the summand contains one $H$-factor and the kernel one $e$-factor. Since $H(p,c)e(p,c)=h(c,p)$ and $e(c,p)=-e(p,c)$, their product is a polynomial in either order. Thus the product of the summand and the kernel has the form
\[
 \pm\ p_1^{\lambda_1}\cdot(\text{an ordinary power series in }\bZ)\cdot\prod e(z_a,z_b),
\]
where the last product runs over pairs $a<b$ for which both $z_a$ and $z_b$ are unselected. The variable $p_1$ is selected, so it does not occur in the last product. Hence every monomial of the expansion has an exponent of $p_1$ that is at least $\lambda_1>n$.
Since every entry of $\tau$ is at most $n$, the coefficient of $\bZ^\tau$ is $0$ for each ordered choice.
\end{proof}

\begin{proposition}\label{prop:Vtransfer} 
For every state $\lambda$ and every $t\ge0$,
\begin{equation}\label{eq:Vtransfer}
 V_{n,t+1}(\lambda)=\sum_{\mu\in I_{n,k}}T(\lambda,\mu)\,V_{n,t}(\mu).
\end{equation}
Restricting $\lambda$ to $I_{n,k}$ and using $\mathbf v_{n,t}$ from Definition~\ref{def:V}, we obtain $\mathbf v_{n,t+j}=T^j\mathbf v_{n,t}$ for every integer $j\ge0$ by iteration.
\end{proposition}

\begin{proof}
By Lemma~\ref{lem:Vbasic}(b) and Proposition~\ref{prop:inter}, \[V_{n,t+1}(\lambda)=V_{n,t}(\Psi^k_\lambda/d(\bZ))=V_{n,t}\bigl(\sum_\mu T(\lambda,\mu)\Psi^k_\mu\bigr).\]
By Lemma~\ref{lem:Vbasic}(a), only finitely many terms contribute. Lemma~\ref{lem:Vbig} eliminates every term with $\mu_1>n$, leaving exactly \eqref{eq:Vtransfer}.
\end{proof}

\begin{lemma}\label{lem:Vtop} 
Let $n\ge k$. For every state $\lambda$ with $|\lambda|=|\tau|$ and every $t\ge0$, we have $V_{n,t}(\lambda)=\one_{\lambda=\tau}$. In particular, $V_{n,0}(\tau)=1$.
\end{lemma}

\begin{proof}
The polynomial $\Psi^k_\lambda$ has no terms of degree less than $|\lambda|=|\tau|$, and the monomials of the kernel
\[\Dh_k(\bZ)\prod_{i<j}F(u(z_i),u(z_j))\prod_{i=1}^{k}\frac{1-2z_i}{(1-z_i)^{t+i+1}}\cdot\frac{1-z_k}{1-Qz_k}\]
 have nonnegative total degree. Hence only the degree-$|\tau|$ component of $\Psi^k_\lambda$ and the degree-zero component of the kernel can contribute to the coefficient of $\bZ^\tau$.
The part of degree $0$ of the kernel is obtained by putting $w_1=0$ in the ratio variables, as in the proof of Lemma~\ref{lem:Ebasic}(b). Each $F(u(z_i),u(z_j))$ contributes $(z_i-z_j)/(z_i+z_j)$, and every other factor contributes $1$.
Thus $V_{n,t}(\lambda)$ is the coefficient of $\bZ^\tau$ in the product of $\sX_k^{[0]}(\bZ)=\prod_{i<j}(z_i-z_j)/(z_i+z_j)$ and the lowest homogeneous component of $\Psi^k_\lambda$.
By Lemma~\ref{lem:Ebasic}(b), this coefficient is $\operatorname{Ext}^{\bZ}_\tau\Psi^k_\lambda$. Proposition~\ref{prop:dual} gives $\one_{\lambda=\tau}$.
\end{proof}

\subsection{The row functional}\label{ssec:row}

Let $\bA=(a_1,\dots,a_r)$ be a list of $r\ge0$ variables.

\begin{definition}\label{def:R} 
For ordinary power series $f_1,\dots,f_k$ in one variable, with coefficients in $\Q(\bA)$ or a field extension independent of $\bZ$, define
\begin{gather*}
 \sR_{n,k;\bA}(f_1,\dots,f_k)=[z_1^{n}z_2^{n}\cdots z_k^{n}]\ \ W_{k,n}(\bZ;\bA)\prod_{i=1}^{k}f_i(z_i),\\
  W_{k,n}(\bZ;\bA)=\sK_{k,r}\bigl(u(\bZ);u(\bA)\bigr)\prod_{i=1}^{k}\frac{g_n(z_i)}{L_{\bA}(z_i)}.
\end{gather*}
We call $f_i$ the $i$th \emph{row}. With $n$, $k$, and $\bA$ fixed, write $\sR=\sR_{n,k;\bA}$. It is linear in each row over the chosen coefficient field. Indeed, by the ratio bounds, terms of total degree greater than $nk$ in the product of the rows cannot contribute.
\end{definition}

\begin{lemma}\label{lem:Ralt} 
Let $n\ge1$. If rows $i$ and $i+1$ are polynomials of degree at most $n-1$, then exchanging them changes the sign of $\sR$. Consequently, the following statements hold for any consecutive block of rows satisfying this degree bound.
\begin{itemize}[leftmargin=2em,itemsep=1pt]
\item Exchanging any two of these rows changes the sign of $\sR$.
\item If two of these rows are equal, then $\sR=0$.
\item   Adding a multiple of one row in the block to another row in the same block does not change $\sR$.
\end{itemize}
\end{lemma}

\begin{proof}
 By multilinearity, it suffices to consider the rows $z^b$ and $z^c$ with $0\le b,c\le n-1$. By Proposition~\ref{prop:kerneladm}, the family $(W_{d,n}(\,\cdot\,;\bA))_{0\le d\le k}$ is admissible. Apply Lemma~\ref{lem:exch} in rank $k$ with $p=z_i$, $q=z_{i+1}$, and
\[
 \varphi=p^{\,b}q^{\,c}\prod_{a\ne i,i+1}f_a(z_a),\qquad \gamma=(n,\dots,n).
\]
Then $\gamma^{\mathrm{sw}}=\gamma$, and the left side of \eqref{eq:exch} is $\sR(\dots,z^b,z^c,\dots)+\sR(\dots,z^c,z^b,\dots)$. After setting $q=\bar p$, the only part of $\varphi$ that depends on $p$ is $p^b\bar p^{\,c}$. Hence the right side contains the factor
\[
 [p^{\,n}]\ \frac{2-p}{1-p}\ \bar p^{\,-n}\,p^{\,b}\,\bar p^{\,c}=(-1)^{n-c}\,[p^{\,2n-b-c}]\ (2-p)(1-p)^{n-c-1}.
\]
Since $c\le n-1$, the polynomial on the right has degree $n-c$. The requested exponent $2n-b-c$ exceeds this degree because $b<n$. Hence the coefficient vanishes.

\medskip

Any transposition within the block is a product of an odd number of adjacent transpositions within the block, so it reverses the sign. If two rows coincide, exchanging them also leaves the value unchanged, forcing $\sR=0$. The last assertion follows by multilinearity.
\end{proof}

\begin{lemma}\label{lem:RL} 
If $r<n$, then $\sR(L_{\bA},f_2,\dots,f_k)=0$ for all power series $f_2,\dots,f_k$.
\end{lemma}

\begin{proof}
The first row $L_{\bA}(z_1)$ cancels the denominator $L_{\bA}(z_1)$ of $W_{k,n}$. Thus, $\sR(L_{\bA},f_2,\dots)$ is the coefficient of $z_1^n\cdots z_k^n$ in $g_n(z_1)\,\sK_{k,r}(u(\bZ);u(\bA))\prod_{j=2}^k\varphi_j(z_j)$ with $\varphi_j=g_nf_j/L_{\bA}$.
Since $n>r\ge0$, we have $n\ge1$, $n>\max(\lfloor r/2\rfloor,r-1)$, and $n<2n-r$. Thus Corollary~\ref{cor:first} with $N=n$ shows that the coefficient vanishes.
\end{proof}

Recall that 
\[
 C_{k,r}(\bZ,\bA)=\frac{\Dh_{k+r}(\bZ,\bA)}{\prod_{i=1}^{k}\prod_{j=1}^{r}(1-z_ia_j)}.
\]

\begin{lemma}\label{lem:R75} 
Let $n\ge k-1$, $j\ge0$, and $s=n-k+1$. Then
\begin{equation}\label{eq:R75}
 [Q^{\,j}]\ V_{n,s}\bigl(C_{k,r}(\bZ,\bA)\bigr)=\sR\bigl(1,z,\dots,z^{k-2},\,z^{k-1+j}\bigr).
\end{equation}
If $n\ge k$, then also $[Q^{\,j}]\ V_{n,s}\bigl(z_1\cdots z_k\,C_{k,r}(\bZ,\bA)\bigr)=\sR\bigl(z,z^2,\dots,z^{k-1},\,z^{k+j}\bigr)$. When $k=1$, only the last row occurs in each formula.
\end{lemma}

\begin{proof}
Set $f=C_{k,r}$ in Definition~\ref{def:V}. To express the result in terms of $\sR$, we make three observations.
\begin{itemize}[leftmargin=2em,itemsep=1pt]
\item Combining the two determinants with the factors $F(u_i,u_j)$ gives \[ C_{k,r}(\bZ,\bA)\,\Dh_k(\bZ)\prod_{i<j} F(u_i,u_j)=\frac{\sK_{k,r}(u(\bZ);u(\bA))}{\prod_{i=1}^k L_{\bA}(z_i)},\qquad u_i=u(z_i). \]
\item The factor $\dfrac{1-2z_i}{(1-z_i)^{s+i+1}}$ equals $g_n(z_i)\,(1-z_i)^{k-1-i}$, because $n-s=k-1$.
\item Taking the coefficient of $\bZ^\tau$ is the same as multiplying by $\prod_iz_i^{\,i-1}$ and then taking the coefficient of $z_1^n\cdots z_k^n$, because $\tau_i=n-i+1$.
\end{itemize}
Thus, \[V_{n,s}(C_{k,r})=\sR(b_1,\dots,b_{k-1},b_k),\] where $b_i(z)=z^{i-1}(1-z)^{k-1-i}$ for $i<k$ and \[b_k(z)=z^{k-1}(1-z)^{-1}\cdot\frac{1-z}{1-Qz}=\sum_{j\ge0}Q^{\,j}z^{k-1+j}.\]

For $k=1$, the last row alone gives the formula. Suppose $k\ge2$. Each $b_i$ with $i<k$ has lowest term $z^{i-1}$ and degree at most $k-2\le n-1$. Since $b_{k-1}=z^{k-2}$, we may work backward from $i=k-2$ to $i=1$, subtracting a linear combination of the already reduced rows $i+1,\dots,k-1$ to leave $z^{i-1}$. Lemma~\ref{lem:Ralt} shows that these operations preserve $\sR$. Since $W_{k,n}$ has no negative powers of $z_k$, terms of degree greater than $n$ in the last row may be discarded before extraction. Linearity in this finite truncation gives
\[
 V_{n,s}(C_{k,r})=\sum_{j\ge0}Q^{\,j}\ \sR\bigl(1,z,\dots,z^{k-2},\,z^{k-1+j}\bigr).
\]
Taking the coefficient of $Q^j$ gives \eqref{eq:R75}. Indeed $k-1+j\le n$ is equivalent to $j\le s$.

\medskip

For the second statement, multiplication by $z_1\cdots z_k$ replaces each $b_i$ by $zb_i$. For $i<k$, the new degree bound is $k-1\le n-1$ because $n\ge k$. Hence the same row operations are valid. They give $z,z^2,\dots,z^{k-1}$ in the first $k-1$ rows, while $[Q^j]\,zb_k=z^{k+j}$ in the last row. 
\end{proof}

\subsection{Two consequences of the row operations}\label{ssec:conseq}

\begin{lemma}\label{lem:V71}
Let $n\ge k-1$. If $\ell(\lambda)\le k-2$, then $V_{n,s}(\lambda)=0$, where $s=n-k+1$.
\end{lemma}

\begin{proof}
For $k=1$, the assertion is vacuous. Let $k\ge2$, so that $n\ge1$, and take $r=k-2$.

By Lemma~\ref{lem:R75}, the coefficient of $Q^{\,j}$ in $V_{n,s}(C_{k,k-2})$ is $\sR(1,z,\dots,z^{k-2},z^{k-1+j})$. The polynomial $L_{\bA}$ has degree $k-2$ and constant term $1$.
It follows that $L_{\bA}$ is the first row plus a linear combination of rows $2,\dots,k-1$. The first $k-1$ rows all have degree at most $k-2\le n-1$, so Lemma~\ref{lem:Ralt} permits us to replace the first row by $L_{\bA}$. For $k=2$ the first row is already $L_{\bA}=1$. Since $r=k-2<n$, Lemma~\ref{lem:RL} makes the resulting value zero.

By the Cauchy identity (Theorem~\ref{thm:cauchy}) and Lemma~\ref{lem:Vbasic}(a),
\[
 0=V_{n,s}\bigl(C_{k,k-2}(\bZ,\bA)\bigr)=\sum_{\lambda:\ \ell(\lambda)\le k-2}V_{n,s}(\lambda)\,\Psi^{k-2}_\lambda(\bA).
\]
This identity is polynomial in $\bA$ and $Q$. Corollary~\ref{cor:compare} with coefficient space $\Q[Q]$ gives $V_{n,s}(\lambda)=0$ for every such $\lambda$. For $k=2$ the only partition in the sum is the empty one, with $\Psi^0_0=1$.
\end{proof}

\begin{lemma}\label{lem:V72} 
Let $n\ge k$, $r=k-1$, and $s=n-k+1$. Then
\begin{equation}\label{eq:V72}
 V_{n,s}\bigl(C_{k,k-1}(\bZ,\bA)\bigr)=Q\cdot a_1\cdots a_{k-1}\cdot V_{n,s}\bigl(z_1\cdots z_k\,C_{k,k-1}(\bZ,\bA)\bigr).
\end{equation}
\end{lemma}

\begin{proof}
We compare the coefficients of $Q^{\,j}$ on both sides of \eqref{eq:V72}, using Lemma~\ref{lem:R75}. Note that $r=k-1<n$, so Lemma~\ref{lem:RL} applies.

For $j=0$, the constant coefficient on the left is $\sR(1,z,\dots,z^{k-2},z^{k-1})$. All $k$ rows have degree at most $k-1\le n-1$, and $L_{\bA}$ (of degree $k-1$, constant term $1$) is the first row plus a combination of the others. By Lemma~\ref{lem:Ralt}, we may replace the first row by $L_{\bA}$, and then the value is $0$ by Lemma~\ref{lem:RL}. The factor $Q$ on the right makes its constant coefficient zero as well.

Suppose $j\ge1$ and $k\ge2$. By Lemma~\ref{lem:RL}, $\sR(L_{\bA},z,\dots,z^{k-2},z^{k-1+j})=0$. Subtracting this zero from the coefficient of $Q^j$ on the left of \eqref{eq:V72} and using linearity in the first row gives
\[
 \sR\bigl(1-L_{\bA},\,z,\dots,z^{k-2},\,z^{k-1+j}\bigr).
\]
We write $L_{\bA}(z)=\sum_{i=0}^{k-1}(-1)^ie_i(\bA)z^i$, where $e_i(\bA)$ is the $i$th elementary symmetric polynomial. Then
\[
 1-L_{\bA}=-\sum_{i=1}^{k-2}(-1)^ie_i(\bA)\,z^i+(-1)^k\,a_1\cdots a_{k-1}\,z^{k-1}.
\]
Each term with $1\le i\le k-2$ duplicates row $i+1$ and contributes zero by Lemma~\ref{lem:Ralt}. Thus the coefficient of $Q^j$ on the left is $(-1)^ka_1\cdots a_{k-1}\,\sR(z^{k-1},z,\dots,z^{k-2},z^{k-1+j})$.
Moving the first row past the next $k-2$ rows requires $k-2$ adjacent exchanges. All these rows have degree at most $k-1\le n-1$, so Lemma~\ref{lem:Ralt} gives the sign $(-1)^{k-2}$. Since $(-1)^k(-1)^{k-2}=1$, the result is
\[
 a_1\cdots a_{k-1}\ \sR(z,z^2,\dots,z^{k-1},z^{k+(j-1)})=a_1\cdots a_{k-1}\cdot[Q^{\,j-1}]\ V_{n,s}(z_1\cdots z_k\,C_{k,k-1}).
\]

Finally, suppose $j\ge1$ and $k=1$. Then $\bA$ is empty and $C_{1,0}=1$. The coefficient of $Q^j$ is $\sR(z^j)$ on the left and $[Q^{j-1}]V_{n,s}(z_1)=\sR(z^{1+(j-1)})$ on the right. Thus the two sides agree coefficient by coefficient, and 
\eqref{eq:V72} follows.
\end{proof} 

\begin{example} Let $k=3$ and $n\ge3$. For $\bA=(a_1)$, $L_{\bA}(z)=1-a_1z$ is a linear combination of the rows $1$ and $z$. Thus, for $j\ge0$,
\[
\sR_{n,3;(a_1)}(1,z,z^{2+j})=\sR_{n,3;(a_1)}(L_{\bA},z,z^{2+j})=0.
\]
For $\bA=(a_1,a_2)$, we have $1-L_{\bA}(z)=(a_1+a_2)z-a_1a_2z^2$, so for $j\ge1$
\[
 \sR_{n,3;(a_1,a_2)}(1,z,z^{2+j})=-a_1a_2\,\sR_{n,3;(a_1,a_2)}(z^2,z,z^{2+j})=a_1a_2\,\sR_{n,3;(a_1,a_2)}(z,z^2,z^{2+j}).
\]
\end{example}

\subsection{The marked floor recurrence}\label{ssec:floor}

\begin{lemma}\label{lem:branch} Let $k\ge1$ and let $\bA$ have $k-1$ entries. When passing between ranks $k-1$ and $k$, we identify a strict partition with its zero-padded version. Then
\begin{equation}\label{eq:78}
 C_{k,k}\bigl(\bZ,(\bA,1)\bigr)=\frac{C_{k,k-1}(\bZ,\bA)}{d(\bZ)},
\end{equation}
and, for every state $\mu$ with at most $k$ parts,
\begin{equation}\label{eq:79}
 \Psi^k_\mu(\bA,1)=\sum_{\lambda:\ \lambda_k=0}T(\lambda,\mu)\,\Psi^{k-1}_\lambda(\bA).
\end{equation}
\end{lemma}

\begin{proof}
Since $u(1)=0$, Proposition~\ref{prop:D}(D2) gives $\Dh_{2k}(\bZ,\bA,1)=\Dh_{2k-1}(\bZ,\bA)$. The additional denominator factors in the kernel multiply to $\prod_i(1-z_i)=d(\bZ)$, proving \eqref{eq:78}.

Next, apply the Cauchy identity to both sides of \eqref{eq:78}. The specialization of the last auxiliary variable to $1$ is valid because each coefficient in $\bZ$ is a polynomial in the auxiliary variables by Theorem~\ref{thm:cauchy}. The left side becomes $\sum_\mu\Psi^k_\mu(\bZ)\Psi^k_\mu(\bA,1)$. By Proposition~\ref{prop:inter}, the right side becomes
\[
 \sum_{\lambda:\ \ell(\lambda)\le k-1}\Psi^{k-1}_\lambda(\bA)\,\frac{\Psi^k_\lambda(\bZ)}{d(\bZ)}=\sum_\mu\Psi^k_\mu(\bZ)\sum_{\lambda:\ \lambda_k=0}T(\lambda,\mu)\Psi^{k-1}_\lambda(\bA).
\]
For each $\mu$, the inner sum is finite, since $T(\lambda,\mu)=1$ forces $\lambda\le\mu$. By Corollary~\ref{cor:compare}, applied in the variables $\bZ$, the coefficients of $\Psi^k_\mu(\bZ)$ on the two sides agree. This is \eqref{eq:79}.
\end{proof}

\begin{remark}
For $a\ge1$ and a strict partition $\mu$ with at most $a$ parts, choose $n\ge\max(a,\mu_1)$, taking $\mu_1=0$ for the empty state. Use $T$ and $\rho(P)$ on $I_{n,a}$. Iterating \eqref{eq:79} gives $\Psi^a_\mu(1,\dots,1)=T^a(0,\mu)$ and $\Psi^a_\mu(P,1,\dots,1)=(\rho(P)T^{a-1})(\mu)$. Indeed, interlacing adds at most one positive part per step, and every intermediate state is bounded by $\mu$. \end{remark}

\begin{proposition}[Marked floor recurrence]\label{prop:floor} 
Let $n\ge k$, $1\le t\le s$, and let $\lambda\in I_{n,k}$ have $\lambda_k=s-t$. Then
\begin{equation}\label{eq:floor}
 V_{n,t}(\lambda)=Q\sum_{\substack{\mu\in I_{n,k}\\ \mu_k>\lambda_k}}T(\lambda,\mu)\,V_{n,t-1}(\mu).
\end{equation}
\end{proposition}

\begin{proof}

Suppose that $t=s$, so $\lambda_k=0$. Let $\bA$ have $k-1$ entries. For the moment the first parts are unrestricted. Subtracting $\iota_k=(1,\dots,1)$ from a state with $\mu_k>0$ can create a zero only at the last position. Conversely, a state with $\ell(\nu)\ge k-1$ has at most one trailing zero, so $\nu+\iota_k$ has $k$ strictly decreasing positive entries. These operations are inverse, including for $k=1$. By Lemma~\ref{lem:Psi2}(d), applied in the variables $\bZ$ and in the $k$ variables $(\bA,1)$,
\[
 \Psi^k_{\nu+\iota_k}(\bZ)\,\Psi^k_{\nu+\iota_k}(\bA,1)=\pr(\bZ)\,\pr(\bA)\ \Psi^k_\nu(\bZ)\,\Psi^k_\nu(\bA,1),
\]
where $\pr(\bZ)=z_1\cdots z_k$ and $\pr(\bA)=a_1\cdots a_{k-1}$. 
We sum over all states $\nu$ with $\ell(\nu)\ge k-1$ and use the Cauchy identity with $k$ variables in each list. At any fixed degree in $\bZ$, only finitely many partitions contribute by Lemma~\ref{lem:Psi2}(c), so the specialized sum can be split by length. This gives
\begin{equation}\label{eq:f1}
 \sum_{\mu:\ \mu_k>0}\Psi^k_\mu(\bZ)\Psi^k_\mu(\bA,1)=\pr(\bZ)\,\pr(\bA)\Bigl(C_{k,k}(\bZ,(\bA,1))-\sum_{\nu:\ \ell(\nu)\le k-2}\Psi^k_\nu(\bZ)\Psi^k_\nu(\bA,1)\Bigr).
\end{equation}

Since $n\ge k$, we have $s-1\ge0$. Apply $V_{n,s-1}$ in the variables $\bZ$ to both sides of \eqref{eq:f1}.
\begin{itemize}[leftmargin=2em,itemsep=1pt]
\item Applied to the left side of \eqref{eq:f1}, $V_{n,s-1}$ gives $\sum_{\mu_k>0}V_{n,s-1}(\mu)\Psi^k_\mu(\bA,1)$, by Lemma~\ref{lem:Vbasic}(a).
\item In the subtracted sum, Lemma~\ref{lem:Vbasic}(c) gives $V_{n,s-1}(\pr(\bZ)\Psi^k_\nu)=V_{n-1,s-1}(\nu)$. Since $n-1\ge k-1$ and $(n-1)-k+1=s-1$, Lemma~\ref{lem:V71} gives $V_{n-1,s-1}(\nu)=0$ for every $\nu$ in that sum.
\item For the kernel term on the right, \eqref{eq:78} and Lemma~\ref{lem:Vbasic}(b) give
\[
 V_{n,s-1}\bigl(\pr(\bZ)\,C_{k,k}(\bZ,(\bA,1))\bigr)=V_{n,s-1}\Bigl(\frac{\pr(\bZ)\,C_{k,k-1}(\bZ,\bA)}{d(\bZ)}\Bigr)=V_{n,s}\bigl(\pr(\bZ)\,C_{k,k-1}(\bZ,\bA)\bigr).
\]
\end{itemize}
Combining these evaluations gives
\[
 \sum_{\mu:\ \mu_k>0}V_{n,s-1}(\mu)\,\Psi^k_\mu(\bA,1)=\pr(\bA)\ V_{n,s}\bigl(\pr(\bZ)\,C_{k,k-1}(\bZ,\bA)\bigr).
\]

Multiply both sides by $Q$. By \eqref{eq:V72}, the Cauchy identity, and Lemma~\ref{lem:Vbasic}(a), the right side becomes \[V_{n,s}(C_{k,k-1}(\bZ,\bA))=\sum_{\lambda:\ \lambda_k=0}V_{n,s}(\lambda)\Psi^{k-1}_\lambda(\bA).\] 
Expanding the left side by the branching rule \eqref{eq:79} gives
\[
 Q\sum_{\mu:\ \mu_k>0}V_{n,s-1}(\mu)\sum_{\lambda:\ \lambda_k=0}T(\lambda,\mu)\,\Psi^{k-1}_\lambda(\bA)=\sum_{\lambda:\ \lambda_k=0}V_{n,s}(\lambda)\,\Psi^{k-1}_\lambda(\bA).
\]
Only finitely many terms contribute. By Lemma~\ref{lem:Vbig}, the outer indices on both sides have first part at most $n$, and $T(\lambda,\mu)=1$ implies $\lambda\le\mu$ in the inner sum. Comparing coefficients of $\Psi^{k-1}_\lambda(\bA)$ by Corollary~\ref{cor:compare} yields \eqref{eq:floor} for $t=s$.


Now suppose $t<s$. Set $\widehat n=n-(s-t)$, and $\widehat\lambda=\lambda-(s-t)\iota_k$. Then $\widehat\lambda_k=0$, $\ell(\widehat\lambda)=k-1$, and $\widehat n=k-1+t\ge k$. Since $\widehat\lambda_1\le \widehat n$, we have $\widehat\lambda\in I_{\widehat n,k}$. Each intermediate shift preserves strictness and has at least $k-1$ positive entries. Since $\widehat n-k+1=t$, the case just proved applies to the shifted parameters.
\begin{itemize}[leftmargin=2em,itemsep=1pt]
\item $V_{n,t}(\lambda)=V_{\widehat n,t}(\widehat\lambda)$, by Lemma~\ref{lem:Vbasic}(d) applied $s-t$ times.
\item The map $\mu\mapsto\widehat\mu=\mu-(s-t)\iota_k$ is a bijection from the states $\mu\in I_{n,k}$ with $\mu_k>s-t$ to the states $\widehat\mu\in I_{\widehat n,k}$ with $\widehat\mu_k>0$. It preserves $T$, that is, $T(\lambda,\mu)=T(\widehat\lambda,\widehat\mu)$, because subtracting $s-t$ from every part preserves all inequalities in the definition of $T$. Moreover, $V_{n,t-1}(\mu)=V_{\widehat n,t-1}(\widehat\mu)$, again by Lemma~\ref{lem:Vbasic}(d).
\end{itemize}
Thus \eqref{eq:floor} for $(n,t,\lambda)$ follows from the established case for $(\widehat n,t,\widehat\lambda)$.
\end{proof}

\subsection{The capped column}

\begin{theorem}\label{thm:beta} 
Let $n\ge k$ and $s=n-k+1$. For $0\le t\le s$ and every $\lambda\in I_{n,k}$ with $\lambda_k\ge s-t$,
\[
 V_{n,t}(\lambda)=\beta_{n-t+1}(\lambda).
\]
In particular, $\mathbf v_{n,s}=\beta_k$ and $\mathbf v_{n,n}=T^{k-1}\beta_k$ on $I_{n,k}$.
\end{theorem}

\begin{proof}
We use induction on $t$.

When $t=0$, every $\lambda\in I_{n,k}$ with $\lambda_k\ge s$ satisfies $\lambda_i\ge s+(k-i)=\tau_i$ for all $i$, because the parts decrease strictly. Since $\lambda\le\tau$ for every $\lambda\in I_{n,k}$, the only possibility is $\lambda=\tau$. By Lemma~\ref{lem:Vtop}, $V_{n,0}(\tau)=1=\beta_{n+1}(\tau)$.

Suppose that $t\ge1$. Put $j=n-t+1$, so $k\le j\le n$ and $j-k=s-t$. Fix $\lambda\in I_{n,k}$ with $\lambda_k\ge j-k$. In both sums below the successor states belong to $I_{n,k}$.
\begin{itemize}[leftmargin=2em,itemsep=1pt]
\item Suppose $\lambda_k>j-k$. By \eqref{eq:Vtransfer}, $V_{n,t}(\lambda)=\sum_\mu T(\lambda,\mu)V_{n,t-1}(\mu)$. Every $\mu$ with $T(\lambda,\mu)=1$ satisfies $\mu\ge\lambda$, so $\mu_k\ge\lambda_k\ge s-(t-1)$, and $V_{n,t-1}(\mu)=\beta_{j+1}(\mu)$ by induction. Since $\lambda_k>j-k$, \eqref{eq:beta} gives $\beta_j(\lambda)$ with no extra factor of $Q$.
\item Suppose $\lambda_k=j-k$. By \eqref{eq:floor} and the induction hypothesis, \[V_{n,t}(\lambda)=Q\sum_{\mu_k>j-k}T(\lambda,\mu)V_{n,t-1}(\mu)=Q\sum_{\mu_k>j-k}T(\lambda,\mu)\beta_{j+1}(\mu).\]
We may extend the sum to all $\mu\in I_{n,k}$ because $\beta_{j+1}(\mu)=0$ when $\mu_k\le j-k$. For $j<n$, this follows from the indicator in \eqref{eq:beta}. For $j=n$, it follows from $\beta_{n+1}(\mu)=\one_{\mu=\tau}$ and $\tau_k=s=j-k+1$. The extended sum, including its factor $Q$, equals $\beta_j(\lambda)$ by \eqref{eq:beta}.
\end{itemize}
For $t=s$, the condition $\lambda_k\ge s-t=0$ holds for all states, so $\mathbf v_{n,s}=\beta_k$ on $I_{n,k}$. Finally, $n-s=k-1$, so $\mathbf v_{n,n}=T^{k-1}\mathbf v_{n,s}$ by Proposition~\ref{prop:Vtransfer}.
\end{proof}

\section{Proof of Theorem \ref{thm:main}}\label{sec:proof}


\begin{proposition}\label{prop:gogcoef}
If $m+k\ge2$, then, with $u_i=u(z_i)$, the coefficient 
\begin{multline}\label{eq:coef3}
 [z_1^{n}z_2^{n-1}\cdots z_k^{s}]\ \ \frac{1-z_k}{1-Qz_k}\,D_k(u_1,\dots,u_k)\,D_{k+1}(u_1,\dots,u_k,u(P))\\
 \times\prod_{i<j}F(u_i,u_j)\prod_{i=1}^{k}\frac{1-2z_i}{(1-z_i)^{n+m+i}(1-Pz_i)}
\end{multline}
 equals $G_{m,n,k}$.
\end{proposition}

\begin{proof}
Since $s+m+k-2=n+m-1$, Proposition~\ref{prop:gog}(b), Theorem~\ref{thm:beta}, and Proposition~\ref{prop:Vtransfer} give
\[
 G_{m,n,k}=\rho(P)\,T^{m+k-2}\beta_k=\rho(P)\,T^{m+k-2}\mathbf v_{n,s}=\rho(P)\,\mathbf v_{n,n+m-1}=\sum_{j=0}^{n}P^{\,j}\,V_{n,n+m-1}\bigl((j)\bigr).
\]
The last equality uses the support of $\rho(P)$, namely the states $(j)$ for $0\le j\le n$, with $(0)$ denoting the empty state. At such a state, $\rho(P)((j))=P^j$. Lemma~\ref{lem:Vbig} allows us to extend the sum to all $j\ge0$. By Lemma~\ref{lem:Vbasic}(a) and Corollary~\ref{cor:onerow} with $y=P$,
\[
 G_{m,n,k}=V_{n,n+m-1}\Bigl(\sum_{j\ge0}P^{\,j}\Psi^k_{(j)}\Bigr)=V_{n,n+m-1}\Bigl(\frac{\Dh_{k+1}(\bZ,P)}{\prod_i(1-Pz_i)}\Bigr).
\]
We insert this series into Definition~\ref{def:V} with $t=n+m-1$. The exponent of $1-z_i$ in the denominator is then $t+i+1=n+m+i$, and $u(P)=P(1-P)$ supplies the final determinant argument. Thus the result is precisely the coefficient \eqref{eq:coef3}.
\end{proof}

We are now ready to prove the main theorem.

\begin{proof}[Proof of Theorem~\ref{thm:main}]
\medskip

\emph{Case $m+k\ge2$.} By Proposition~\ref{prop:gogcoef} and Corollary~\ref{cor:magog}, $G_{m,n,k}$ equals \eqref{eq:coef3} and $M_{m,n,k}$ equals \eqref{eq:coefW}. These are the same coefficient.

\medskip
\emph{Case $m=0$, $k=1$.} Here $s=n$, and the states are $(j)$ for $0\le j\le n$. We cannot use the preceding coefficient formula. For example, when $n=1$, its value is $P+Q-1$, whereas the single trapezoid on either side has weight $PQ$.

By Proposition~\ref{prop:magog}(d), \[M_{0,n,1}=P\sum_{j=0}^{n-1}Q^{\,n-j}\alpha_{n-1}((j)).\] The state $(n)$ does not contribute because $\alpha_{n-1}((n))=0$.
Applying Proposition~\ref{prop:alpha} in rank one and using \eqref{eq:WN} with $D_1=D_2=1$, we obtain, for $0\le j\le n-1$,
\[
 \alpha_{n-1}((j))=c_{(j)}(\mathcal{W}_{n-1})=[z^{\,j}]\ \frac{1-2z}{(1-z)^{n}(1-Pz)}.
\]
Therefore
\[
 M_{0,n,1}=PQ\sum_{j=0}^{n-1}Q^{\,n-1-j}\,[z^{\,j}]\frac{1-2z}{(1-z)^n(1-Pz)}=PQ\ [z^{\,n-1}]\ \frac{1-2z}{(1-z)^n(1-Pz)(1-Qz)} .
\]
The right side is symmetric in $P$ and $Q$.

For $m=0$ and $k=1$, a Gog labeling is a weakly increasing sequence $X(1,1),\dots,X(1,n)$ with $1\le X(1,c)\le c$. Its weight includes a factor $P$ for each entry equal to $1$ and a factor $Q$ for each $c$ with $X(1,c)=c$.
A Magog labeling is a weakly increasing sequence with $c\le Y(1,c)\le n$. Its weight includes a factor $P$ for each $c$ with $Y(1,c)=c$ and a factor $Q$ for each $c$ with $Y(1,c)=n$.
Set $c^\prime=n+1-c$ and $Y(1,c)=n+1-X(1,c^\prime)$. Reversing the order and complementing the entries preserves weak increase, and $1\le X(1,c^\prime)\le c^\prime$ is equivalent to $c\le Y(1,c)\le n$. Applying the same transformation twice recovers $X$, so the map is a bijection. It sends $X(1,c^\prime)=1$ to $Y(1,c)=n$ and $X(1,c^\prime)=c^\prime$ to $Y(1,c)=c$, interchanging the two statistics.
The bijection gives $G_{0,n,1}(P,Q)=M_{0,n,1}(Q,P)$. By the symmetry just proved, this equals $M_{0,n,1}(P,Q)$.
\end{proof}

\begin{remark}[The exceptional coefficient]
The restriction on the common coefficient is sharp. Let $A_n$ be the expression in \eqref{eq:coefW} evaluated at $m=0$ and $k=1$. Then for every $n\ge1$,
\[
 A_n-M_{0,n,1}(P,Q)=
 -(1-P)(1-Q)\,[z^{n-1}]
 \frac{1-2z}{(1-z)^{n+1}(1-Pz)(1-Qz)} .
\]
Indeed, $A_n$ is the coefficient of $z^n$ in $(1-2z)/((1-z)^n(1-Pz)(1-Qz))$. Subtracting the expression for $M_{0,n,1}$ in the proof multiplies the series inside the coefficient by $1-PQz$. Use
\[
 (1-z)(1-PQz)=(1-Pz)(1-Qz)-(1-P)(1-Q)z.
\]
The first term gives $[z^n]g_n(z)=0$ by Lemma~\ref{lem:54} with $A(x)=1$. The displayed difference follows. The coefficient in brackets contains $P^{n-1}Q^0$ with coefficient $1$, so it is a nonzero polynomial. Thus the two expressions differ as polynomials for every $n\ge1$, although they agree if either weight is set to $1$.
\end{remark}

\subsection*{AI Statement}
During the preparation of this manuscript, the author utilized ChatGPT  and Claude  to assist with collecting data and numerical verifications of the identities.   The Cauchy Identity in Theorem~\ref{thm:cauchy} was suggested by ChatGPT when working on a different project. ChatGPT and Claude were employed for routine grammatical corrections and proofreading. 
The author takes full responsibility for the contents.

\bibliographystyle{plain}
\bibliography{TriMaster}

@article{Bet,
  author        = {Bettinelli, J.},
  title         = {A simple explicit bijection between {$(n,2)$}-{Gog} and {Magog} trapezoids},
  journal       = {S{\'e}minaire Lotharingien de Combinatoire},
  volume        = {75},
  pages         = {B75e},
  year          = {2016},
  note          = {9~pp.},
  url           = {https://www.mat.univie.ac.at/~slc/wpapers/s75bettin.html}
}

@inproceedings{BC3,
  author        = {Biane, P. and Cheballah, H.},
  title         = {{Gog}, {Magog} and {Sch{\"u}tzenberger} {II}: Left trapezoids},
  booktitle     = {25th International Conference on Formal Power Series and Algebraic Combinatorics ({FPSAC} 2013)},
  series        = {Discrete Mathematics and Theoretical Computer Science Proceedings},
  volume        = {{AS}},
  pages         = {349--360},
  publisher     = {Association Discrete Mathematics and Theoretical Computer Science},
  address       = {Nancy},
  year          = {2013},
  doi           = {10.46298/dmtcs.12817},
  url           = {https://dmtcs.episciences.org/articles/12817}
}

@article{BC,
  author        = {Biane, P. and Cheballah, H.},
  title         = {{Gog} and {GOGAm} pentagons},
  journal       = {Journal of Combinatorial Theory, Series A},
  volume        = {138},
  pages         = {133--154},
  year          = {2016},
  doi           = {10.1016/j.jcta.2015.10.001}
}

@book{Bressoud,
  author        = {Bressoud, D. M.},
  title         = {Proofs and Confirmations: The Story of the Alternating-Sign Matrix Conjecture},
  publisher     = {Cambridge University Press and Mathematical Association of America},
  address       = {Cambridge and Washington, DC},
  year          = {1999},
  isbn          = {0521666465},
  doi           = {10.1017/CBO9780511613449}
}

@article{BC2,
  author        = {Cheballah, H. and Biane, P.},
  title         = {{Gog} and {Magog} triangles, and the {Sch{\"u}tzenberger} involution},
  journal       = {S{\'e}minaire Lotharingien de Combinatoire},
  volume        = {66},
  pages         = {B66d},
  year          = {2012},
  note          = {20~pp.},
  url           = {https://www.mat.univie.ac.at/~slc/wpapers/s66biacheb.html}
}

@article{Corr,
  author        = {Correia, T},
  title         = {Gog and Magog pentagons are equinumerous: a proof of Conjecture 6.6 in Gangl},
  year          = {2026},
 url          = {https://zenodo.org/records/25048649}
}

@article{Fischer,
  author        = {Fischer, I.},
  title         = {Constant term formulas for refined enumerations of {Gog} and {Magog} trapezoids},
  journal       = {Journal of Combinatorial Theory, Series A},
  volume        = {158},
  pages         = {560--604},
  year          = {2018},
  doi           = {10.1016/j.jcta.2018.04.008}
}

@article{FH,
  author        = {Fischer, I. and H\"{o}ngesberg, H.},
  title         = {Bounded Littlewood identity for Robbins polynomials and the equinumerosity of (m,n,n)-Gog triangles and (m,n,n)-Magog triangles},
   journal       = {arXiv Preprint},
  year          = {2026},
 url          = {https://arxiv.org/abs/2612.20715}
}

@article{Gangl,
  author        = {Gangl, M.},
  title         = {Alternating sign pentagons and Magog pentagons},
  journal       = {Adv. Math.},
  volume        = {474},
  pages         = {Art.~110315},
  year          = {2025}
}

@article{GanglZero,
  author        = {Gangl, M.},
  title         = {{ASM}s and {AST}s with prescribed zero boundaries},
  journal       = {arXiv Preprint},
  year          = {2026},
  url.             ={https://arxiv.org/abs/2612.28892}
}

@article{Inoue,
  author        = {Inoue, T},
  title         = {A residue proof of the doubly refined generalized Gog–Magog identity with a Lean formalization},
   journal       = {Hexagon Math},
  year          = {2026},
 url          = {https://hexagonmath.org/2612.02934v1}
}

@unpublished{Krat3,
  author        = {Krattenthaler, C.},
  title         = {A {Gog--Magog} conjecture},
  year          = {1996},
  note          = {Unpublished manuscript, 5~pp., updated in 2016},
  url           = {https://www.mat.univie.ac.at/~kratt/artikel/magog.html}
}

@incollection{Krat2,
  author        = {Krattenthaler, C.},
  title         = {Plane partitions in the work of {Richard Stanley} and his school},
  editor        = {Hersh, P. and Lam, T. and Pylyavskyy, P. and Reiner, V.},
  booktitle     = {The Mathematical Legacy of {Richard P. Stanley}},
  pages         = {231--262},
  publisher     = {American Mathematical Society},
  address       = {Providence, RI},
  year          = {2016},
  isbn          = {9781470427245},
  doi           = {10.1090//mbk/100/14}
}

@article{Kup,
  author        = {Kuperberg, G.},
  title         = {Another proof of the alternative-sign matrix conjecture},
  journal       = {International Mathematics Research Notices},
  volume        = {1996},
  number        = {3},
  pages         = {139--150},
  year          = {1996},
  doi           = {10.1155/S1073792896000128}
}

@article{LaiFirstProof,
  author        = {Lai, T.},
  title         = {A proof of {K}rattenthaler's {G}og-{M}agog conjecture},
  journal       = {arXiv Preprint},
  year          = {2026},
  url          = {https://arxiv.org/abs/2612.20879}
}

@article{MRR2,
  author        = {Mills, W. H. and Robbins, D. P. and Rumsey, Jr., H.},
  title         = {Alternating sign matrices and descending plane partitions},
  journal       = {Journal of Combinatorial Theory, Series A},
  volume        = {34},
  number        = {3},
  pages         = {340--359},
  year          = {1983},
  doi           = {10.1016/0097-3165(83)90068-7}
}

@article{MRR3,
  author        = {Mills, W. H. and Robbins, D. P. and Rumsey, Jr., H.},
  title         = {Self-complementary totally symmetric plane partitions},
  journal       = {Journal of Combinatorial Theory, Series A},
  volume        = {42},
  number        = {2},
  pages         = {277--292},
  year          = {1986},
  doi           = {10.1016/0097-3165(86)90098-1}
}

@inproceedings{ProppASM,
  author        = {Propp, J.},
  title         = {The many faces of alternating-sign matrices},
  editor        = {Cori, R. and Mazoyer, J. and Morvan, M. and Mosseri, R.},
  booktitle     = {Discrete Models: Combinatorics, Computation, and Geometry},
  series        = {Discrete Mathematics and Theoretical Computer Science Proceedings},
  volume        = {{AA}},
  pages         = {43--58},
  year          = {2001},
  doi           = {10.46298/dmtcs.2292}
}

@article{Zie1,
  author        = {Zeilberger, D.},
  title         = {Proof of the alternating sign matrix conjecture},
  journal       = {The Electronic Journal of Combinatorics},
  volume        = {3},
  number        = {2},
  pages         = {R13},
  year          = {1996},
  doi           = {10.37236/1271}
}

\end{document}